\documentclass[11pt,a4paper]{article}
\usepackage[T1]{fontenc}
\usepackage[utf8]{inputenc}
\usepackage{lmodern,amsmath,amssymb,amsthm,xcolor}
\usepackage{microtype}
\usepackage[hmargin=24mm,vmargin=23mm,headheight=14pt]{geometry}
\usepackage[hypertexnames=false,colorlinks,allcolors=teal!65!black]{hyperref}
\newtheorem{thm}{Theorem}
\newtheorem{lem}[thm]{Lemma}
\newtheorem{prop}[thm]{Proposition}
\newtheorem{cor}[thm]{Corollary}
\newtheorem*{uprop}{Proposition}
\newtheorem{lthm}{Theorem}
\newcommand{\introhead}[2]{\raisebox{1.25\baselineskip}[0pt][0pt]{\hypertarget{intro.#1}{}}Theorem~#2}
\newcommand{\introref}[1]{\hyperlink{intro.#1}{\ref*{#1}}}
\newtheorem*{thmA}{\introhead{main}{A}}\newtheorem*{thmB}{\introhead{geometry}{B}}\newtheorem*{thmC}{\introhead{periodic}{C}}
\newtheorem*{thmD}{\introhead{finiteD}{D}}\newtheorem*{thmE}{\introhead{thmCM}{E}}\newtheorem*{thmF}{\introhead{qthm}{F}}\newtheorem*{thmG}{\introhead{othm}{G}}
\newcommand{\Z}{\mathbb Z}\newcommand{\Q}{\mathbb Q}\newcommand{\R}{\mathbb R}
\newcommand{\nn}[1]{\lVert#1\rVert}\newcommand{\K}{\mathcal K}
\newcommand{\EP}{\textup{(EP)}}\newcommand{\SL}{\textup{(SL)}}\newcommand{\sq}{\textup{(SQ)}}\newcommand{\eps}{\varepsilon}
\newcommand{\spn}{\operatorname{span}_{\Q}}
\newcommand{\pr}{\mathcal P}
\newcommand{\G}{\mathcal G}
\newcommand{\T}{\mathcal T}
\newcommand{\Ok}{\mathcal O_K}
\newcommand{\F}{\mathbb F}

\hypersetup{pdftitle={Cobham theorems for expanding similarities},pdfauthor={Francesco L. Chiera and Taoufik Safer}}
\begin{document}
\thispagestyle{plain}
\begin{center}
{\LARGE Cobham's theorem for expanding similarities}\\[8pt]
{\large Francesco L. Chiera \qquad Taoufik Safer}\\[6pt]
20 December 2026
\end{center}
\begin{quote}\small
\noindent\textbf{Abstract.} We study expanding lattice similarities $T_0,\ldots,T_{h-1}$, $h\ge2$, allowing non-commutativity and different Euclidean norms. Every common automatic set is semilinear precisely when no positive powers $T_0^{n_0},\ldots,T_{h-1}^{n_{h-1}}$ agree on a non-zero common rational subquotient. We give a polynomial-time test for this condition. For arbitrary families of expanding endomorphisms we characterise common automatic semilinear sets via cosets and relative half-spaces. For similarities forcing semilinearity, a finite subfamily determines all common automatic sets.

In rank at least two, the $T_i$ force eventual periodicity precisely when, for all $n_i\ge1$, the $T_i^{n_i}$ form an irreducible family over $\mathbb Q$ and are not all equal.

For $T_i(x)=\gamma_i x$ on a number field $K$, irreducibility means $K=\mathbb Q(\gamma_0^{n_0},\ldots,\gamma_{h-1}^{n_{h-1}})$. Each $\gamma_i$ has a power generating $\mathbb Q$ or a CM field. Hence the criterion forces $K$ to be CM and the $\gamma_i$ to be Weil bases $(\gamma_i\bar\gamma_i\in\mathbb Z_{>1})$.

On a definite quaternion order, two left multiplications force eventual periodicity precisely when their multipliers do not commute and neither has a positive power in $\mathbb Q$. On a positive definite octonion order, no pair suffices. Let $U$ be the rational span of the imaginary parts of multipliers without positive powers in $\mathbb Q$. The criterion is $\dim U\ge4$, or $\dim U=3$ with non-square Gram determinant for the norm form.
\end{quote}

\begin{quote}\small

\end{quote}

\section{Introduction}

Let $k\ge2$ be an integer. A subset $X$ of $\mathbb N=\{0,1,\ldots\}$ is said to be \emph{$k$-automatic} if membership of an integer $n$ in $X$ can be decided by a finite automaton reading the digits of its expansion in base $k$.

Two real numbers $k,\ell>1$ are \emph{multiplicatively independent} if $k^m\ne\ell^n$ for all positive integers $m,n$. A subset of $\mathbb N$ is \emph{eventually periodic} if, beyond some point, membership depends only on the residue class modulo a fixed positive integer. Cobham~\cite{Cobham} proved that for two multiplicatively independent integer bases $k,\ell\ge2$ the subsets of $\mathbb N$ automatic in both are precisely the eventually periodic sets.

Semenov~\cite{Semenov} proved that the subsets of $\mathbb N^d$ automatic in two multiplicatively independent bases, with the expansions of the coordinates read in parallel, are precisely the semilinear sets, that is, finite unions of sets of the form
\[
 a+\mathbb Nv_1+\cdots+\mathbb Nv_r,\qquad a,v_1,\ldots,v_r\in\mathbb N^d.
\]

In both theorems the bases act by scalar multiplication. What happens when we replace this operation by a linear map? On the Gaussian integers $\Z[i]$, for instance, multiplication by $2+i$ and by $2-i$ gives two rotations followed by dilation by $\sqrt5$. On the Lipschitz quaternions $\Z+\Z i+\Z j+\Z k$, where $i^2=j^2=-1$ and $ij=-ji=k$, left multiplication by $2+i$ and by $2+j$ also scales lengths by $\sqrt5$, but these two maps do not commute.

We study families of such maps on lattices. When must every set automatic in all the bases be semilinear? Which semilinear sets occur? When does eventual periodicity follow?

\subsection{Definitions}

Let $L$ be a lattice, that is, a free abelian group of rank $d\ge1$, and put
\[
 V=L\otimes_{\Z}\Q,\qquad V_\R=L\otimes_{\Z}\R.
\]
We write $I$ for the identity and use the same letter for an endomorphism $T$ of $L$ and its linear extensions to $V$ and $V_\R$. The map $T$ is \emph{expanding} if all its eigenvalues have modulus greater than one. It is an \emph{expanding similarity} if there exist a Euclidean norm on $V_\R$ and a real number $t>1$ such that
\[
 \nn{Tx}=t\nn{x}\qquad(x\in V_\R).
\]
The number $t$ is the expansion factor of $T$. Different similarities may be associated with different Euclidean norms.

For an expanding endomorphism $T$, choose a finite set of digits $\mathcal D\subset L$, containing zero, such that every element of $L$ admits an expansion
\[
 x=d_0+Td_1+\cdots+T^nd_n,\qquad d_j\in\mathcal D.
\]
A subset $X$ of $L$ is \emph{$T$-automatic} if a finite automaton reading $d_0,\ldots,d_n$ decides whether $x\in X$, for every such expansion. Suitable digit sets always exist and the definition is independent of their choice. An expanding endomorphism used in this way is called a \emph{base}. We call $X$ a \emph{common automatic set} for a family of bases if it is automatic in each of them, possibly with different automata. The family \emph{forces} a property if every common automatic set has it. Two bases \emph{share a power} if some positive powers, with possibly different exponents, coincide.

A subset of $L$ is \emph{semilinear} if it is a finite union of sets of the form
\[
 a+\mathbb Nv_1+\cdots+\mathbb Nv_r,\qquad a,v_1,\ldots,v_r\in L.
\]
It is \emph{periodic} if it is a union of residue classes modulo $mL$ for some positive integer $m$, and \emph{eventually periodic} if it differs from a periodic set by a finite set.

Even in rank one, eventual periodicity depends on the ambient set. On $\mathbb N$ we need only consider the positive tail, whereas on $\Z$ a single periodic set must work on both tails. Thus $\mathbb N$ itself is semilinear and automatic in every integer base $k\ge2$, but is not eventually periodic as a subset of $\Z$. In rank two, the real axis $\Z$ in $\Z[i]$ is automatic in the integer bases $2$ and $3$. It is semilinear but not eventually periodic.

\paragraph{Multiplication in a number field.}
On $\Z[i]$ a base $\alpha$ acts by $z\mapsto\alpha z$. Hansel and Safer~\cite{HS} conjectured that any two distinct bases of the form $-m+i$, with $m$ a positive integer, force eventual periodicity. Bustos-Gajardo, Fokkink and Yassawi~\cite[Theorem~1]{BFY} proved this for any two Gaussian bases of modulus greater than one that share no power, provided at least one has no positive power in $\Z$. If both have such a power, $\mathbb N$ is a counterexample~\cite[Remark~22]{BFY}.

This settles the example $2+i,2-i$ above. The map $\Z[i]\to\F_5$ sending $i$ to $2$ sends the two bases to $4$ and $0$, so no positive powers coincide. Neither base has a positive power in $\Z$, since it would equal the same power of its conjugate.

Let $K$ be a number field of degree $d\ge2$ with ring of integers $\Ok$. In~\cite[Corollary~9.5 and Lemma~9.3]{CS} we proved that two algebraic integers $\alpha,\beta$ whose conjugates all have modulus greater than one force eventual periodicity on any full lattice in $K$ (the integer span of a rational basis) stable under both multiplications exactly when $\Q(\alpha^r,\beta^s)=K$ and $\alpha^r\Ok\ne\beta^s\Ok$ for all $r,s\ge1$. Identifying the lattice with $\Z^d$ gives the corresponding formulation for commuting matrices~\cite[Corollary~9.6]{CS}.

\subsection{Main results}\label{mainintro}

We consider $h\ge2$ expanding similarities $T_0,\ldots,T_{h-1}$ of $L$, without assuming that they commute. Grouping digits into blocks shows that a set is $T$-automatic if and only if it is $T^n$-automatic, for each positive integer $n$. This explains the role of powers in our criteria.

Given positive integers $n_0,\ldots,n_{h-1}$, put
\[
 A_i=T_i^{n_i}.
\]
Suppose that $U\subsetneq W\subseteq V$ are rational subspaces invariant under all the $A_i$. We say that the $A_i$ \emph{agree on the subquotient $W/U$} if they induce the same endomorphism of $W/U$, that is, if
\[
 (A_i-A_0)W\subseteq U\qquad(0\le i<h).
\]

Agreement on $W/U$ gives an obstruction to semilinearity even when only the powers preserve $U$ and $W$. Their common action on $(L\cap W)/(L\cap U)$ is an expanding similarity. The orbit of a non-zero class is automatic for this action, and its inverse image in $L\cap W$, viewed in $L$, is automatic for each $A_i$ and hence for each $T_i$. The orbit is infinite but has only $O(\log R)$ points in the ball of radius $R$ about zero. An infinite semilinear set contains an infinite arithmetic progression, so it has at least linearly many points in these balls. The inverse image cannot be semilinear either, since linear images preserve semilinearity. Our first result shows that this is the only obstruction.

\begin{samepage}\begin{thmA}[Semilinearity]
Let $T_0,\ldots,T_{h-1}$, $h\ge2$, be expanding similarities of a lattice $L$ of positive rank. Every subset of $L$ automatic in all these bases is semilinear if and only if the following condition holds.
\begin{itemize}
\item[\sq] There are no positive powers, one of each base, that agree on a non-zero common rational subquotient of $V$.
\end{itemize}
\end{thmA}\end{samepage}

For the scalar maps $kI,\ell I$ with $k,\ell\ge2$, condition \sq\ is precisely the multiplicative independence of $k$ and $\ell$. Agreement on a non-zero subquotient forces the corresponding powers of the expansion factors to coincide. Thus two multiplicatively independent factors suffice for \sq, although independence is not necessary (Section~\ref{triple}). We allow $U\ne0$ because powers can agree on a non-zero quotient even when no powers agree on a non-zero common invariant subspace (Section~\ref{quotex}).

Our second result determines which semilinear sets are automatic in all the bases. It holds more generally for arbitrary families of expanding endomorphisms.

For a rational subspace $W$ of $V$, write $L_W=L\cap W$. We say that $W$ is \emph{invariant up to powers} if, for each base $T$, some positive power of $T$ preserves $W$.

\begin{samepage}\begin{thmB}[Geometry]
Let $\mathcal T$ be a non-empty family of expanding endomorphisms of $L$. The semilinear subsets of $L$ automatic in every base belonging to $\mathcal T$ are precisely the finite Boolean combinations in $L$ of sets of the following two kinds.
\begin{enumerate}
\item $a+\Lambda$, where $a\in L$ and $\Lambda$ is a subgroup of finite index in $L_W$.
\item $a+\{x\in L_W:\ell(x)\ge0\}$, where $a\in L$ and $\ell:W\to\Q$ is a non-zero linear form.
\end{enumerate}
In both cases $W$ is a rational subspace of $V$ invariant up to powers. In the second case $\ker\ell$ is also invariant up to powers.
\end{thmB}\end{samepage}

For scalar bases every rational subspace is invariant. Theorem~\introref{geometry} thus allows all congruences and rational affine inequalities, which generate the semilinear sets by quantifier elimination in Presburger arithmetic, the first-order theory of the integers with addition and order. On subsets of $\mathbb N^d$, $kI$-automaticity on $\Z^d$ agrees with ordinary base-$k$ automaticity. Together the two theorems recover Semenov's theorem and, since semilinearity on $\mathbb N$ is equivalent to eventual periodicity, Cobham's theorem.

For a finite family of at least two expanding similarities satisfying \sq, Theorems~\introref{main} and~\introref{geometry} describe \emph{all} common automatic sets. For example, on $\Z[i]^3$ let $T_0,T_1,T_2$ each multiply a different coordinate by $2-i$ and the other two by $2+i$. Any two agree on a coordinate line and thus admit a non-semilinear common automatic set. For the triple, agreement on a non-zero subquotient would require equal exponents, since all three expansion factors are $\sqrt5$. If the three $n$th powers agreed on $W/U$, the map $T_1^n+T_2^n-2T_0^n=(T_1^n-T_0^n)+(T_2^n-T_0^n)$ would send $W$ into the smaller space $U$. Yet this map is invertible for every $n\ge1$, since $(2+i)^n\ne(2-i)^n$ (Section~\ref{triple}). Thus the triple forces semilinearity. A coordinate line is still automatic in all three bases, so eventual periodicity fails. Which families force this stronger conclusion?

\begin{samepage}\begin{thmC}[Eventual periodicity]
Let $T_0,\ldots,T_{h-1}$, $h\ge2$, be expanding similarities of a lattice $L$ of rank $d\ge2$. They force eventual periodicity if and only if, for every choice of positive integers $n_0,\ldots,n_{h-1}$, the following two conditions hold.
\begin{itemize}
\item[(H)] The only rational subspaces invariant under all the $T_i^{n_i}$ are $0$ and $V$.
\item[(D)] At least two of the endomorphisms $T_i^{n_i}$ are distinct.
\end{itemize}
\end{thmC}\end{samepage}

Indeed, under (H) the only non-zero common rational subquotient is $V$ itself, so that \sq\ reduces to (D). Moreover, since $d\ge2$, condition (H) excludes the second kind of set in Theorem~\introref{geometry}. The first kind reduces to points and cosets of full-rank subgroups of $L$.

The example of $2$ and $3$ on $\Z$ explains the rank assumption. Both (H) and (D) hold, yet $\mathbb N$ is automatic in both bases and is not eventually periodic.

\paragraph{Relation to earlier work.}
In~\cite[Question~10.4]{CS} we asked whether (H) together with $A^r\Z^d\ne B^s\Z^d$ for all $r,s\ge1$ forces eventual periodicity for two expanding matrices $A,B$ in rank at least two. For similarities, Theorem~\introref{periodic} gives an affirmative answer, since the condition on the images implies (D).

Burnett~\cite{Bur} considers two commuting matrices, each diagonalisable over $\mathbb C$ with eigenvalues of a single modulus greater than one, and assumes that the two moduli are multiplicatively independent. Each base is a similarity, since dividing by its modulus gives rotations and signs in a suitable real basis. If every positive power of one base acts irreducibly over $\Q$, Burnett obtains eventual periodicity in rank at least two~\cite[Theorem~1.2]{Bur}. In the terminology of Theorem~\introref{periodic}, irreducibility gives (H) and independence gives (D). For finite-valued sequences the conclusion follows by applying the set criterion to the level sets and intersecting their period lattices.

Under the alternative hypothesis that the first matrix has simple spectrum and no ratio of distinct eigenvalues is a root of unity, Burnett proves semilinearity~\cite[Theorem~4.1]{Bur}. His description of the automatic semilinear sets for the first matrix~\cite[Theorem~5.1]{Bur} then yields the full class of common automatic sets for the pair~\cite[Corollary~5.16]{Bur}. Theorem~\introref{main} addresses the semilinearity question for finite families of similarities, allowing equal factors and non-commuting maps. In the geometric description of Theorem~\introref{geometry}, which applies to arbitrary families of expanding endomorphisms, half-spaces may be needed inside proper subspaces.

\paragraph{Arbitrary families.}
Theorem~\introref{geometry} allows infinitely many bases. If a family of expanding similarities forces semilinearity, how many of its members are needed to determine all its common automatic sets?

\begin{thmD}[Finite determination]
Let $\mathcal T$ be a non-empty, possibly infinite, family of expanding similarities of a lattice $L$ of rank $d$. If every subset of $L$ automatic in all members of $\mathcal T$ is semilinear, then some subfamily of at most $\max(2,d^2)$ members has exactly the same common automatic sets.
\end{thmD}

As the family $2^jI$, $j\ge1$, illustrates, the bases in an infinite family may share powers in pairs without a power common to the whole family. Whenever every pair shares a power, all the bases have the same automatic sets, so one suffices. If semilinearity fails and some pair shares no power, must a finite subfamily still determine the whole class?

\paragraph{Algorithms.}
Given a finite list of at least two expanding similarities as integer matrices in binary, we test \sq\ in deterministic polynomial time. If the test fails, we exhibit powers and a subquotient on which they agree. Whether the given matrices are expanding similarities can itself be checked in polynomial time. For a finite list of expanding integer matrices, we decide whether a set given by a Presburger formula is automatic in every base. For a set given by an automaton in a single expanding base, we decide eventual periodicity.

\subsection{Arithmetic applications}\label{arithintro}

We first consider left multiplication on the algebra itself. Let $V$ be a $d$-dimensional algebra over $\Q$ with identity and no zero divisors, and let $L$ be a full lattice in $V$. Our bases are expanding similarities given by left multiplication $T_\gamma x=\gamma x$, with $\gamma L\subseteq L$. When $L$ is an \emph{order}, that is, a full lattice containing $1$ and closed under multiplication, this last condition amounts to $\gamma\in L$. For the multipliers considered here we assume in addition that $T_\gamma^n=T_{\gamma^n}$ for every $n\ge1$.

If two such bases $T_\alpha,T_\beta$ share no power, then $T_\alpha^r-T_\beta^s=T_{\alpha^r-\beta^s}$ is invertible on $V$ for every $r,s\ge1$. It cannot map a subspace into a proper subspace of itself, so \sq\ holds and Theorem~\introref{main} gives semilinearity in every rank.

In rank $d>1$, a family of such multiplications can force eventual periodicity only if $d$ is even. Indeed, for odd $d$ the $d$th power of every base is a scalar, namely $T_\gamma^d=(\det T_\gamma)I$ (Section~\ref{oddrank}). Every rational line is therefore invariant up to powers, in the sense of Section~\ref{mainintro}. By Theorem~\introref{geometry} its intersection with $L$ is automatic in every base, yet this rank-one subgroup is not eventually periodic.

\paragraph{Number fields.}
In a number field $K$, multiplication by $\gamma$ on a stable full lattice is an expanding similarity precisely when all conjugates of $\gamma$ have the same modulus greater than one. What does this tell us about $K$?

First consider a single such multiplier. The fields $\Q(\gamma^n)$, $n\ge1$, have a least member $K_\gamma$. Indeed, if $\Q(\gamma^m)$ has minimum degree, then $\Q(\gamma^{mn})=\Q(\gamma^m)\subseteq\Q(\gamma^n)$ for every $n\ge1$. We shall see that $K_\gamma$ is either $\Q$ or a \emph{CM field}, that is, a totally imaginary quadratic extension of a totally real field (Proposition~\ref{minfield}).

For a finite family of such multipliers, let $F$ be the compositum in $K$ of their fields $K_\gamma$. Each multiplier has a positive power in $F$, so $F$ itself is a non-zero rational subspace invariant up to powers. Thus (H) forces $F=K$. If $[K:\Q]>1$, at least one of the fields $K_\gamma$ is then CM, and so is their compositum $K$ (Proposition~\ref{minfield}). This explains why CM fields arise when we ask which families of such multipliers force eventual periodicity.

Suppose then that $K$ is a CM field. For an algebraic integer $\gamma\in K$, the condition on the conjugates amounts to $q_\gamma=\gamma\bar\gamma\in\Z_{>1}$. We call such a $\gamma$ a \emph{Weil base}. Its expansion factor is $\sqrt{q_\gamma}$.

\goodbreak \begin{samepage}\begin{thmE}[Weil bases in CM fields]
Let $K$ be a CM field. For a Weil base $\gamma\in K$ let $K_\gamma$, its \emph{field of powers}, be the least of the fields $\Q(\gamma^n)$, $n\ge1$. In each part below, $F$ denotes the compositum of the fields of powers of the bases under consideration, and $\nu(n)$ denotes the number of prime factors of $n$ counted with multiplicity, with $\nu(1)=0$.
\begin{enumerate}
\item Let $L$ be a full lattice in $K$ stable under multiplication by $h\ge2$ Weil bases $\gamma_0,\ldots,\gamma_{h-1}$. These bases force eventual periodicity on $L$ if and only if, for every choice of positive integers $n_0,\ldots,n_{h-1}$,
\[
 \Q(\gamma_0^{n_0},\ldots,\gamma_{h-1}^{n_{h-1}})=K
 \quad\text{and}\quad
 \gamma_0^{n_0},\ldots,\gamma_{h-1}^{n_{h-1}}\ \text{are not all equal}.
\]
\item Let $L$ be a full lattice in $K^m$, $m\ge1$, stable under scalar multiplication by every member of a non-empty, possibly infinite family of Weil bases. If every pair of bases shares a power, their common automatic sets are exactly those automatic in any one of the bases, and some of these sets are not semilinear. Suppose now that some pair of bases shares no power. If $F=\Q$, the common automatic sets of the family are precisely the semilinear sets. If $F\ne\Q$, they are precisely the finite Boolean combinations of cosets $a+\Lambda$, where $a\in L$ and $\Lambda$ is a subgroup of finite index in $L\cap W$ for some $F$-linear subspace $W$ of $K^m$.
\item In the setting of part~(2), some subfamily of at most $\max(2,\nu([F:\Q]))$ bases has exactly the same common automatic sets. If every pair of bases shares a power, one base suffices.
\end{enumerate}
\end{thmE}\end{samepage}

Part~(1) of Theorem~\introref{thmCM} covers the commuting case of Theorem~\introref{periodic} under~(H). Indeed, for any such family in rank at least two, $V$ can be identified over $\Q$ with a CM field $K$ in which the maps act by multiplication by Weil bases. Condition (H) then means that their fields of powers together generate $K$. Part~(2) combines Theorems~\introref{main} and~\introref{geometry} for scalar multiplication on $K^m$, where the coordinate subspaces rule out (H) as soon as $m>1$. Part~(3) sharpens the bound in Theorem~\introref{finiteD}.

Every order in a CM field contains infinitely many pairs $(\gamma,\bar\gamma)$ of Weil bases of equal expansion factor forcing eventual periodicity. Jacobi sums give explicit examples in cyclotomic fields.

These constructions and Theorem~\introref{thmCM} give the CM results mentioned in~\cite{CS}. For two Weil bases, part~(1) also follows from \cite[Corollary~9.5 and Lemma~9.3]{CS}, since the condition on ideals here amounts to sharing no power. For two Gaussian bases it recovers \cite[Theorem~1]{BFY} and the sharpness in \cite[Remark~22]{BFY}.

\paragraph{Quaternion orders.}
In a definite quaternion algebra over $\Q$, write $x\mapsto\bar x$ for the standard involution, $\mathrm N(x)=x\bar x$ for the reduced norm and $t(x)=x+\bar x$ for the reduced trace. On an order, a lattice of rank four, left multiplication by $\gamma$ scales lengths by $\sqrt{\mathrm N(\gamma)}$, and two such maps need not commute.

\goodbreak \begin{samepage}\begin{thmF}[Quaternion orders]
Let $R$ be an order in a definite quaternion algebra $\mathbb D$ over $\Q$. Use left multiplication by $\alpha,\beta\in R$ of reduced norms greater than one. The following are equivalent.
\begin{enumerate}
\item The subsets of $R$ automatic in both bases are precisely the sets differing by finitely many points from a union of cosets of an additive subgroup of rank four.
\item For every $r,s\ge1$, the unital $\Q$-algebra $\Q[\alpha^r,\beta^s]$ generated by $\alpha^r,\beta^s$ is $\mathbb D$.
\item $\alpha\beta\ne\beta\alpha$ and neither base has a positive power in $\Q$.
\item The following finite tests hold:
\[
 \alpha\beta-\beta\alpha\ne0,\qquad
 \frac{t(\gamma)^2}{\mathrm{N}(\gamma)}\notin\{0,1,2,3,4\}
 \quad(\gamma=\alpha,\beta).
\]
\end{enumerate}
\end{thmF}\end{samepage}

\goodbreak \begin{samepage}In the Lipschitz order $\mathcal H=\Z[i]+\Z[i]j$, the pair $2+i,2-i$ preserves $\Z[i]$. The pair $2+i,2+j$ from the opening example does not commute and both trace quotients are $16/5$. Hence Theorem~\introref{qthm} gives eventual periodicity. The pair $1+i,2+j$ also fails to commute, but $(1+i)^4=-4$ rules out the same conclusion.\par\end{samepage}

The restriction on the rank depends on the action. For $R,\alpha,\beta$ as in Theorem~\introref{qthm}, the pure quaternions form a lattice $R^0=\{x\in R:t(x)=0\}$ of rank three. On $R^0$ the map $x\mapsto\gamma x\bar\gamma$ is conjugation by $\gamma$ followed by dilation by $\mathrm N(\gamma)$. For $\gamma=\alpha,\beta$ these two similarities force eventual periodicity precisely under condition~(3) of that theorem.

\paragraph{Octonion orders.}
For a positive definite octonion algebra over $\Q$ we use the same notation for the involution, norm and trace. The orders now have rank eight. Left multiplication by $\gamma$ again scales lengths by $\sqrt{\mathrm N(\gamma)}$ and satisfies $T_\gamma^n=T_{\gamma^n}$ despite the lack of associativity.

\goodbreak \begin{samepage}\begin{thmG}[Octonion orders]
Let $R$ be an order in a positive definite rational octonion algebra, and let $\gamma_0,\ldots,\gamma_{h-1}\in R$ have $\mathrm{N}(\gamma_i)>1$, with $h\ge2$. Let $\mathcal U$ be the rational span of the imaginary parts $(\gamma_j-\bar\gamma_j)/2$ of the bases having no positive power in $\Q$, and put $r=\dim_\Q\mathcal U$. For $r=3$ write $\Delta(\mathcal U)$ for the square class of the Gram determinant of a rational basis of $\mathcal U$ for $\langle x,y\rangle=(\mathrm{N}(x+y)-\mathrm{N}(x)-\mathrm{N}(y))/2$. These left multiplications force eventual periodicity on $R$ if and only if
\[
 \boxed{\quad r\ge4\qquad\text{or}\qquad
 r=3\ \text{ and }\ \Delta(\mathcal U)\ne 1\text{ in }\Q^\times/(\Q^\times)^2.\quad}
\]
Whenever the criterion fails, some additive subgroup of $R$ of rank four is automatic in every base and is not eventually periodic.
\end{thmG}\end{samepage}

Theorem~\introref{othm} rules out every pair, since then $r\le2$. To see what can happen with three bases, take the octonion order $\mathcal H+\mathcal H\ell$ in the Cayley--Dickson double of the rational quaternions. Here $\ell^2=-1$ and $1,i,j,k,\ell,i\ell,j\ell,k\ell$ form an orthonormal basis for the norm form. Consider the triples
\[
                 (2+i,2+j,2+\ell)\qquad\text{and}\qquad(2+i,2+j,1+i+j+k+\ell).
\]
All the bases have norm $5$. Each lies in an imaginary quadratic field (Section~\ref{oct}), so the same trace test applies as for quaternions. The quotients are $16/5$ or $4/5$, so no base has a positive power in $\Q$. In both triples the imaginary parts span a space of dimension three. For the first triple, $i,j,\ell$ form an orthonormal basis. For the second, subtracting $i+j$ from the last imaginary part gives the orthogonal basis $i,j,k+\ell$. The Gram determinants are $1$ and $2$, respectively, so only the second triple forces eventual periodicity.

For both quaternion and octonion orders we describe all common automatic sets whenever some pair shares no power. For any non-empty family of left multiplications by elements of norm greater than one, a subfamily of at most two members in the quaternion case and four in the octonion case has exactly the same common automatic sets. These bounds hold even when semilinearity fails and are sharp as the order varies.

\goodbreak
\subsection{Method of proof}

We outline the proof that \sq\ suffices in Theorem~\introref{main}. Let $X\subseteq L$ be automatic in the bases $T_0,\ldots,T_{h-1}$. Fix a Euclidean norm. For a base $T$ we call
\[
        \{x\in L:c+T^nx\in X\},\qquad n\ge0,\quad c\in L,
\]
a \emph{section} of $X$ of depth $n$ and offset $c$. The sections of \emph{bound $C$} are those obtained with $\nn{T^{-n}c}\le C$. Finiteness of this collection for each $C>0$ characterises $T$-automaticity.

For $C$ sufficiently large, we group points of $L$ by their membership in the sections of bound $C$ for $T_0$. Since the other bases also give only finitely many membership patterns, in each infinite class we can choose distinct points $u,v$ which belong to exactly the same sections of bound $C$ for every base.

We seek powers $A_i=T_i^{n_i}$ that, when divided by the same large scalar, are close to the identity. For each chosen pair we also need $p=(A_i-A_0)(v-u)\ne0$ for some $i>0$ depending on the pair. Simultaneous approximation gives the first requirement. For the second we use \sq\ with $U=0$, which excludes agreement on a non-zero common invariant subspace. A linear recurrence bounds the number of multiples of the trial exponents to consider.

Choose one such $p$ per pair, let $S$ be the resulting set and put $r=\sum_{p\in S}\nn p$. For $z\in L$, choose a lattice point $a$ near $A_0^{-1}z$. Except for finitely many centres $z$, the class of $a$ is infinite and determines a pair $u,v$ for the whole ball of radius $r$ about $z$. For $x$ in this ball, write $x=c+A_0a$. We replace $a$ by $u$ in base $T_0$, then $u$ by $v$ in base $T_i$, and finally $v$ by $a$ in base $T_0$. Each replacement keeps the current offset fixed. The net displacement is
\[
 A_0(u-a)+A_i(v-u)+A_0(a-v)=(A_i-A_0)(v-u)=p.
\]
The three offsets are $c$, $c-(A_i-A_0)u$ and $c+p$. The approximation keeps their rescaled norms within the bound $C$, so each replacement preserves membership in $X$. Thus $x\in X$ if and only if $x+p\in X$ whenever both points lie in the ball.

The same argument gives a finite set of local periods for any function $f:L\to\Z$ with finite image and automatic level sets in all bases. We prove that $f$ is Presburger definable, in the sense that all its level sets are. We induct on the rank and, at fixed rank, on the size of any set $S$ of local periods as above. For $v\in S$, the difference $\Delta_v f(x)=f(x+v)-f(x)$ is again automatic in all bases. If $S=\{v\}$, it has finite support. Otherwise, shrinking the balls gives $\Delta_v f$ the shorter list of local periods $S\setminus\{v\}$, so the inner induction applies to $\Delta_v f$. In either case this difference is Presburger definable.

The vectors $v\in L$ for which $\Delta_v f$ is Presburger definable form a subgroup $\pr(f)$. Its rational span $W$ is now non-zero, and suitable powers of the bases preserve $W$. Since $\pr(f)$ has finite index in $L_W$, choose $k\ge1$ with $kL_W\subseteq\pr(f)$. For representatives $\rho$ of $L/kL$ put $f_\rho(x)=f(\rho+kx)$. All differences of $f_\rho$ along $L_W$ are then Presburger definable. Summing them along a basis of $L_W$ recovers the relative values of $f_\rho$ on each fibre of $\pi:L\to L/L_W$.

The minimum on each fibre fixes the remaining additive constant. These minima form a function automatic in the induced powers, since its sublevel sets are the projections of those of $f_\rho$. The rank has dropped, and any obstruction on the quotient would lift to one on $V$. Induction on the rank gives definability of the minima, hence of each $f_\rho$ and of $f$. Taking $f$ to be the indicator of $X$ gives semilinearity.

\paragraph{Organisation.}
Sections~\ref{auto} to~\ref{last} characterise automaticity by finiteness of sections, prove Theorem~\introref{main} and give examples. Sections~\ref{geomsec} to~\ref{combine} prove Theorems~\introref{geometry} and~\introref{periodic}. Sections~\ref{alg} and~\ref{arbitrary} give an algebraic test for agreement on a subquotient and prove Theorem~\introref{finiteD}. Sections~\ref{division} to~\ref{directionsclass} treat the arithmetic applications. The proofs of Theorems~\introref{thmCM}, \introref{qthm} and~\introref{othm} are in Sections~\ref{cmsec}, \ref{quat} and~\ref{oct}, respectively. Section~\ref{arith} constructs Weil bases and Section~\ref{directionsclass} classifies the common automatic sets on quaternion and octonion orders. Appendix~\ref{jac} gives examples from Jacobi sums and Appendix~\ref{algos} contains the algorithms.

\section{Preliminaries: automaticity and invariant subspaces}\label{auto}
We view $L$ as a subgroup of $V$ and write $W_\R$ for the real span of $W\subseteq V$ in $V_\R$. For induction on the rank we include the case $L=0$, regarding its unique endomorphism as expanding and all its subsets as automatic. We write \SL\ or \EP\ if all common automatic sets of a family are semilinear or eventually periodic, respectively.

Fix a base $T$ and use a norm on $V_\R$ and its induced operator norm. Then $\sum_{j\ge1}\nn{T^{-j}}<\infty$ by the spectral radius formula. For $X\subseteq L$ and $C>0$ put
\[
X_{n,c}=\{x\in L:c+T^nx\in X\},\qquad
 \K_C(T,X)=\{X_{n,c}:n\ge0,\ c\in L,\ \nn{T^{-n}c}\le C\}.
\]
We call $X_{n,c}$ the \emph{section} of $X$ of depth $n$ and offset $c$, and $\K_C(T,X)$ its \emph{bounded kernel}. An offset at depth $n$ has \emph{bound $C$} if $\nn{T^{-n}c}\le C$. Since all norms on $V_\R$ are equivalent, finiteness of $\K_C(T,X)$ for every $C>0$ is independent of the chosen norm.

To compare bounded kernels with the formulation using window sets in~\cite[Sections~9.4 and~10.3]{CS}, choose representatives of $L/TL$ including zero. For digits $v_i$ among these representatives, the series above gives a uniform bound $\nn{T^{-n}c_0}\le C_0$ for $c_0=\sum_{i<n}T^iv_i$. Conversely, successive division writes any offset $c$ of bound $C$ as $c_0+T^nu$ with $\nn u\le C+C_0$. Thus $X_{n,c}=X_{n,c_0}-u$ with only finitely many possible $u$. Hence finiteness of the collection of sections $X_{n,c_0}$ obtained from representative digits is equivalent to finiteness of every bounded kernel, even if those digits alone do not represent every point of $L$.

The link with automata is easiest to see when we read the least significant digit first. After a prefix of length $n$ and value $c$, a suffix of value $x$ gives a word of value $c+T^nx$. Deciding whether the whole word represents a point of $X$ thus amounts to deciding whether $x\in X_{n,c}$. We use deterministic finite automata and take the empty word to represent zero. An automaton recognises $X$ if it accepts precisely the words whose values lie in $X$, so any two expansions of the same point receive the same answer. The next lemma shows that reading the most significant digit first, as in Burnett~\cite[Section~2, p.~4, and Definition~2.2]{Bur}, gives the same class of automatic sets.

\begin{samepage}\begin{lem}[Digits and kernels]\label{digits}
Every expanding $T$ admits a digit set. For any such set $\mathcal D$ and any $X\subseteq L$, the following are equivalent.
\begin{enumerate}
\item Every kernel $\K_C(T,X)$, $C>0$, is finite.
\item A finite automaton recognises $X$ reading the least significant digit first.
\item A finite automaton recognises $X$ reading the most significant digit first.
\end{enumerate}
In particular the choice of digit set does not affect automaticity.
\end{lem}\end{samepage}
\begin{proof}
We construct digits by contraction and relate prefixes to sections. For $u$ strictly between the spectral radius of $T^{-1}$ and $1$, the norm $\sum_{j\ge0}u^{-j}\nn{T^{-j}x}_2$ gives $\nn{T^{-1}}\le u$. If representatives $v$ have norm at most $\mu_0$, division sends $x$ to $T^{-1}(x-v)$ of norm at most $u(\nn x+\mu_0)<\nn x$ outside the closed ball of radius $u\mu_0/(1-u)$. Let $\mathcal D$ consist of the representatives together with all lattice points of this ball. Starting from $x$, as long as the current point lies outside the ball we subtract its representative and divide by $T$. The norm strictly decreases, and each bounded ball meets $L$ in a finite set, so after finitely many steps the current point lies in the ball and we take it as the last digit.

A prefix $w$ of length $n$ and value $c$, read low digits first, leaves the section $X_{n,c}$ of bound $C_{\mathcal D}=(\max_{v\in\mathcal D}\nn v)\sum_{j\ge1}\nn{T^{-j}}$. Under (1) the reachable sections therefore form a finite set of states, with initial state $X$. Reading $v$ takes $Y$ to $\{x:v+Tx\in Y\}$, and $Y$ is accepting precisely when $0\in Y$.

Conversely the state after $w$ determines $X_{n,c}$ since an expansion of any $x$ can be appended. For an arbitrary offset $c$ of bound $C$ take the first $n$ digits of an expansion of $c$, padding by high zeros. The prefix has value $c-T^nz$ with $\nn z\le C+C_{\mathcal D}$. Thus $X_{n,c}=X_{n,c-T^nz}-z$ with finitely many choices for $z$. Finally, since regular languages are closed under reversal, we can switch the reading order by reversing the automaton and determinising it.
\end{proof}

\paragraph{Ordinary integer bases.}
For $k\ge2$ and $X\subseteq\mathbb N^d$, ordinary base-$k$ automaticity with coordinates read in parallel is equivalent to $kI$-automaticity on $\Z^d$. In one direction we can use the signed digits $\{1-k,\ldots,k-1\}^d$ and restrict the automaton to ordinary expansions. Conversely, suppose that an automaton recognises $X$ in base $k$, reading the least significant digit first and allowing leading zeros and the empty word for zero. For $c\in\{0,\ldots,k^n-1\}^d$ the section $X_{n,c}$ lies in $\mathbb N^d$ and is determined by the state after the $n$ digits of $c$. The comparison of offsets above now gives finiteness of every bounded kernel.

Semilinearity is likewise compatible with this change of ambient lattice. A linear set contained in $\mathbb N^d$ has non-negative generators, since a negative coordinate would eventually take us outside $\mathbb N^d$.

\paragraph{Presburger arithmetic.}
Ginsburg and Spanier \cite[Theorem~1.3]{GS} give the equivalence between semilinearity and Presburger definability over $\mathbb N$. To pass to $\Z$, we write each integer variable, free or bound, as a difference of natural numbers. The resulting inverse image in $\mathbb N^{2d}$ is semilinear, so its linear image under subtraction is semilinear in $\Z^d$. Conversely the non-negative coefficients of a linear set are quantifiable in $(\Z,+,<,0,1)$.

For quantifier elimination we allow congruences modulo fixed integers. To eliminate an innermost existential quantifier, we pass to disjunctive normal form, split negated congruences into residue classes and write comparisons as weak inequalities. For each possible residue $r$ of the quantified variable modulo a common multiple $p$ of the moduli, we write the variable as $pj+r$. This leaves only bounds on $j$, given by floors and ceilings of affine forms divided by positive integers. Splitting the parameters into residue classes modulo the denominators makes the bounds affine. Existence of $j$ now amounts to comparing every lower bound with every upper bound, retaining all conditions independent of $j$. We can clear denominators and handle universal quantifiers by negation.

In applying these descriptions we shall often pass to invariant subspaces and quotients. The next lemma records how automaticity behaves under these operations.

\begin{lem}\label{trans}
Let $T$ be an expanding endomorphism of $L$. Translations and finite Boolean operations preserve $T$-automaticity. For each integer $k\ge1$, a subset of $L$ is $T$-automatic if and only if it is $T^k$-automatic. If $T'$ expands a lattice $L'$ and $\phi:L\to L'$ is additive with $\phi T=T'\phi$, then $\phi^{-1}Y$ is $T$-automatic for every $T'$-automatic subset $Y$ of $L'$.

Let $L_W=L\cap W$, where $W$ is a rational $T$-invariant subspace. The image of a $T$-automatic set under $L\to L/L_W$ is automatic for the induced map. A subset of $L_W$ automatic for $T|_{L_W}$ is $T$-automatic as a subset of $L$.
\end{lem}
\begin{proof}
We use bounded offsets, lifting them for quotients and restricting to one coset for extension. For translation by $v$ use the boundedness of $T^{-n}v$. Sections commute with Boolean operations. Every section for $T^k$ is a section for $T$. Conversely, write $n=kq+j$, $0\le j<k$. The section at depth $n$ is the inverse image under $T^j$ of a section for $T^k$ at depth $q$ and of bound $\nn{T^j}C$. If $\phi T=T'\phi$, use $\nn{(T')^{-n}\phi c}\le\nn\phi C$ for the inverse image.

Since $mx\in L_W$ for $x\in L$ and $m\ge1$ implies $x\in L_W$, the subgroup $L_W$ is saturated and $L/L_W$ is free. Restrictions and quotients remain expanding by their spectra. If $T$ is a similarity for a Euclidean norm, the two induced maps are similarities of the same factor for the restricted and quotient norms. The quotient norm is Euclidean by orthogonal projection. Write $\pi:L\to L/L_W$ and $\bar T$ for projection and induced map. For a $T$-automatic set $X\subseteq L$ and $\nn{\bar T^{-n}\bar c}\le C$ we have
\[
 \{y:\bar c+\bar T^ny\in\pi X\}
 =\bigcup_{\substack{\pi c=\bar c\\ \nn{T^{-n}c}\le C'}}
 \pi\{x:c+T^nx\in X\}
\]
with $C'=\nn s C+\rho_W$ for any real linear section $s$ of $\pi$ and covering radius $\rho_W$ of $L_W$ in $W_\R$. Indeed for $y$ on the left lift $\bar c+\bar T^ny$ to $z\in X$ and $y$ to $x\in L$. Then $T^{-n}z-x-s(\bar T^{-n}\bar c)\in W_\R$. Adjust $x$ by $L_W$ to bound this vector by $\rho_W$ and take $c=z-T^nx$. The reverse inclusion is immediate. Only finitely many unions of projected sections occur.

Restriction to $L_W$ follows from the inverse-image assertion applied to the inclusion. Conversely, view $X\subseteq L_W$ as a subset of $L$. If $c+T^nx\in X$, then $\pi x=-\bar T^{-n}\pi c$. Since $\nn{\pi x}\le\nn\pi C$, only finitely many quotient lattice points are possible. Choose a fixed lift $x_0$ for each of them. The section, if non-empty, is $x_0$ plus a section on $L_W$ with offset $c+T^nx_0\in L_W$ and bound $C+\nn{x_0}$.
\end{proof}

\begin{lem}[Lattice traces of subspaces]\label{tracelem}
For a rational subspace $W\subseteq V$ and any expanding endomorphism $T$ of $L$,
\begin{equation}\tag{Trace}\label{tracecriterion}
       L_W\text{ is }T\text{-automatic}
       \quad\Longleftrightarrow\quad T^nW=W\text{ for some }n\ge1 .
\end{equation}
\end{lem}
\begin{proof}
If $T^nW=W$, then $L_W$ is the whole lattice for $T^n|_{L_W}$, hence automatic for it, and Lemma~\ref{trans} shows that it is $T^n$-automatic as a subset of $L$, hence $T$-automatic. Conversely, the zero-offset sections $\{x\in L:T^kx\in L_W\}=L\cap T^{-k}W$, $k\ge0$, have bound zero, so only finitely many of them occur by Lemma~\ref{digits}. Two of them coincide. Taking rational spans gives $T^{-k}W=T^{-k'}W$ for some $k<k'$, hence $T^{k'-k}W=W$.
\end{proof}

\paragraph{Functions with finite image.}
Taking successive differences of indicators leads us to integer-valued functions with finite image. We call a function $f:L\to\Z$ with finite image \emph{$T$-automatic} if all its level sets are $T$-automatic. Equivalently, for each $C>0$ the family $\K_C(T,f)$ of sections $x\mapsto f(c+T^nx)$ with $\nn{T^{-n}c}\le C$ is finite, by Lemma~\ref{digits} applied to each level set. By Lemma~\ref{trans} this property is unchanged on passing to powers and is preserved by translations, differences and precomposition with maps intertwining the bases. We call such a function $f$ \emph{Presburger definable} if all its level sets are Presburger definable. For $v\in L$ put $\Delta_v f(x)=f(x+v)-f(x)$. It again has finite image, and each of its level sets is a finite union of sets $(Y-v)\cap Y'$, where $Y,Y'$ are level sets of $f$.

\subsection{Obstructions for arbitrary families}\label{obstrdef}
Let $\T$ be a non-empty, possibly infinite family of expanding similarities on $L$, and fix $B\in\T$. An \emph{obstruction} is a pair of rational spaces $U\subsetneq W\subseteq V$ such that each $T\in\T$ shares a power with $B$ on $W/U$, both powers preserving $U,W$. The choice of $B$ does not affect the definition. Indeed, if $T^a=B^b$ and $A^u=B^v$ on $W/U$, then $T^{av}=A^{ub}$ there.

For a finite list of at least two bases, taking a common multiple of the exponents on $B$ makes an obstruction equivalent to failure of the following condition, which appears in Theorem~\introref{main} of the introduction.
\begin{itemize}
\item[\sq] There are no positive powers, one of each base, that agree on a non-zero common rational subquotient of $V$.
\end{itemize}
For an infinite family this common multiple need not exist. For example, the maps $2^jI$, $j\ge1$, share powers in pairs but have no power common to the whole family.

\section{Orbits and passage to quotients}\label{obst}
Agreement on a subquotient gives rise to a non-semilinear common automatic set by lifting a single orbit. We then show why the subquotient formulation of \sq\ is suited to induction on the rank. It ensures that the condition passes to quotients.

\begin{lem}[An orbit and its lift]\label{orbitlift}
Let $\Phi$ be an expanding similarity of a lattice $L'$ of positive rank and let $w\in L'$ be non-zero. The forward orbit $\mathcal O_w=\{\Phi^jw:j\ge0\}$ is $\Phi$-automatic and is not semilinear. Consequently, suppose that positive powers $T_i^{n_i}$ of finitely many expanding similarities $T_i$ of $L$ preserve rational subspaces $U\subsetneq W\subseteq V$ and induce the same map $\Phi$ on $L_W/L_U$. Then for every non-zero class $w$ the inverse image of $\mathcal O_w$ in $L_W$, viewed in $L$, is automatic in every $T_i$ and is not semilinear.
\end{lem}
\begin{proof}
In a section with offset $c$ and depth $n$, terms $j\ge n$ contribute $\mathcal O_w-\Phi^{-n}c$ if the shift is integral and nothing otherwise. For $j<n$ the candidates $\Phi^{j-n}w-\Phi^{-n}c$ stay bounded for fixed kernel bound. In either case there are only finitely many possible contributions to the section, which proves automaticity. The orbit is infinite by expansion and has only $O(\log r)$ points in a ball of radius $r$ about zero. Every infinite semilinear set contains a progression with at least a constant times $r$ points there for large $r$.

For the second assertion, $\Phi$ is an expanding similarity of the quotient lattice by the proof of Lemma~\ref{trans}. The inverse image of $\mathcal O_w$ in $L_W$ is automatic for each $T_i^{n_i}|_{L_W}$. Viewed in $L$, it is $T_i^{n_i}$-automatic, and hence it is $T_i$-automatic, all by Lemma~\ref{trans}. Its image under the projection $L_W\to L_W/L_U$ is $\mathcal O_w$. A semilinear subset of $L$ contained in $L_W$ has its base points and generators in $L_W$, and linear images of semilinear sets are semilinear. Thus the lifted set cannot be semilinear.
\end{proof}

\begin{lem}[Passage to powers and quotients]\label{inherit}
Let $T_0,\ldots,T_{h-1}$, $h\ge2$, be expanding similarities of $L$ satisfying \sq. Suppose that powers $T_i^{a_i}$, $a_i\ge1$, preserve a rational subspace $W_0\subsetneq V$. Then the maps induced by the $T_i^{a_i}$ on $L/(L\cap W_0)$ are expanding similarities satisfying \sq. The case $W_0=0$ shows that \sq\ passes to positive powers.
\end{lem}
\begin{proof}
The induced maps are expanding similarities by the proof of Lemma~\ref{trans}, and the quotient has positive rank. Let $\pi:V\to V/W_0$. If for some $b_i\ge1$ the $b_i$th powers of the induced maps agree on $\bar W/\bar U$ with $\bar U\subsetneq\bar W$, then $T_i^{a_i b_i}$ preserve $\pi^{-1}\bar U$ and $\pi^{-1}\bar W$ and agree on their quotient. This contradicts \sq\ for the original maps.
\end{proof}

\section{Local periods}\label{local}
Our use of local periods follows the approach of Krebs~\cite{Krebs} and Muchnik~\cite{Muc}. The first step is to compare two points that the automata cannot distinguish.
We adapt the arguments of \cite[Corollary~4 and Lemma~15]{BFY} and \cite[Lemma~3.10 and proof of Theorem~4.1]{Bur}. In the latter, independence of the expansion factors makes the difference of the two powers invertible. Here we may need several differences, each of which can be singular. We shall choose the powers simultaneously while allowing the index of the second map to depend on the vector.
Throughout this section $d=\dim V\ge1$. We use a single Euclidean norm for all estimates, even if none of the bases is a similarity for that norm. At this stage we need only the case $U=0$ of \sq.

\begin{lem}[Orbits in a finite union of subspaces]\label{orbit}
Let $\Sigma$ be a linear map of a finite-dimensional rational vector space. Suppose that the orbit $\mathcal O_x=\{\Sigma^jx:j\ge1\}$ is contained in the union of finitely many rational subspaces $\Xi_i$. There are $j_0,q\ge1$ and a single $\Xi_i$ such that
\[
                        \Sigma^{j_0+kq}x\in \Xi_i\qquad(k\ge0).
\]
\end{lem}
\begin{proof}
We refine the cover until the image of each piece lies in a single piece, then follow a cycle. Whenever the part of the orbit in one of these subspaces can be covered by finitely many proper rational subspaces of it, we replace it by such a cover, omitting subspaces disjoint from the orbit. Every branch has strictly decreasing dimension and each step produces only finitely many children. This gives a finite cover by spaces $\Theta_i$, each contained in some $\Xi_j$, such that $\mathcal O_x\cap \Theta_i$ cannot be covered by finitely many proper rational subspaces of $\Theta_i$. Since $\Sigma\mathcal O_x\subseteq\mathcal O_x$, the spaces $\Theta_i\cap \Sigma^{-1}\Theta_k$, as $k$ varies, cover $\mathcal O_x\cap \Theta_i$. Thus for each $i$ there is a $k$ with $\Sigma \Theta_i\subseteq \Theta_k$.

Following these inclusions we reach a cycle. Thus for some $\Theta_i$ and $q\ge1$ we have $\Sigma^q\Theta_i\subseteq \Theta_i$. Take $\Sigma^{j_0}x\in \Theta_i$. All the indicated iterates lie in $\Theta_i$, hence in any one of the original spaces containing it.
\end{proof}

We seek a single exponent $j$ such that, for each test vector $w$, some $i>0$ gives $\mathsf X_i^jw\ne\mathsf X_0^jw$. The index $i$ may depend on $w$. We need a bound on $j$ before approximating the powers. The next lemma gives this bound in contrapositive form.

\begin{lem}[Algebraic bound]\label{bound}
Let $\mathsf X_0,\ldots,\mathsf X_{h-1}$ be invertible rational maps of $V$, with $h\ge2$. Let $\mathcal V\subset V\setminus\{0\}$ be finite and non-empty. Suppose that for each
\[
                    1\le j\le \nu_0=(hd)^{2|\mathcal V|}
\]
there is a $w\in \mathcal V$, possibly depending on $j$, with $\mathsf X_0^jw=\cdots=\mathsf X_{h-1}^jw$. Then for some $q\ge1$ the maps $\mathsf X_i^q$ agree on a non-zero common invariant rational subspace.
\end{lem}
\begin{proof}
We extend the finite hypothesis by a linear recurrence, then use Lemma~\ref{orbit} to fix a vector. In a lattice basis put
\[
 u_j=\prod_{w\in \mathcal V}\left(\sum_{i=1}^{h-1}\sum_{\ell=1}^{d}
              \big((\mathsf X_i^jw)_\ell-(\mathsf X_0^jw)_\ell\big)^2\right).
\]
Let $\Psi=\bigoplus_i \mathsf X_i$ act on $V^h$ and write $z_w=(w,\ldots,w)\in V^h$, so that $\Psi^jz_w=(\mathsf X_0^jw,\ldots,\mathsf X_{h-1}^jw)$. For $y=(y_0,\ldots,y_{h-1})\in V^h$ the coordinates $\vartheta_{i\ell}(y)=(y_i-y_0)_\ell$ are linear forms on $V^h$, and
\[
 \vartheta=\sum_{i=1}^{h-1}\sum_{\ell=1}^{d}\vartheta_{i\ell}\otimes\vartheta_{i\ell}
\]
is a linear form on $V^h\otimes V^h$. The factor of $u_j$ indexed by $w$ is $\vartheta(y\otimes y)$ with $y=\Psi^jz_w$. Fix an order on $\mathcal V$. Since $\Psi^jz\otimes\Psi^jz'=(\Psi\otimes\Psi)^j(z\otimes z')$, the product of all the factors is the value of one linear form,
\[
 u_j=\vartheta^{\otimes|\mathcal V|}\Big((\Psi^{\otimes 2|\mathcal V|})^j Z\Big),\qquad
 Z=\bigotimes_{w\in \mathcal V}z_w^{\otimes 2}.
\]
The space $(V^h)^{\otimes2|\mathcal V|}$ has dimension $\nu_0$. By Cayley--Hamilton the sequence satisfies the order-$\nu_0$ recurrence given by the characteristic polynomial of $\Psi^{\otimes 2|\mathcal V|}$. It holds starting at $j=1$, so $u_1=\cdots=u_{\nu_0}=0$ gives $u_j=0$ for all $j\ge1$ without using $u_0$.

So far, for each $j$ some $w\in\mathcal V$ satisfies $\mathsf X_0^jw=\cdots=\mathsf X_{h-1}^jw$, but $w$ may depend on $j$. To obtain a single vector along a whole progression of exponents, we keep track of the index $w$. On $\bigoplus_{w\in \mathcal V} V^h$ let $\Sigma$ act as $\Psi$ on each summand and put $x=(z_w)_{w\in \mathcal V}$. Since a sum of squares in $\Q$ vanishes only when each term vanishes, the orbit of $x$ lies in the union of the subspaces $\Xi_w$ on which the $h$ coordinates in summand $w$ agree. By Lemma~\ref{orbit} there is a fixed $w$ with
\[
         \mathsf X_0^{j_0+kq}w=\cdots=\mathsf X_{h-1}^{j_0+kq}w\qquad(k\ge0).
\]
These vectors are non-zero by invertibility. On their rational span all the $\mathsf X_i^q$ send each generator to the next, proving the claim.
\end{proof}

Let $T_0,\ldots,T_{h-1}$, $h\ge2$, be expanding similarities of $L$. Write $t_i$ for the expansion factor of $T_i$ and $O_i=T_i/t_i$. Taking $T_0$ as reference, we shall use Lemma~\ref{bound} to separate all test vectors with a single choice of exponents.
We say that $T_0,\ldots,T_{h-1}$ have the \emph{comparison property} if for every non-empty finite $\mathcal V\subset L\setminus\{0\}$ and every $\eps>0$ there are positive integers $n,m_1,\ldots,m_{h-1}$ such that, writing $\Delta_i=T_i^{m_i}-T_0^n$ for $1\le i<h$,
\[
 \max_{1\le i<h}\nn{\Delta_i}<\eps t_0^n,\qquad
 \forall w\in \mathcal V\ \exists i\in\{1,\ldots,h-1\}\quad \Delta_iw\ne0 .
\]
\begin{lem}\label{avoid}
For $T_0,\ldots,T_{h-1}$ the comparison property is equivalent to the case $U=0$ of \sq. When these conditions hold, for every integer $n_0\ge1$ the exponents $n,m_1,\ldots,m_{h-1}$ can be chosen all at least $n_0$.
\end{lem}
\begin{proof}
Assume the case $U=0$ of \sq. We approximate the factors and rotations together, allowing a bounded multiplier to separate the test vectors. Write $\{x\}=x-\lfloor x\rfloor$. Put $\lambda_i=\log t_0/\log t_i$ for $i>0$ and fix $\nu_0=(hd)^{2|\mathcal V|}$ before choosing the powers. The integer powers of each $O_i$ have compact closure in the general linear group, since $O_i$ is orthogonal for its own metric. Consider the sequence
\[
           \Big(O_0^k,\big(\{k\lambda_i\},O_i^{\lfloor k\lambda_i\rfloor}\big)_{1\le i<h}\Big).
\]
Viewing the fractional parts as points of $[0,1]$, we obtain by compactness a convergent subsequence indexed by $k_1<k_2<\cdots$. After thinning we may assume $k_{s+1}-k_s\ge s$. For two consecutive indices $k=k_s$ and $k'=k_{s+1}$ put
\[
 n=k'-k,\qquad m_i=\lfloor k'\lambda_i\rfloor-\lfloor k\lambda_i\rfloor\quad(1\le i<h).
\]
As $s\to\infty$ we have $n\to\infty$. Moreover $m_i-n\lambda_i=\{k\lambda_i\}-\{k'\lambda_i\}\to0$, so $m_i\to\infty$ and $t_i^{m_i}/t_0^n=t_i^{m_i-n\lambda_i}\to1$. In each matrix coordinate, multiplying the term at $k'$ by the inverse of the term at $k$ gives $O_0^n$ or $O_i^{m_i}$. These matrices tend to $I$ since the limits are invertible. Hence $t_0^{-n}T_0^n=O_0^n$ and $t_0^{-n}T_i^{m_i}=(t_i^{m_i}/t_0^n)O_i^{m_i}$ tend to $I$. Since $\nu_0$ was fixed in advance, their $j$th powers also tend to $I$ for $1\le j\le\nu_0$. We can therefore choose $s$ so that
\[
            \nn{T_i^{jm_i}-T_0^{jn}}<\eps t_0^{jn}
               \qquad(1\le i<h,\ 1\le j\le \nu_0).
\]
By Lemma~\ref{bound}, there is a single $j$ such that for every $w\in \mathcal V$ at least one of these differences does not kill $w$. Otherwise further powers of $T_0^n,T_1^{m_1},\ldots,T_{h-1}^{m_{h-1}}$ would agree on a common non-zero invariant subspace, contrary to \sq\ with $U=0$. Replace $n,m_i$ by $jn,jm_i$ for this single $j$.

Conversely, assume the comparison property. Suppose that powers $T_i^{a_i}$, $a_i\ge1$, preserve a non-zero rational subspace $W$ and have there a common restriction $\Phi$, invertible on $W$. Fix $0\ne w\in L\cap W$ and apply the comparison property to $\{w\}$ with $\eps\to0$. Passing to a subsequence, write $n=qa_0+r$ with $r$ fixed, $0\le r<a_0$, and put $s_i=m_i-qa_i\in\Z$. As maps from $W_\R$ to $V_\R$, with negative powers taken on $V_\R$,
\[
 (T_i^{m_i}-T_0^n)|_W\,\Phi^{-q}=T_i^{s_i}|_W-T_0^r|_W .
\]
In the similarity norm of $T_0$ we have $\nn{\Phi^{-q}}=t_0^{-qa_0}$, so the left side has norm at most a constant times $\eps t_0^{r}$ and tends to zero. Thus $T_i^{s_i}|_W\to T_0^r|_W$. In the similarity norm of $T_i$ the operators $T_i^{s_i}|_W$ have norm exactly $t_i^{s_i}$, which therefore converges to a positive number. Hence each $s_i$ is eventually constant, and eventually $T_i^{s_i}|_W=T_0^r|_W$ for all $i$ at once. Composing with $\Phi^q$, every $\Delta_i$ then kills $w$, a contradiction.
\end{proof}

For a non-empty finite $S\subset L\setminus\{0\}$ put $r_S=\sum_{v\in S}\nn v$. Call $f$ \emph{locally $S$-periodic} if, for all but finitely many $z\in L$, some $v\in S$ satisfies $f(x+v)=f(x)$ whenever $x,x+v$ lie in the closed ball of radius $r_S$ about $z$. The period may depend on $z$.

The choice of radius comes from Muchnik's criterion~\cite[Theorem~4, p.~1438]{Muc}, also discussed in~\cite[Theorem~4.2]{Bur}. Muchnik uses the sum of the lengths of the possible periods, measured in the $\ell^1$ norm~\cite[p.~1434]{Muc}, and assumes definability of the sections obtained by fixing one coordinate. The next lemma uses his observation that passing to a difference allows one to reduce the radius~\cite[p.~1438]{Muc}.

\begin{lem}[Differences of locally periodic functions]\label{shrink}
Let $f:L\to\Z$ have finite image and be locally $S$-periodic, and let $v\in S$. If $S=\{v\}$, then $\Delta_v f$ vanishes outside a finite set. Otherwise $\Delta_v f$ is locally $(S\setminus\{v\})$-periodic.
\end{lem}
\begin{proof}
If $S=\{v\}$, take $x$ as the centre of the ball. Otherwise put $S'=S\setminus\{v\}$ and $g=\Delta_v f$. Shrink the ball about the same centre to radius $r_{S'}=r_S-\nn v$. Each point in the smaller ball and its translate by $v$ lie in the original ball. If the original period was $v$, then $g$ vanishes on the smaller ball and any member of $S'$ will do. If it was $u\ne v$, apply periodicity in $u$ to both terms of the difference whenever $x,x+u$ lie in the smaller ball.
\end{proof}

\begin{prop}\label{loc}
Suppose that $T_0,\ldots,T_{h-1}$ have the comparison property. If $f:L\to\Z$ has finite image and is automatic in every $T_i$, then $f$ is locally $S$-periodic for some non-empty finite $S\subset L\setminus\{0\}$.
\end{prop}
\begin{proof}
To extend agreement at two points to a whole ball, we first fix the kernel bound $C$. Once the pairs of points have been chosen, we can take $\eps$ small enough to control both the radius of the ball and the changes of offset.

Let $\kappa\ge1$ bound the norms of all integer powers of the $O_i$ and $r_0$ be a covering radius of $L$. Put $\mu=\kappa r_0+2$, $C=2\kappa(\mu+1)$. For each base $T$ assign to $u\in L$ the type
\[
                 \sigma_T(u)=(g(u))_{g\in\K_C(T,f)}.
\]
Points of the same type may replace one another in any section of bound $C$ for that base. For each $T_0$-type $\tau$ occurring infinitely often choose two different points $u_\tau,v_\tau$ of this type whose types also agree in every other base. This is possible since the tuples of types form a finite set. Put $w_\tau=v_\tau-u_\tau$. Apply the comparison property to the list of $w_\tau$ with
\[
 \eps<1/(2\kappa),\qquad \eps\Big(1+\sum_\tau(\nn{u_\tau}+\nn{w_\tau})\Big)<1.
\]
For each $\tau$ fix $i=i(\tau)>0$ with $p_\tau=\Delta_iw_\tau\ne0$. Let $S=\{p_\tau\}_\tau$. Then $r_S<t_0^n$ and $\nn{T_i^{-m_i}}\le2\kappa t_0^{-n}$ since $\nn{T_i^{m_i}x}\ge t_0^n(\kappa^{-1}-\eps)\nn x$.

Given $z\in L$, choose $u\in L$ within $r_0$ of $T_0^{-n}z$. Since $\nn{T_0^nu-z}\le \kappa t_0^nr_0$ and $n$ is fixed, only finitely many centres can give a point $u$ in any fixed finite set. Thus we may assume that $\tau=\sigma_{T_0}(u)$ occurs infinitely often. This fixes $i=i(\tau)$ for the whole ball. For $x\in L$ with $\nn{x-z}\le r_S$ put $c=x-T_0^nu$ and $e=c-\Delta_i u_\tau$. Then
\[
 \nn c\le(\kappa r_0+1)t_0^n,\qquad \max(\nn e,\nn{c+p_\tau})\le \mu t_0^n.
\]
Thus $\nn{T_0^{-n}c},\nn{T_i^{-m_i}e},\nn{T_0^{-n}(c+p_\tau)}$ are all at most $C$. Since $T_0^nu_\tau+c=T_i^{m_i}u_\tau+e$ and $T_i^{m_i}v_\tau+e=T_0^nv_\tau+c+p_\tau$, changing bases twice gives
\begin{align*}
 f(x)&=f(T_0^nu+c)=f(T_0^nu_\tau+c)=f(T_i^{m_i}u_\tau+e)\\
     &=f(T_i^{m_i}v_\tau+e)=f(T_0^nv_\tau+c+p_\tau)=f(T_0^nu+c+p_\tau)=f(x+p_\tau).
\end{align*}
The second and sixth equalities use the common $T_0$-type of $u,u_\tau,v_\tau$ with the offsets $c$ and $c+p_\tau$, and the fourth the common $T_i$-type of $u_\tau,v_\tau$ with the offset $e$.
\end{proof}
\section{Recovering a function from its differences}\label{recsec}
Let $f:L\to\Z$ have finite image. In the proof of Theorem~\introref{main} we shall find a non-zero $v$ for which $\Delta_v f$ is Presburger definable. We show how to recover $f$ once the problem has been solved in smaller rank. For this step it suffices that the bases be expanding. Put
\[
 \pr(f)=\{v\in L:\Delta_v f\text{ is Presburger definable}\},\qquad
 W(f)=\spn\pr(f).
\]
The identity $\Delta_{u+v}f(x)=\Delta_u f(x+v)+\Delta_v f(x)$ and the corresponding identity for $-v$ show that $\pr(f)$ is a subgroup.

\begin{lem}\label{stab}
For any expanding endomorphism $T$, if $f$ is $T$-automatic, then $T^rW(f)=W(f)$ for some $r\ge1$.
\end{lem}
\begin{proof}
We show that the inverse images of $W(f)$ are determined by finite sets of sections. At depth $n$ choose representatives $c$ of $L/T^nL$ with $\nn{T^{-n}c}\le r_0$, where $r_0$ is a covering radius of $L$. This is done by subtracting a lattice point from $T^{-n}c$ and changing $c$ accordingly. For $g_c(x)=f(c+T^nx)$ we have
\[
 \bigcap_c\pr(g_c)=\{v\in L:T^nv\in\pr(f)\},\qquad
 \bigcap_c W(g_c)=T^{-n}W(f).
\]
Indeed, $\Delta_v g_c(x)=(\Delta_{T^nv} f)(c+T^nx)$. We may restrict a Presburger definable function to each coset and, conversely, recover its level sets by taking finite unions of affine images. This proves the first equality. To obtain the second by taking rational spans, we use the fact that a vector in the span of each of finitely many subgroups has a common positive multiple in all of them. Likewise, if $T^nv\in W(f)$, some multiple of $v$ belongs to $L$ and has image in $\pr(f)$.

Since all $g_c$ belong to the finite family $\K_{r_0}(T,f)$, the spaces $T^{-n}W(f)$ take only finitely many values. Two equal spaces at different depths give the result.
\end{proof}

Lemma~\ref{stab} supplies a quotient on which powers of the bases act. To recover relative values on a fibre, we must also sum differences over segments of variable length.
\begin{lem}\label{sum}
Let $g:L\to\Z$ be Presburger definable with finite image and let $\delta\in L$. The function
\[
             (x,n)\longmapsto\sum_{0\le j<n}g(x+j\delta),\qquad n\in\mathbb N,
\]
has a Presburger definable graph.
\end{lem}
\begin{proof}
For each value $a$ of $g$ it suffices to count the integers $0\le j<n$ for which $g(x+j\delta)=a$. We then multiply each count by the constant $a$ and add.

By the elimination procedure of Section~\ref{auto}, the condition on $j$ is a Boolean combination of linear inequalities and congruences with fixed moduli. Including $0\le j<n$ among the inequalities and taking a common multiple $p$ of the moduli, we split into disjoint cases according to the truth values of the inequalities and the residues of all variables modulo $p$.

For fixed $x,n$, each case that can occur gives a bounded interval of integers intersected with a residue class modulo $p$. Its endpoints are obtained by taking maxima, minima and integer quotients by positive constants. All these operations are Presburger definable. If $l$ is the first integer in the given class at or above the lower endpoint and $u$ is the upper endpoint, the count is $\max(0,1+\lfloor(u-l)/p\rfloor)$. Inconsistent cases contribute zero. Only one integer variable is counted, and all coefficients multiplying the counts are constants.
\end{proof}

\begin{prop}\label{rec}
Let $f:L\to\Z$ have finite image and be automatic for each expanding map $T_i$ in a finite non-empty family. Suppose $W=W(f)\ne0$ and put $L_W=L\cap W$. For each $i$ choose $n_i\ge1$ with $T_i^{n_i}W=W$. If every subset of $L/L_W$ automatic for all the maps induced by these $T_i^{n_i}$ is semilinear, then $f$ is Presburger definable.
\end{prop}
\begin{proof}
We recover relative values on each fibre by summing differences, then fix the additive constant by finding the minimum on the quotient. Lemma~\ref{stab} allows us to choose the powers separately. By Lemma~\ref{trans} we may use the powered maps as bases throughout the proof. Since $\pr(f)$ spans $W$, it has finite index in $L_W$. Choose $k\ge1$ with $kL_W\subseteq\pr(f)$. Choose one representative $\rho$ of each class in $L/kL$ and put
\[
                          f_{\rho}(x)=f(\rho+kx).
\]
By Lemma~\ref{trans}, $f_{\rho}$ is automatic in all the bases since multiplication by $k$ commutes with each of them. Now $\Delta_\delta f_{\rho}(x)=(\Delta_{k\delta}f)(\rho+kx)$ is Presburger definable for every $\delta\in L_W$. This is why we first split $L$ into cosets of $kL$.

Choose a basis $b_1,\ldots,b_t$ of $L_W$. We claim that the relation
\[
                  y-x\in L_W,\qquad f_{\rho}(y)-f_{\rho}(x)=z
\]
is Presburger definable. Write $y-x=\sum_i z_i b_i$ and go from $x$ to $y$ one direction at a time. The starting points of the successive segments are affine functions of $x$ and the $z_i$. For $z_i\ge0$ the change in $f_{\rho}$ along the $i$th segment is the sum in Lemma~\ref{sum} with $g=\Delta_{b_i}f_{\rho}$. For $z_i<0$ traverse the segment in reverse and change the sign. We can now quantify over the $z_i$ and the changes along the segments and require that the changes add up to $z$.

It remains to determine one value on each coset. Write $\pi:L\to L/L_W$ for the projection and put
\[
                        m(q)=\min_{\pi y=q}f_{\rho}(y).
\]
The minimum exists since $f_{\rho}$ has finite image. For each integer $a$, the set $\{m\le a\}=\pi\{f_{\rho}\le a\}$ is automatic in all induced bases by Lemma~\ref{trans}. By hypothesis each of these sets is semilinear. Since $m$ has finite image and $\{m=a\}=\{m\le a\}\setminus\{m\le a-1\}$, the function $m$ is Presburger definable, and so is $m\circ\pi$ since $\pi$ is linear in lattice coordinates. So far we have used only the differences on a fibre and the projections of sublevel sets. In particular we have not assumed the graph of $f_{\rho}$ to be definable. Now
\[
           f_{\rho}(x)=m(\pi x)+\max_{y-x\in L_W}\big(f_{\rho}(x)-f_{\rho}(y)\big).
\]
Write $R(x,y,z)$ for the relation proved definable above. Then $E(x,z)\Leftrightarrow\exists y\,R(y,x,z)$ expresses that $z=f_\rho(x)-f_\rho(y)$ for some $y$ in the fibre of $x$. The graph of the maximum is defined by $E(x,z)\wedge\neg\exists t\,(t>z\wedge E(x,t))$. Adding $m(\pi x)$ gives the graph of $f_\rho$. Taking the union over the finitely many cosets of $kL$ gives the graph of $f$.
\end{proof}

\section{The semilinearity theorem}\label{ind}
We now recall and prove Theorem~\introref{main}. The necessity of \sq\ follows from Lemma~\ref{orbitlift}. For sufficiency we combine Proposition~\ref{loc}, Proposition~\ref{rec} and Lemma~\ref{inherit} in an induction on the rank.
\begin{samepage}\begin{lthm}[Semilinearity]\label{main}
Let $T_0,\ldots,T_{h-1}$, $h\ge2$, be expanding similarities of a lattice $L$ of positive rank. Every subset of $L$ automatic in all these bases is semilinear if and only if the following condition holds.
\begin{itemize}
\item[\sq] There are no positive powers, one of each base, that agree on a non-zero common rational subquotient of $V$.
\end{itemize}
\end{lthm}\end{samepage}
\begin{proof}
If \sq\ fails, Lemma~\ref{orbitlift} gives a common automatic set which is not semilinear. For the converse we argue by induction on the rank, for all finite lists of at least two expanding similarities satisfying \sq\ and all integer-valued functions with finite image automatic in all the bases. Taking indicators then gives \SL. In rank zero every function is constant. Suppose the rank is positive and the result holds in all smaller ranks.

By Lemma~\ref{avoid} the bases have the comparison property, so by Proposition~\ref{loc} it suffices to consider locally $S$-periodic functions. At this rank we prove by induction on $|S|\ge1$ that every locally $S$-periodic function automatic in all the bases is Presburger definable. Both the initial step and the induction step will end by applying Proposition~\ref{rec} in conjunction with the hypothesis on smaller ranks. Choose $v\in S$. If $S=\{v\}$, then $\Delta_v f$ vanishes outside a finite set by Lemma~\ref{shrink}.

Otherwise put $S'=S\setminus\{v\}$ and $g=\Delta_v f$. The function $g$ is automatic in all the bases, and it is locally $S'$-periodic by Lemma~\ref{shrink}. Induction on $|S|$ now shows that $g$ is Presburger definable.

In either case $0\ne v\in\pr(f)$, so $W(f)\ne0$. If $W(f)=V$, the quotient in Proposition~\ref{rec} has rank zero and the hypothesis there holds trivially. Otherwise the quotient has strictly smaller positive rank. Here we need the full subquotient condition. Even agreement on a non-zero subspace of $V/W(f)$ would lift to agreement on some $W^\prime/W(f)$ with $W(f)\subsetneq W^\prime\subseteq V$. By Lemma~\ref{inherit} the induced powers satisfy \sq\ and are expanding similarities, each for its own quotient norm. The induction hypothesis on the rank therefore applies on $L/L_{W(f)}$, and Proposition~\ref{rec} gives Presburger definability of $f$.
\end{proof}

\section{Special cases and examples}\label{last}
The examples illustrate how much information is needed to test \sq. We begin with expansion factors and eigenvalues, then examine the role of quotients and the difference between testing pairs and testing the whole family.
\subsection{The expansion factors and the eigenvalues}
Let $A,B$ be expanding similarities of factors $a,b$, respectively. Agreement of $A^r,B^s$ on a non-zero subquotient forces $a^r=b^s$ by the induced spectrum. Hence multiplicative independence of the factors gives \sq, and Theorem~\ref{main} yields the semilinearity conclusion of~\cite[Theorem~4.1]{Bur} for any such pair of similarities.

For commuting $A,B$, condition \sq\ holds exactly when $\alpha^r\ne\beta^s$ for all $r,s\ge1$ for every pair of eigenvalues $(\alpha,\beta)$ belonging to a common complex eigenvector. Indeed the similarities are simultaneously diagonalisable over $\mathbb C$. A singular $A^r-B^s$ has a non-zero rational kernel invariant under both maps, whereas an invertible difference cannot send $W$ into a proper subspace of $W$.

\subsection{Why invariant subspaces alone do not suffice}\label{quotex}
On $\Z\oplus\Z^2$ put
\[
 \mathsf R_5=\begin{pmatrix}3&-4\\4&3\end{pmatrix},\qquad e=\binom10,\qquad
 \mathsf P(t,x)=(t,x+te).
\]
Let $A=\operatorname{diag}(5,\mathsf R_5)$ and $B=\mathsf P\operatorname{diag}(5,\mathsf R_5^{\mathsf t})\mathsf P^{-1}$. These are integral similarities of factor $5$, for the usual norm and the norm $z\mapsto\nn{\mathsf P^{-1}z}$, respectively. On the quotient by the plane $t=0$ both act by multiplication by $5$. Thus the set
\[
                    \{(t,x):t=5^j,\ j\in\mathbb N\}
\]
is automatic in both bases. Its projection onto the first coordinate shows that it is not semilinear.

Suppose, however, that $A^r$ and $B^s$ agreed on a non-zero common invariant subspace. Comparing expansion factors would give $5^r=5^s$, hence $r=s$. If $\theta$ is the angle of $\mathsf R_5/5$, then $2\cos\theta=6/5$. If $\theta/\pi$ were rational, $2\cos\theta$ would be a sum of two roots of unity and hence an algebraic integer. Thus $\theta/\pi$ is irrational. On the plane $t=0$ the difference $\mathsf R_5^r-(\mathsf R_5^{\mathsf t})^r$ is invertible since $\sin(r\theta)\ne0$. The subspace would therefore project injectively into the one-dimensional quotient and would itself be a line. This is impossible, since the unique real invariant lines of $A^r$ and $B^r$ are spanned by $(1,0,0)$ and $(1,1,0)$, respectively.

\subsection{Three bases for which no pair suffices}\label{triple}
Let $\alpha=2+i$, $\beta=2-i$. On $\Z[i]^3$ take
\[
 T_0=\operatorname{diag}(\beta,\alpha,\alpha),\quad
 T_1=\operatorname{diag}(\alpha,\beta,\alpha),\quad
 T_2=\operatorname{diag}(\alpha,\alpha,\beta).
\]
Every pair agrees on a coordinate line over $\Q(i)$ and fails \sq. All three have factor $\sqrt5$. Equality on a non-zero common subquotient would therefore require the same exponent $n$ for each. Both differences $T_1^n-T_0^n$ and $T_2^n-T_0^n$ would send $W$ into $U$, and so would their sum
\[
             (\alpha^n-\beta^n)\operatorname{diag}(2,-1,-1).
\]
This is invertible since $\alpha/\beta=(3+4i)/5$ is not a root of unity in $\Q(i)$. Hence \sq\ for the three bases holds. In particular every set automatic in all three bases is semilinear, although this conclusion fails for each pair. A coordinate line is automatic in all three bases and is not eventually periodic.

\subsection{An obstruction strictly inside the space}
Can one always take $U=0$ or $W=V$? For a finite family take powers agreeing on $W/U$. On a one-dimensional $U$ or $V/W$ they act by their common expansion factor up to sign, so their squares agree there. Excluding both alternatives requires successive dimensions at least $2,1,2$, hence rank at least five.

On $\Z^2\oplus\Z\oplus\Z^2$ use $\mathsf R_5,e$ from Section~\ref{quotex} and put
\[
 \begin{aligned}
 \mathsf P(u,t,v)&=(u+te,t+e^{\mathsf t}v,v),\\
 A&=\operatorname{diag}(\mathsf R_5,5,\mathsf R_5),\qquad
 B=\mathsf P\operatorname{diag}(\mathsf R_5^{\mathsf t},5,\mathsf R_5^{\mathsf t})\mathsf P^{-1}.
 \end{aligned}
\]
The unimodular $\mathsf P$ gives integral similarities of factor $5$ for the usual norm and $z\mapsto\nn{\mathsf P^{-1}z}$. For $U$ the first plane and $W$ given by $v=0$, both act by $5$ on $W/U$, giving the non-semilinear common automatic set $\{(u,5^j,0):u\in\Z^2,\ j\in\mathbb N\}$ by Section~\ref{obst}.

Any agreement requires equal exponents. Write $\Phi=\mathsf R_5^n$, $\Psi=(\mathsf R_5^{\mathsf t})^n$, $b=5^n$, where $n\ge1$. Then
\[
 A^n-B^n=
 \begin{pmatrix}
 \Phi-\Psi &(\Psi-bI)e &(bI-\Psi)ee^{\mathsf t}\\
 0&0&e^{\mathsf t}(bI-\Psi)\\
 0&0&\Phi-\Psi
 \end{pmatrix}.
\]
Here $\Phi-\Psi$ is invertible and $\Phi$ has no real eigenvalues (Section~\ref{quotex}). The first two and last two columns are jointly independent, and the middle column lies in the span of the first two. Thus both kernels are lines. Agreement on a non-zero subspace would make the right kernel $A^n$-invariant, hence the middle axis, excluded by $(\Psi-bI)e\ne0$. If the powers agreed on a non-zero quotient $V/U^\prime$, the annihilator of $U^\prime$ would be a non-zero $(A^n)^*$-invariant subspace of the left kernel. That kernel would therefore have to be the middle coordinate line in the dual, excluded by $e^{\mathsf t}(bI-\Psi)\ne0$. Thus an obstruction exists, but every obstruction for this pair satisfies $0\subsetneq U\subsetneq W\subsetneq V$.

\section{Half-spaces in a subspace}\label{geomsec}
We now turn to Theorem~\introref{geometry} for an arbitrary non-empty family $\T$ of expanding endomorphisms of $L$. Since a semilinear set may have pieces of smaller dimension, we shall need to describe half-spaces inside their affine spans.

Recall that a rational subspace $W\subseteq V$ is \emph{invariant up to powers} if for every $T\in\T$ some $n_T\ge1$ gives $T^{n_T}W=W$. For any such family we use (H) to mean that only $0$ and $V$ are invariant up to powers. For a finite family this is the condition (H) of Theorem~\introref{periodic} in the introduction.

Set $L_W=L\cap W$. Let $\G_{\T}(L)$ be the Boolean algebra of subsets of $L$ generated by
\begin{samepage}\begin{itemize}
\item[(G1)] $a+\Lambda$, where $a\in L$, $W$ is invariant up to powers and $\Lambda$ is a subgroup of finite index in $L_W$.
\item[(G2)] $a+\{x\in L_W:\ell(x)\ge0\}$, where $a\in L$, $\ell:W\to\Q$ is a non-zero rational linear form, and both $W$ and $\ker_W\ell$ are invariant up to powers.
\end{itemize}\end{samepage}
In (G2) a common multiple of the two exponents gives a single power of each map preserving both subspaces. Since $\ell(L_W)$ is cyclic, translation within $L_W$ allows arbitrary rational thresholds. The invariance condition concerns the kernel inside $W$ and imposes no condition on an extension of $\ell$ to $V$. Section~\ref{relative} illustrates why this distinction matters.

The proof of necessity proceeds in two steps. For each fixed base we first follow the inverse images of the walls separating chambers with different membership, an approach related to~\cite[Lemma~5.15]{Bur}. We then study the directions of the affine spaces supporting the remainder. In both steps the key point is that only finitely many inverse images occur.

\section{The full-dimensional part}\label{full}
Let $X\subseteq L$ be semilinear, with $L$ of positive rank. We seek a set $X_0$ agreeing with $X$ outside finitely many affine hyperplanes and belonging to $\G_{\T}(L)$ whenever $X$ is automatic in every base. Elimination gives $m\ge1$ and finitely many inequalities $\ell_i(x)\ge b_i$ with non-zero integral linear forms and integer thresholds. On each coset $c$ of $mL$, membership in $X$ is given by a Boolean combination of these inequalities. The hyperplanes $\ker\ell_i$ cut $V_\R$ into open chambers. For each $c$ we replace $\ell_i(x)\ge b_i$ by $\ell_i(x)>0$ in the formula for that coset. The resulting formula is constant on each chamber. Let $\mathcal C_c(X)$ be the union of the closures of the chambers on which it is true. For $\beta=\max(\{0\}\cup\{|b_i|\}_i)$ we have

\begin{equation}\label{away}
 x\in c,\quad |\ell_i(x)|>\beta\ \text{for all }i
 \quad\Longrightarrow\quad
 (x\in X\ \Longleftrightarrow\ x\in \mathcal C_c(X)).
\end{equation}

For example, take $m=1$ and let $X\subseteq\Z^2$ be given by $u\ge1$ or $(u=0\text{ and }v\ge0)$. Both open quadrants with $u>0$ are selected, so the cone is the closed half-plane $u\ge0$. The cut $v=0$ disappears. The lattice points of the cone outside $X$ are exactly those with $u=0$ and $v<0$.

For fixed $m$ and $c$ the cone is independent of the chosen inequalities. Refine two descriptions by all their hyperplanes. In each chamber of the refinement choose $v\in mL$ in its interior and fix $a\in c$. For all sufficiently large integers $n$, the point $a+nv$ lies in that chamber and satisfies the bounds in~\eqref{away} for both descriptions. Thus both descriptions give the same label to the chamber. Refinement preserves the union of closures. Thus for an injective endomorphism $\varphi$, $t\in L$, $Y=\{y:t+\varphi y\in X\}$ and $t+\varphi(c')\subseteq c$ for cosets of $mL$,

\begin{equation}\label{pull}
                         \mathcal C_{c'}(Y)=\varphi^{-1}\mathcal C_c(X).
\end{equation}
Indeed, $t+\varphi(c')\subseteq c$, so on $c'$ the new inequalities are $(\ell_i\varphi)(y)\ge b_i-\ell_i(t)$. The thresholds disappear in the cone. Since $\varphi$ is an isomorphism over $\R$, the new chambers and their closures are inverse images of the old ones, even if $\varphi(L)\ne L$.

A hyperplane $H\subset V_\R$ is a \emph{wall} of $\mathcal C_c(X)$ if there are a point $z\in H$, a neighbourhood $N$ of $z$ and a closed half-space $H^+$ with boundary $H$ such that $N\cap\mathcal C_c(X)=N\cap H^+$. It belongs to the arrangement since the boundary lies in its hyperplanes and finitely many proper subspaces cannot cover a relatively open patch. We claim that the original chambers inside a given chamber of the arrangement formed by the walls are either all selected or all omitted. Take generic points in two such original chambers. The segment joining them stays in the wall chamber, which is convex. After a small perturbation of the endpoints it meets the original hyperplanes one at a time, away from their pairwise intersections. It thus passes through a chain of original chambers in which consecutive members $D,D'$ are separated by a single hyperplane $H$ of the arrangement, not a wall, crossed at a point $z$ lying on no other hyperplane. A small ball $N$ about $z$ meets no other hyperplane, so $N\setminus H$ consists of two open halves, one in $D$ and one in $D'$, and $N$ meets the closure of no other chamber. If exactly one of $D,D'$ were selected, $N\cap\mathcal C_c(X)$ would be the closed half of $N$ on that side and $H$ would be a wall. This proves the claim. The closures of the original chambers inside a wall chamber cover its closure, so the cone is the union of the closures of the selected wall chambers.

\begin{lem}\label{walls}
Let $X$ be semilinear and automatic for each $T\in\T$. For every coset $c$ of $mL$ as above, each wall of $\mathcal C_c(X)$ is the real span of a rational hyperplane invariant up to powers.
\end{lem}
\begin{proof}
Fix $T$ and choose one representative $t\in c$. As $n$ varies, the sections $X_{n,t}$ range over a finite set, since the sequence $(T^{-n}t)$ is bounded. By~\eqref{pull}, $\mathcal C_{mL}(X_{n,t})=T^{-n}\mathcal C_c(X)$. Equality at two depths gives a positive power preserving the cone. It permutes the finitely many walls, so a further power fixes each. Repeat for each $T$.
\end{proof}

\begin{lem}[Reduction to lower dimension]\label{reduction}
Let $L$ have positive rank and let $X\subseteq L$ be semilinear and automatic for each $T\in\T$. With $m$, the cones $\mathcal C_c(X)$ and $\beta$ as above, the set
\[
 X_0=\bigcup_c\big(c\cap \mathcal C_c(X)\big),
\]
where $c$ ranges over the cosets of $mL$, belongs to $\G_{\T}(L)$, and $X\mathbin{\triangle}X_0$ is contained in a finite union of proper rational affine hyperplanes of $V$.
\end{lem}
\begin{proof}
By Lemma~\ref{walls} every wall of each $\mathcal C_c(X)$ is the real span of a rational hyperplane invariant up to powers. The closure of each chamber of the wall arrangement is given by the corresponding weak sign inequalities, as one sees by adding a small positive multiple of an interior point. Hence $X_0$ belongs to $\G_{\T}(L)$ by (G1) and (G2). By~\eqref{away}, $X\mathbin{\triangle}X_0$ lies in the finitely many hyperplanes $\ell_i(x)=j$, $j\in\Z$, $|j|\le\beta$.
\end{proof}

\section{The lower-dimensional part}\label{lower}
The hyperplanes covering $X\mathbin{\triangle}X_0$ in Lemma~\ref{reduction} need not be invariant under powers of the bases. We therefore look for affine spaces determined by a semilinear set itself, whose directions can be recovered from its sections.

For semilinear $Y\subseteq L$, choose a decomposition into linear sets $a+\sum_i\mathbb N v_i$. Let $\mathcal A(Y)$ consist of the affine spans $a+\sum_i\Q v_i$ that are maximal under inclusion. Put $\mathcal A(\varnothing)=\varnothing$.
\begin{lem}[Maximal affine spans]\label{spans}
Let $Y\subseteq L$ be semilinear.
\begin{enumerate}
\item If a linear set $a+\sum_i\mathbb N v_i$ is contained in a finite union of rational affine subspaces, one of them contains $a+\sum_i\Q v_i$.
\item $\mathcal A(Y)$ does not depend on the decomposition.
\item If $Y'\subseteq L$ is semilinear and $\phi Y'\subseteq Y$ for a rational affine bijection $\phi:V\to V$, each member of $\mathcal A(Y')$ maps into a member of $\mathcal A(Y)$.
\end{enumerate}
\end{lem}
\begin{proof}
For (1), suppose not. Multiply affine equations vanishing on the covering spaces but not identically on the span and substitute $a+\sum_i z_i v_i$. A non-zero polynomial cannot vanish on $\mathbb N^k$, by induction on $k$. For (2), apply (1) in both directions. Each maximal span $\Sigma$ of the first decomposition lies in a maximal span $\Sigma'$ of the second, itself contained in a maximal span $\Sigma''$ of the first. Maximality gives $\Sigma=\Sigma'=\Sigma''$, and exchanging the decompositions proves (2). For (3) apply (1) to the image under $\phi$ of each piece of $Y'$.
\end{proof}

\begin{lem}\label{directions}
If $Y$ is semilinear and automatic for every $T\in\T$, the direction $W$ of each member $a+W$ of $\mathcal A(Y)$ is invariant up to powers.
\end{lem}
\begin{proof}
Choose a linear piece $a+\sum_i\mathbb N v_i$ whose affine span $a+W$ belongs to $\mathcal A(Y)$. Fix $T$. Each section $Y_{n,a}$ is semilinear by affine substitution in a Presburger formula for $Y$. For every $n$ choose $m_n\ge1$ with $m_nL\subseteq T^nL$. The section $Y_{n,a}$ contains the linear set $\sum_i\mathbb N(m_nT^{-n}v_i)$ of span $T^{-n}W$. Hence some member $\Sigma$ of $\mathcal A(Y_{n,a})$ contains $T^{-n}W$, by Lemma~\ref{spans}(1). Since $a+T^nY_{n,a}\subseteq Y$, Lemma~\ref{spans}(3) gives some $\Sigma^\prime\in\mathcal A(Y)$ containing $a+T^n\Sigma$. Thus $a+W\subseteq a+T^n\Sigma\subseteq \Sigma^\prime$. Maximality of $a+W$ forces equality throughout. Thus $T^{-n}W$ itself belongs to $\mathcal A(Y_{n,a})$.

The offset $a$ is fixed, so only finitely many sections occur. By Lemma~\ref{spans}(2) each has a fixed finite set of maximal affine spans. Hence $T^{-n}W$, being one of these spans, takes only finitely many values. Equality at two depths gives invariance under a positive power of $T$.
\end{proof}

\section{The geometric theorem}\label{geomthm}
To prove Theorem~\introref{geometry}, we first check that the generators (G1) and (G2) are automatic in each base. For the converse we combine Lemmas~\ref{reduction}, \ref{spans} and~\ref{directions} in an induction on the rank.

\begin{lthm}[Geometry]\label{geometry}
Let $\mathcal T$ be a non-empty family of expanding endomorphisms of $L$. The semilinear subsets of $L$ automatic in every base belonging to $\mathcal T$ are precisely the finite Boolean combinations in $L$ of sets of the following two kinds.
\begin{enumerate}
\item $a+\Lambda$, where $a\in L$ and $\Lambda$ is a subgroup of finite index in $L_W$.
\item $a+\{x\in L_W:\ell(x)\ge0\}$, where $a\in L$ and $\ell:W\to\Q$ is a non-zero linear form.
\end{enumerate}
In both cases $W$ is a rational subspace of $V$ invariant up to powers. In the second case $\ker\ell$ is also invariant up to powers.
\end{lthm}
\begin{proof}
We first show that every member of $\G_{\T}(L)$ is semilinear and automatic for each $T\in\T$. Fix $T\in\T$. Both kinds of generators are semilinear. By Lemma~\ref{trans} work on $L_W$ before translating, with a power preserving the indicated spaces. In (G1), $\Lambda$ contains $mL_W$ for some $m\ge1$, so every section is a union of classes modulo $mL_W$. In (G2) scale $\ell$ by a positive constant so that $\ell(L_W)=\Z$. The induced map on the rank-one quotient is an expanding integer, positive after squaring. Thus $\ell T^n=k\ell$ on $W$ for some $k\ge2$. Pull back the $k$-automatic set $\mathbb N$ by $\ell$. Finite Boolean combinations preserve semilinearity, by the Presburger description in Section~\ref{auto}, and $T$-automaticity, by Lemma~\ref{trans}.

Conversely, we prove by induction on $d$ that every semilinear set automatic for each $T\in\T$ belongs to $\G_{\T}(L)$, rank zero being immediate. Let $d\ge1$ and let $X$ be such a set. Lemma~\ref{reduction} gives $X_0\in\G_{\T}(L)$ such that $\mathcal E=X\mathbin{\triangle}X_0$ lies in a finite union of proper affine hyperplanes. By the first part of the proof $X_0$ is semilinear and automatic for each $T$, hence so is $\mathcal E$. By Lemma~\ref{spans}(1), each $a+W\in\mathcal A(\mathcal E)$ lies in one of these hyperplanes, so $\dim W<d$. In each such affine span choose the base point $a$ in $\mathcal E$. For each $T$ choose $n_T$ with $T^{n_T}W=W$ by Lemma~\ref{directions}. Then $\mathcal E_a=\{w\in L_W:a+w\in \mathcal E\}$ is semilinear by affine substitution in lattice coordinates and automatic for $T^{n_T}|_{L_W}$ by Lemma~\ref{trans}. Apply induction on $L_W$.

If $U\subseteq W$ is invariant under a power of each restricted map $T^{n_T}|_W$, then for each $T$ some power of $T$ preserves $U$ in $V$. Also $L_W\cap U=L_U$. Both kinds of generators are therefore allowed on $L$, including complements relative to $L_W$ by (G1). Taking the union of the translates $a+\mathcal E_a$ recovers $\mathcal E$, hence $X=X_0\mathbin{\triangle}\mathcal E$.
\end{proof}
In the notation of Section~\ref{geomsec}, Theorem~\ref{geometry} identifies $\G_{\T}(L)$ with the class of semilinear sets automatic in every base of $\T$.

\paragraph{Half-spaces for matrices with simple spectrum.}
To relate this description to Burnett's classification~\cite[Theorem~5.1]{Bur}, let $F$ be an expanding similarity with simple spectrum such that no ratio of distinct eigenvalues is a root of unity. Every positive power $F^n$ then has simple spectrum. The unique polynomial $p$ of degree less than $d$ satisfying $p(\lambda^n)=\lambda$ for every eigenvalue $\lambda$ of $F$ is fixed by Galois conjugation. Thus $F=p(F^n)\in\Q[F^n]$, so invariance up to powers is equivalent to $F$-invariance. Since the minimal polynomial of $F$ over $\Q$ is square-free, each rational $F$-invariant subspace has a rational $F$-invariant complement. Extending a form in (G2) by zero on this complement gives a rational left eigenvector of $F$. There is at most one primitive integral choice up to sign, since two distinct real eigenvalues would have ratio $-1$. We thus recover the description in terms of ambient half-spaces, with subgroup restrictions obtained by intersection with (G1).

For the pair considered in~\cite[Corollary~5.16]{Bur}, the second matrix commutes with $F$. It therefore preserves each complex eigenline of $F$ and hence every rational $F$-invariant subspace. The pair has the same generators as $F$ alone, and multiplicative independence of the expansion factors allows us to apply Theorem~\ref{main} to obtain the full class of common automatic sets.

\section{Why the half-spaces must be relative}\label{relative}
If every $W$ invariant up to powers has a rational complement $W'$ invariant up to powers, a form $\ell$ in (G2) extends by zero on $W'$. Its kernel is $\ker_W\ell\oplus W'$, again invariant up to powers. We can then intersect $L_W$ with an ambient half-space and translate.

For each $T$ fix $n_T\ge1$ with $T^{n_T}W=W$. We seek a projection $\pi:V\to W$ equal to the identity on $W$ and commuting with each $T^{n_T}$. These rational linear equations have a rational solution if solvable over $\mathbb C$, since only finitely many are independent. For commuting maps diagonalisable over $\mathbb C$, use the joint eigenspaces of the powers $T^{n_T}$. Finitely many of these powers suffice to distinguish the finitely many joint characters. Each joint spectral projection is therefore a product of spectral projections of individual powers and preserves $W_{\mathbb C}$, since each factor is a polynomial in the corresponding power. In each joint eigenspace extend a basis of its intersection with $W_{\mathbb C}$ and project along the added vectors. For similarities sharing a Euclidean norm, the orthogonal projection gives a real solution. In either case the equations are solvable over $\mathbb C$, so we may choose a rational solution $\pi$ and take $W^\prime=\ker\pi$.

\subsection{Two different Euclidean norms}
We exhibit two bases with a common automatic ray that cannot be obtained by Boolean operations from (G1) and the ambient half-spaces allowed by (G2).
On $L=\Z\oplus\Z^2$ put
\[
 \mathsf R_5=\begin{pmatrix}3&-4\\4&3\end{pmatrix},\qquad
 \mathsf R_{13}=\begin{pmatrix}5&-12\\12&5\end{pmatrix},\qquad
 \mathsf P(t,x)=(t+x_1,x).
\]
Take $A=\operatorname{diag}(5,\mathsf R_5)$ and $B=\mathsf P\operatorname{diag}(13,\mathsf R_{13})\mathsf P^{-1}$. These are integral similarities of factors $5$ and $13$ for the usual norm and $z\mapsto\nn{\mathsf P^{-1}z}$, respectively. Their factors are multiplicatively independent. Both preserve the line $W=\Q\oplus0$ and act on it by positive integers. Hence
\[
                         X=\{(t,0):t\in\mathbb N\}
\]
is automatic in both bases.

The matrix traces (sums of diagonal entries) of $\mathsf R_5/5,\mathsf R_{13}/13$ are $6/5,10/13$, so no positive power has real eigenvalues by Section~\ref{quotex}. The only real eigenforms of powers of $A,B$ are therefore multiples of $t,t-x_1$, respectively. Since these forms have distinct kernels, no ambient hyperplane satisfies the invariance requirement in (G2) for both bases. Intersecting sets of type (G1) with the axis gives only empty sets, singletons or two-sided progressions. Their finite Boolean combinations have the same periodic pattern on both tails, unlike $X$.

\section{Combining the two criteria}\label{combine}
We can now combine the criterion for semilinearity in Theorem~\ref{main} with the geometric description in Theorem~\ref{geometry}.
\begin{samepage}\begin{cor}\label{sqcor}
For a finite family $\T$ of at least two expanding similarities on $L$, the following are equivalent.
\begin{enumerate}
\item Condition \sq\ holds.
\item Every set automatic in all the bases is semilinear.
\item The sets automatic in all the bases are exactly the members of $\G_{\T}(L)$.
\end{enumerate}
\end{cor}\end{samepage}
\begin{proof}
Theorem~\ref{main} gives \sq\ $\Leftrightarrow$ \SL. Theorem~\ref{geometry} identifies the semilinear sets automatic in all the bases with $\G_{\T}(L)$, proving the equivalence of the last two assertions.
\end{proof}
\paragraph{The triple of Section~\ref{triple}.}
The common automatic sets are exactly the finite Boolean combinations of cosets of finite-index subgroups of the coordinate sublattices of $\Z[i]^3$, including $0$ and the whole lattice. Indeed, if $W$ is invariant up to powers, choose $n\ge1$ such that all three $T_j^n$ preserve it. Their sum acts by $2\alpha^n+\beta^n$, a non-real scalar since $\beta=\bar\alpha$ and $\alpha^n\ne\beta^n$. Thus $W$ is $\Q(i)$-linear. It is stable under the coordinate projections $(T_j^n-\alpha^n I)/(\beta^n-\alpha^n)$, so it is a coordinate subspace. Conversely, each coordinate subspace is invariant. Their rational dimensions are all even, so no two can form the codimension-one pair required in (G2).

\subsection{When does semilinearity reduce to periodicity?}\label{periodsec}
Every eventually periodic set is automatic for any expanding map, since (G1) includes points and cosets of full rank. Thus \EP\ means equality of the two classes, the \emph{Cobham property}.

\begin{lthm}[Eventual periodicity]\label{periodic}
Let $T_0,\ldots,T_{h-1}$, $h\ge2$, be expanding similarities of a lattice $L$ of rank $d\ge2$. They force eventual periodicity if and only if, for every choice of positive integers $n_0,\ldots,n_{h-1}$, the following two conditions hold.
\begin{itemize}
\item[(H)] The only rational subspaces invariant under all the $T_i^{n_i}$ are $0$ and $V$.
\item[(D)] At least two of the endomorphisms $T_i^{n_i}$ are distinct.
\end{itemize}
\end{lthm}
\begin{proof}
Suppose (H) and (D). Under (H) in rank $d\ge2$, (G2) is empty since ambient hyperplanes have positive dimension. In (G1) only points and full-rank cosets remain. Boolean combinations of these are eventually periodic, by intersecting the finitely many period lattices. Under (H) only $V/0$ remains in \sq, so (D) gives \sq. By Corollary~\ref{sqcor} every common automatic set belongs to $\G_{\T}(L)$, hence is eventually periodic. Conversely, failure of (D) gives a non-semilinear common automatic set by Lemma~\ref{orbitlift}. Failure of (H) gives an infinite proper lower-rank trace $L_W$ by (G1). It cannot contain a full-rank coset up to finitely many points, as each such coset contains a lattice line transverse to $W$.
\end{proof}

\paragraph{Anisotropy.}
Different exponential rates, as for $\operatorname{diag}(2,3)$, prevent uniform control of a rescaled power and its inverse in Proposition~\ref{loc}. Theorem~\ref{geometry} still applies, but (H) and (D) need no longer imply \EP. On $L=\Z[\sqrt2]$ take $3$ and $\beta=3(1+\sqrt2)$ as in \cite[Section~1.2]{CS}. Both conjugate moduli of $\beta$ exceed one and differ, so every power generates $\Q(\sqrt2)$, giving (H) and (D).

Yet $\beta^nL=3^nL$ since $1+\sqrt2$ is a unit. Put $v(x)=\max\{n:x\in3^nL\}$ for $x\ne0$ and take $X=\{x\ne0:v(x)\text{ is even}\}$. For either base a section at depth $n$ is empty or full if $c\notin3^nL$, since $v(c)<n$. Otherwise $c=T^ny$ and the section is $X-y$ for even $n$ and $(L\setminus(X\cup\{0\}))-y$ for odd $n$. The kernel bound leaves finitely many $y$. No $w\ne0$ preserves membership off a finite set, since $v(3^n)=n$ and $v(3^n+w)=v(w)$ for every $n>v(w)$, and we may take such $n$ of parity opposite to $v(w)$. By (H) and Theorem~\ref{geometry}, $X$ is not even semilinear. Since (H) reduces \sq\ to (D), this pair satisfies \sq. Thus the sufficiency in Theorem~\ref{main} fails for general expanding endomorphisms. The equalities of images exclude this pair from \cite[Question~10.4]{CS}.

\paragraph{Periods at infinity.}
In a family of expanding endomorphisms, a subfamily of similarities may supply local periods even when it fails \sq. To see how (H) for the whole family can turn these local periods into eventual periodicity, we use the notion of a period at infinity from~\cite[Sections~1.4 and~3]{CS}. A function $f:L\to\Z$ with finite image is \emph{periodic} if it is constant on the cosets of a finite-index subgroup and \emph{eventually periodic} if it is periodic up to finitely many changes. The latter is equivalent to eventual periodicity of all level sets. Indeed, intersecting their period lattices gives a common lattice on whose cosets $f$ is constant outside the union of the finitely many exceptional sets.

For any function $f:L\to\Z$ with finite image, a \emph{period at infinity} is a vector $v\in L$ such that $f(x+v)=f(x)$ for all but finitely many $x$. Put
\[
 P_\infty(f)=\{v\in L:f(x+v)=f(x)\text{ for all but finitely many }x\},
 \qquad W_\infty(f)=\spn P_\infty(f).
\]
The set $P_\infty(f)$ is a subgroup since translates and finite unions of finite exceptional sets are finite. 
\begin{lem}[Periods at infinity]\label{pinf}
Let $f:L\to\Z$ have finite image and be $T$-automatic for an expanding endomorphism $T$ of $L$. Then $T^rW_\infty(f)=W_\infty(f)$ for some $r\ge1$.
\end{lem}
\begin{proof}
At depth $n$ choose representatives $c$ of $L/T^nL$ with $\nn{T^{-n}c}\le r_0$, where $r_0$ is a covering radius of $L$, and put $g_c(x)=f(c+T^nx)$. Testing on every coset gives
\[
 \bigcap_c P_\infty(g_c)=\{v:T^nv\in P_\infty(f)\},\qquad
 \bigcap_c W_\infty(g_c)=T^{-n}W_\infty(f),
\]
where $v$ ranges over $L$. The second identity follows by clearing denominators as in the proof of Lemma~\ref{stab}. All $g_c$ belong to the finite family $\K_{r_0}(T,f)$, so only finitely many intersections occur, and two depths give the same space.
\end{proof}
\begin{lem}[Finite-index periods at infinity]\label{pinffinite}
Let $L$ have rank $d\ge2$ and let $f:L\to\Z$ have finite image. If $P_\infty(f)$ has finite index in $L$, then $f$ is eventually periodic.
\end{lem}
\begin{proof}
Each vector of a basis of $P_\infty(f)$ is a period at infinity. In the coordinates of this basis, each coset therefore has only finitely many nearest-neighbour edges on which $f$ changes value. Outside a cube containing these edges the grid is connected for $d\ge2$, so $f$ is constant there on each coset. Hence $f$ is periodic up to finitely many changes.
\end{proof}
In rank one the complement of an interval has two components, and the values on the two tails may differ. For example, every integer is a period at infinity of $\mathbf1_{\mathbb N}$ on $\Z$, although this function is not eventually periodic.

\subsection{Mixed families}\label{mixed}
Let $f:L\to\Z$ have finite image and be automatic for every map in a family of expanding endomorphisms. By Lemma~\ref{pinf}, applied to each map separately, $W_\infty(f)$ is invariant up to powers. Under (H) for the whole family in rank at least two, a single non-zero period at infinity therefore forces $W_\infty(f)=V$. Then $P_\infty(f)$ has finite index and $f$ is eventually periodic by Lemma~\ref{pinffinite}. The remaining task is to produce a non-zero period at infinity. This is where we shall use the local periods supplied by the similarities.

\begin{lem}[Signed differences]\label{signed}
Let $\mathcal F$ be a class of functions $f:L\to\Z$ with finite image closed under $\Delta_v$ for every $v\in L$. Suppose that every member with a non-zero period at infinity is eventually periodic. Then for every non-empty finite $S\subset L\setminus\{0\}$, every locally $S$-periodic member of $\mathcal F$ is eventually periodic.
\end{lem}
\begin{proof}
Induct on $|S|$. For $S=\{v\}$ the conclusion follows at once. Otherwise take $v\in S$. By Lemma~\ref{shrink}, $g=\Delta_v f$ is locally $(S\setminus\{v\})$-periodic. By induction $g$ agrees off a finite set with a periodic function $g_0$. Choose $k>0$ with $kv$ a period of $g_0$. Outside a finite set,
\[
 f(x+kv)-f(x)=\eta_0(x),\qquad \eta_0(x)=\sum_{j=0}^{k-1}g_0(x+jv).
\]
For each $x$ this identity holds at $x+nkv$ for all large $n$. The right side is constant along that progression. Boundedness of $f$ forces $\eta_0(x)=0$. Thus $kv$ is a non-zero period at infinity, so $f$ is eventually periodic by hypothesis.
\end{proof}

\begin{prop}[Mixed families]\label{mixedprop}
Let $\T$ be a family of expanding endomorphisms of a lattice $L$ of rank $d\ge2$. Suppose that $\T$ contains a finite list of at least two expanding similarities satisfying the case $U=0$ of \sq. In other words, there are no positive powers, one of each map in the list, which preserve a common non-zero rational subspace and agree on it. Then $\T$ has the Cobham property if and only if the only rational subspaces invariant up to powers for the whole family $\T$ are $0$ and $V$.
\end{prop}
\begin{proof}
By Lemma~\ref{avoid} the list has the comparison property, so by Proposition~\ref{loc} every finite-range integer-valued function automatic in all members of $\T$ is locally $S$-periodic for some non-empty finite $S\subset L\setminus\{0\}$. These functions are closed under differences. Under (H) for $\T$, Lemmas~\ref{pinf} and~\ref{pinffinite} show that any such function with a non-zero period at infinity is eventually periodic, as explained at the beginning of this subsection. Apply Lemma~\ref{signed} and take indicators. Conversely, if (H) fails, take a non-zero proper rational subspace $W$ invariant up to powers. By the lattice-trace criterion~\eqref{tracecriterion}, $L_W$ is automatic in every member of $\T$, and it is not eventually periodic since its rank lies strictly between $0$ and $d$. Every eventually periodic set is automatic by Theorem~\ref{geometry}.
\end{proof}
By Lemma~\ref{avoid}, the hypothesis on the list is exactly the comparison property used in Proposition~\ref{loc}. Taking the list to be the whole family gives another proof of the sufficiency in Theorem~\ref{periodic}. Indeed, (H) leaves only $W=V$ in the case $U=0$ of \sq, and (D) rules out agreement on $V$.

The list of similarities may be a proper part of the family. Take $A,B$ from Section~\ref{quotex} and adjoin the expanding map
\[
                 (t,x_1,x_2)\longmapsto(3t+x_1,2x_1,2x_2).
\]
The only real eigenforms of positive powers of $A$ or $B$ are multiples of $t$, since no power of the rotating block has a real eigenvalue and the map $\mathsf P$ of Section~\ref{quotex} preserves $t$. Thus the only invariant plane for any such power is $t=0$. The axes are distinct, so there is no common invariant line up to powers. The first coordinate of the $n$th iterate of the new map on $(0,1,0)$ is $3^n-2^n$. Thus the enlarged family has the Cobham property even though the two similarities alone admit a non-semilinear common automatic set.

\section{Algebras of powers and the ideal criterion}\label{alg}
To test for an obstruction we encode the choices of powers in a single algebra. The resulting criterion applies also to the arbitrary families considered in Section~\ref{arbitrary} and leads to the algorithms in Appendix~\ref{algos}.

\subsection{Algebras of powers}\label{powers}

For $k\ge1$ put
\[
 M_k=\operatorname{lcm}(1,\ldots,2k^4),\qquad \mathcal N_k=\{j:1\le j\le 2k^4,\ \varphi(j)\le k^2\},
\]
where $\varphi$ is Euler's totient. The exponent $M_k$ gives a uniform choice of power in the proof, while $\mathcal N_k$ allows us to avoid computing that power explicitly.

\begin{lem}[Algebras of powers]\label{power}
Let $T$ be an invertible rational matrix of size $k$, or a finite direct sum of invertible rational matrices of sizes at most $k$. For every $n\ge1$,
\[
   \Q[T^{M_k}]\subseteq\Q[T^n],\qquad
   \Q[T^{M_k}]=\bigcap_{j\in \mathcal N_k}\Q[T^j].
\]
\end{lem}
\begin{proof}
We first identify which eigenvalues of $T$ coalesce under passage to a power, and then state when a polynomial in $T$ is a polynomial in $T^n$.

\emph{Orders of ratios.} Each eigenvalue has degree at most $k$ over $\Q$, even across blocks. If $\lambda/\mu$ is a root of unity of order $j$ for two eigenvalues $\lambda,\mu$, it lies in a field of degree at most $k^2$, so $\varphi(j)\le k^2$. Also $\varphi(j)^2\ge j/2$, since $\varphi(p^a)^2/p^a=p^{a-2}(p-1)^2\ge1$ except at $p^a=2$. Thus $j\in \mathcal N_k$ and $j\mid M_k$. In particular $\lambda^{M_k}=\mu^{M_k}$ exactly when $\lambda/\mu$ is a root of unity.

\emph{Claim.} Write $b_\lambda$ for the largest Jordan block size of $T$ at $\lambda$. For $f\in\Q[x]$ and $n\ge1$, we have $f(T)\in\Q[T^n]$ if and only if
\begin{equation}\label{jetcrit}
 f(\lambda(1+t))\equiv f(\mu(1+t))\pmod{t^{\min(b_\lambda,b_\mu)}}
                  \quad\text{for all eigenvalues }\lambda,\mu\text{ with }\lambda^n=\mu^n .
\end{equation}
To prove the claim, recall that the minimal polynomial of $T$ is $\prod_\lambda(x-\lambda)^{b_\lambda}$. For $g\in\mathbb C[x]$ we therefore have $f(T)=g(T^n)$ if and only if $f(x)\equiv g(x^n)$ modulo $(x-\lambda)^{b_\lambda}$ for every eigenvalue $\lambda$. In the local coordinate $x=\lambda(1+t)$, with $z=\lambda^n$, this reads
\begin{equation}\label{jetlocal}
 f(\lambda(1+t))\equiv g\big(z(1+t)^n\big)\pmod{t^{b_\lambda}} .
\end{equation}
If $\lambda^n=\mu^n$, the right side of~\eqref{jetlocal} is the same series for $\lambda$ and for $\mu$, so~\eqref{jetcrit} is necessary. Conversely assume~\eqref{jetcrit}. The substitution $u=(1+t)^n-1=nt+\cdots$ is an invertible change of formal parameter, with inverse $t=(1+u)^{1/n}-1$ given by the binomial series. For each value $z$ of $\lambda^n$ choose an eigenvalue $\lambda_z$ above $z$ with $B_z=b_{\lambda_z}$ largest. Since $z\ne0$, the Chinese remainder theorem gives $g\in\mathbb C[x]$ with
\[
 g(z(1+u))\equiv f\big(\lambda_z(1+u)^{1/n}\big)\pmod{u^{B_z}}\qquad\text{for every }z .
\]
Then~\eqref{jetlocal} holds at $\lambda_z$ by construction, and at every other eigenvalue $\mu$ above $z$ because~\eqref{jetcrit} gives $f(\mu(1+t))\equiv f(\lambda_z(1+t))$ modulo $t^{b_\mu}$. Hence $f(T)=g(T^n)$. Finally, writing $g$ with unknown coefficients in degree less than that of the minimal polynomial of $T^n$ turns $f(T)=g(T^n)$ into a linear system with rational coefficients. It is solvable over $\mathbb C$, hence over $\Q$. This proves the claim. For diagonalisable $T$ every $b_\lambda$ is one and~\eqref{jetcrit} says that $f$ is constant on the eigenvalues with the same $n$th power.

\emph{The two assertions.} For $f(x)=x^{M_k}$ and $\lambda^n=\mu^n$, the ratio $\lambda/\mu$ is a root of unity, so $\lambda^{M_k}=\mu^{M_k}$ and the two sides of~\eqref{jetcrit} are equal. This gives $T^{M_k}\in\Q[T^n]$ and the inclusion. It also shows that $\Q[T^{M_k}]$ lies in the intersection. Conversely every element of the intersection is $f(T)$ for some $f\in\Q[x]$, since $1\in \mathcal N_k$. If $\lambda^{M_k}=\mu^{M_k}$, let $j\in\mathcal N_k$ be the order of $\lambda/\mu$. Then $\lambda^j=\mu^j$, and membership of $f(T)$ in $\Q[T^j]$ gives~\eqref{jetcrit} for this pair. By the claim with $n=M_k$ we get $f(T)\in\Q[T^{M_k}]$.
\end{proof}
For a non-empty family $\T$ of expanding maps on a lattice of rank $d>0$, the \emph{stabilised algebra}
\[
  \mathcal R_{\rm st}=\Q\langle T^{M_d}:T\in\T\rangle
\]
is the least of the unital rational algebras $\Q\langle T^{n_T}:T\in\T\rangle$ for arbitrary positive exponents, by Lemma~\ref{power}. Products may be non-commutative. The rational subspaces of $V$ stable under $\mathcal R_{\rm st}$ are exactly those invariant up to powers.

We shall often replace a stabilised power by a further power. This does not change the algebra. For every integer $a\ge1$ and every $T$ as in Lemma~\ref{power},
\begin{equation}\label{furtherpower}
 \Q[T^{aM_k}]=\Q[T^{M_k}].
\end{equation}
One inclusion is clear, and the other is Lemma~\ref{power} with $n=aM_k$.
\subsection{Comparison with a fixed base}\label{test}
Let $\T$ be a non-empty, possibly infinite family of expanding similarities on $L$ of rank $d\ge1$. Fix $B\in\T$, write $t_T$ for the expansion factor of each $T\in\T$ and put $\mathcal R=\mathcal R_{\rm st}$. Obstructions are as in Section~\ref{obstrdef}.

Agreement of $T^a$ and $B^b$ on a non-zero subquotient forces $t_T^a=t_B^b$ by the moduli of the induced eigenvalues. If some $t_T$ is multiplicatively independent of $t_B$, there is no obstruction. We call two expansion factors \emph{commensurable} if they have equal positive powers, that is, if they are not multiplicatively independent. In the remaining case, where every $t_T$ is commensurable with $t_B$, for each $T$ choose the unique coprime positive integers $p_T,q_T$ with $t_T^{p_T}=t_B^{q_T}$. In particular $p_B=q_B=1$. Put
\[
 M=M_{2d},\qquad \delta_T=T^{p_TM}-B^{q_TM},\qquad
 \mathcal J=\sum_{T\in\T}\mathcal R \delta_T\mathcal R .
\]
The block version of Lemma~\ref{power} would allow $M_d$ for the comparison of powers. We use $M_{2d}$ because $2M_d\mid M_{2d}$, so both terms of $\delta_T$ are squares in $\mathcal R$. Indeed, $2j\mid M_{2d}$ for every $1\le j\le 2d^4$. We use a two-sided ideal because if $U$ and $W$ are $\mathcal R$-invariant and $\delta_T W\subseteq U$, then $X\delta_T YW\subseteq U$ for all $X,Y\in\mathcal R$.

\begin{prop}[Test for agreement]\label{ideal}
Suppose all expansion factors are commensurable with $t_B$. An obstruction exists if and only if $I\notin\mathcal J$. More precisely, the obstructions are exactly the pairs of $\mathcal R$-invariant rational subspaces $U\subsetneq W\subseteq V$ satisfying $\mathcal JW\subseteq U$.
\end{prop}
\begin{proof}
We first fix the powers, then recover the spaces. In an obstruction $U,W$ are $\mathcal R$-submodules by Lemma~\ref{power}. The agreeing exponents are $np_T,nq_T$ for some $n$. Apply that lemma to $T^{p_T}\oplus B^{q_T}$. This gives a \emph{single} polynomial $g\in\Q[x]$ with $T^{p_TM}=g(T^{np_T})$ and $B^{q_TM}=g(B^{nq_T})$. The maps $T^{np_T}$ and $B^{nq_T}$ preserve $U,W$ and agree on $W/U$, hence so do their images under $g$. The powers $T^{p_T}$ and $B^{q_T}$ themselves need not do so. Thus $\delta_TW\subseteq U$, hence $\mathcal JW\subseteq U$. Conversely this inclusion gives agreement for the displayed powers, and excludes $I\in\mathcal J$.

Suppose $\mathcal J\subsetneq\mathcal R$. To detect this strict inclusion in one copy of $V$, we shall project onto a single column. To keep the inclusion strict under projection, we first require all later columns to vanish.

Fix a rational basis of $V$. Choose the least $i$ for which some $X\in\mathcal R\setminus\mathcal J$ has all columns after $i$ zero. Among matrices with these trailing zeros, let $W$ and $U$ be the spaces of $i$th columns from $\mathcal R$ and $\mathcal J$, respectively. Left multiplication by $\mathcal R$ preserves the trailing zeros, so $W$ and $U$ are submodules, and $\mathcal JW\subseteq U$. The $i$th column of $X$ cannot lie in $U$. Otherwise we could subtract a matrix in $\mathcal J$ with the same $i$th column and trailing zeros, obtaining a matrix outside $\mathcal J$ with all columns from $i$ onwards zero. This contradicts minimality if $i>1$ and is impossible if $i=1$. Thus $U\subsetneq W$, as required.
\end{proof}
Proposition~\ref{ideal} applies even to infinite families. For a finite list of matrices it leads to a polynomial-time test for the existence of an obstruction, as detailed in Appendix~\ref{algos}.

If $\mathcal J$ is proper, $\mathcal R/\mathcal J$ is a product of number fields. Indeed, the generators $T^{p_TM}$ of $\mathcal R$ become powers of $B^M$ modulo $\mathcal J$. Thus $\Q[B^M]$ maps onto the quotient, and is a product of fields since the minimal polynomial of $B^M$ is square-free.

\subsection{Invariant spaces and examples}
With the universal exponent $M$, condition (H) amounts to rational irreducibility under $\mathcal R$. Suppose now that the expansion factors are commensurable. For a finite list of at least two bases, (D) fails exactly when all $\delta_T$ vanish. If all bases scale a single Euclidean norm, then for any obstruction Section~\ref{relative} gives a rational invariant complement to $U$ under the stabilised powers. Its intersection with $W$ gives agreement on a non-zero subspace. The largest subspace of agreement (the case $U=0$), possibly zero, is
\[
 \bigcap_{T\in\T}\ \bigcap_{j=0}^{d-1}\ker(\delta_T \Psi^j),\qquad \Psi=B^{M_d}.
\]
It is $\Psi$-stable by Cayley--Hamilton, hence stable under the generators $T^{p_TM}$ which act there as powers of $\Psi$. Conversely any subspace of agreement is $\Psi$-stable by Lemma~\ref{power} and is killed by all $\delta_T$, hence by all $\delta_T\Psi^j$. For different metrics this tests only $U=0$. Equivalently, this space is the common kernel of a basis of $\mathcal J$. Indeed, $\{x\in V:\mathcal Jx=0\}$ is $\mathcal R$-invariant since $\mathcal J\mathcal R\subseteq\mathcal J$. By Proposition~\ref{ideal} it is itself a subspace of agreement if non-zero, and it contains every such subspace.

\paragraph{Singular differences.}
With $\mathsf R_5$ as in Section~\ref{quotex} let $A=\operatorname{diag}(\mathsf R_5,5)$ and $B=\operatorname{diag}(5,\mathsf R_5)$. For every $n\ge1$, $B^{-n}A^n$ is a rotation in dimension three, so $A^n-B^n$ is singular. Nevertheless, $A^n$ and $B^n$ generate $M_3(\Q)$. To see this, recall that no positive power of $\mathsf R_5$ has real eigenvalues (Section~\ref{quotex}). The axial projections $\mathsf E_{33},\mathsf E_{11}$ are polynomials in the respective matrices by coprimality of their linear and quadratic factors, giving also $\mathsf E_{22}$. Left and right projection of $A^n,B^n$ gives non-zero multiples of the adjacent matrix units since both rotation sines are non-zero. Multiplying these units gives the remaining ones. At $n=M_6$ the non-zero difference generates the unit ideal, so Proposition~\ref{ideal} gives \sq.

\section{Arbitrary families of similarities}\label{arbitrary}
For a non-empty family $\T$ of expanding similarities let $\operatorname{Aut}(\T)$ be the class of subsets of $L$ automatic in every base in $\T$. The number of states of the recognising automaton may depend on the base, with no uniform bound assumed. Write $\mathcal R=\mathcal R_{\rm st}$ for the stabilised algebra of this family.

We shall prove a dichotomy which also identifies the obstruction for an arbitrary family and bounds the size of a determining subfamily in the semilinear case.
\begin{samepage}\begin{prop}[Dichotomy for arbitrary families]\label{finite}
Let $\T$ be any non-empty family of expanding similarities of a rank-$d$ lattice. Exactly one of the following holds.
\begin{enumerate}
\item There are rational $U\subsetneq W\subseteq V$ and a base $B\in\T$ such that, for every $T\in\T$, some positive powers of $T$ and $B$ preserve $U,W$ and agree on $W/U$. Equivalently, the same spaces work for every choice of $B$ (Section~\ref{obstrdef}). The inverse image of a single orbit on the quotient lattice gives a non-semilinear member of $\operatorname{Aut}(\T)$.
\item There is a non-empty subfamily $\mathcal F$ of at most $\max(2,\varrho)$ bases, where $\varrho=\dim_\Q\mathcal R_{\rm st}\le d^2$, with the same stabilised algebra and with
\[
 \operatorname{Aut}(\mathcal F)=\operatorname{Aut}(\T)=\G_{\T}(L).
\]
\end{enumerate}
In particular an obstruction exists for the whole family if and only if every finite non-empty subfamily admits one.
\end{prop}\end{samepage}
\begin{proof}
An obstruction gives a single orbit. Otherwise we select bases preserving $\mathcal R$ and excluding agreement, so Theorems~\ref{main} and~\ref{geometry} give the result.

In the first case choose $b\ge1$ with $B^b$ preserving $U,W$ and let $\Phi$ be its action on $L_W/L_U$. If $T^{a_T}$ agrees there with $B^{b_T}$, then $T^{ba_T}$ acts as $\Phi^{b_T}$. By Lemma~\ref{orbitlift} the orbit of any non-zero class under $\Phi$ is $\Phi$-automatic, hence automatic for each $\Phi^{b_T}$, and is not semilinear. Its inverse image in $L_W$, viewed in $L$, is therefore automatic for each $T^{ba_T}$, hence for each $T$, by Lemma~\ref{trans}. Projection rules out semilinearity.

Suppose now there is no obstruction. If two factors are multiplicatively independent, start with that pair. For $\mathcal R=\Q I$ this suffices. Otherwise, if both stabilised powers are scalar, choose $T$ with $T^{M_d}$ non-scalar. The factor $t_T$ cannot be dependent on both original factors, since their logarithms would then have rational ratio. Retain a base whose factor is independent of $t_T$ and replace the other by $T$. In either case the pair has independent factors and its stabilised algebra contains $I$ and a non-scalar element. Its dimension is therefore at least two. Each further choice of a stabilised power outside the current algebra raises the dimension by at least one, so at most $\varrho-2$ more bases are needed.

In the remaining case all factors are commensurable. Fix $B$. By Proposition~\ref{ideal}, $\mathcal J=\mathcal R$. We aim to keep $B$ and at most $\varrho-1$ further bases. When the differences $\delta_T$ span all of $\mathcal R$, the key to saving one choice is to rule out a one-dimensional quotient.

Suppose there were a unital character $\chi:\mathcal R\to\Q$. By Cayley--Hamilton, $\chi(X)$ is an eigenvalue of $X$ for every $X\in\mathcal R$. Both terms of $\delta_T$ are squares $Y^2$ with $Y\in\mathcal R$ invertible, by our choice of $M$. Then $\chi(Y)$ is a non-zero rational eigenvalue of $Y$, so $\chi(Y^2)>0$. The images of the two terms under $\chi$ would therefore be positive and have the same modulus $t_T^{p_TM}=t_B^{q_TM}$. Thus $\chi$ would kill every $\delta_T$, contradicting $\mathcal J=\mathcal R$. In particular $\varrho\ge2$.

Let $D_0$ be the rational span of all the differences $\delta_T$ and put $s=\dim D_0\le\varrho$. The selected subfamily must have the same stabilised algebra, and its differences must still generate the unit ideal in that algebra.

Suppose first that $s<\varrho$. Keep $B$ and $s$ bases whose differences form a basis of $D_0$. The stabilised algebra $\mathcal R'$ of this subfamily contains $D_0$ and $\Q[B^{M_d}]$. Hence it contains $T^{p_TM}=\delta_T+B^{q_TM}$ for every $T\in\T$, and therefore $\Q[T^{M_d}]=\Q[T^{p_TM}]$ by~\eqref{furtherpower}. Thus $\mathcal R'=\mathcal R$. Inside this same algebra the selected differences span $D_0$, so they generate the ideal $\mathcal J=\mathcal R$. We have used $s+1\le\varrho$ bases.

Suppose now that $s=\varrho$, so that $D_0=\mathcal R$. The images of the $\delta_T$ span the vector space $\mathcal R/\Q I$, so we can choose $\varrho-1$ differences which together with $I$ form a basis of $\mathcal R$. Keep $B$ and the corresponding bases. Their stabilised algebra contains $I$ and the chosen differences, so it is $\mathcal R$. The ideal generated by the chosen differences contains the hyperplane they span. If it were proper, the quotient would be one-dimensional and would give a unital character $\mathcal R\to\Q$, which we have excluded. Again we have used $\varrho$ bases.

In either case the selected subfamily $\mathcal F$ has no obstruction and generates the same stabilised algebra. It has at least two members, since a singleton admits an obstruction on $V/0$. By Theorems~\ref{main} and~\ref{geometry},
\[
 \operatorname{Aut}(\mathcal F)=\G_{\mathcal F}(L)=\G_{\T}(L)
 \subseteq\operatorname{Aut}(\T)\subseteq\operatorname{Aut}(\mathcal F),
\]
where the second equality follows from equality of the invariant subspaces up to powers. Finally, an obstruction restricts to every non-empty subfamily. Conversely, in the absence of an obstruction we have found a finite non-empty subfamily with none.
\end{proof}
In the semilinear case, the second alternative of Proposition~\ref{finite} gives the finite determination result stated in the introduction.
\begin{samepage}\begin{lthm}[Finite determination]\label{finiteD}
Let $\mathcal T$ be a non-empty, possibly infinite, family of expanding similarities of a lattice $L$ of rank $d$. If every subset of $L$ automatic in all members of $\mathcal T$ is semilinear, then some subfamily of at most $\max(2,d^2)$ members has exactly the same common automatic sets.
\end{lthm}\end{samepage}
\begin{proof}[Proof of Theorem~\ref{finiteD}]
If every common automatic set is semilinear, the first alternative of Proposition~\ref{finite} is excluded, since it yields a common automatic set which is not semilinear. The second alternative gives a subfamily of at most $\max(2,\varrho)\le\max(2,d^2)$ members with the same common automatic sets.
\end{proof}

\begin{cor}[Eventual periodicity for arbitrary families]\label{anycob}
In rank at least two, a non-empty family of expanding similarities satisfies \EP\ if and only if \textup{(H)} holds and some two members share no power. In that case a subfamily of at most $\max(2,\dim_\Q\mathcal R_{\rm st})$ members already has the Cobham property.
\end{cor}
\begin{proof}
Fix $B\in\T$. A proper non-zero invariant space up to powers gives the same counterexample as in Theorem~\ref{periodic}. In its absence the only possible obstruction is $V/0$. This occurs exactly when every member shares a power with $B$, or equivalently when all pairs share powers. Apply Proposition~\ref{finite} and the description of $\G_{\T}(L)$ in Section~\ref{periodsec}. The selected subfamily has exactly the same automatic sets, which gives the last assertion.
\end{proof}

\paragraph{Commuting similarities in odd rank.}
Suppose $d$ is odd and the members of $\T$ commute. There is a rational line on which every $T^{2d}$ acts as $(\det T)^2 I$. Among the common invariant rational subspaces of odd dimension (including $V$), choose one, $W$, of least dimension. For each $T\in\T$ the subspace
\[
             W\cap\ker\bigl(T^{2d}-(\det T)^2 I\bigr)
\]
is invariant under the whole family. It has odd dimension. Indeed, $T|_W$ is diagonalisable over $\mathbb C$, its real eigenvalues $\pm t_T$ all satisfy the equation since $t_T^d=|\det T|$, and its non-real eigenvalues contribute in conjugate pairs. By minimality the intersection is $W$. Any rational line in $W$ will do.

Thus (H) fails for $d>1$. Moreover, \SL\ holds exactly when two expansion factors are multiplicatively independent. Such a pair suffices by Theorem~\ref{main}. Otherwise the scalar maps on the line share powers in pairs. The orbit of a non-zero lattice point on this line under any one of these scalar maps is therefore automatic in every base and is not semilinear (Lemmas~\ref{trans} and~\ref{orbitlift}).

\paragraph{Finite determination in the obstructed case.}
If $V/0$ is an obstruction, invariance of automaticity under passage to powers gives $\operatorname{Aut}(\T)=\operatorname{Aut}(\{B\})$ for any $B\in\T$. Suppose an obstruction exists but $V/0$ is not one. Theorem~\ref{geometry} determines the semilinear part of the common automatic class from the stabilised algebra. In the presence of an obstruction, this leaves the non-semilinear sets to be understood. Must there be a finite non-empty $\mathcal F\subseteq\T$ with $\operatorname{Aut}(\mathcal F)=\operatorname{Aut}(\T)$?

\section{Multiplication in a division algebra}\label{division}

The arithmetic applications share a feature that simplifies the criterion of Section~\ref{test}. The difference between two powers of left multiplication maps is either zero or invertible. Let $E$ be a non-zero finite-dimensional unital algebra over $\Q$ in which left multiplication by every non-zero element is injective. For $\gamma\in E$ write $\mathsf{L}_\gamma x=\gamma x$. In a possibly non-associative algebra set $\gamma^0=1$ and $\gamma^{n+1}=\gamma\gamma^n$. Suppose that $\mathsf{L}_\gamma^n=\mathsf{L}_{\gamma^n}$ for the elements under consideration. Here powers of operators are taken under composition. The identity is automatic in an associative algebra and also holds for the octonions.
We say that two elements $\alpha,\beta\in E$ \emph{share a power} if $\alpha^a=\beta^b$ for some $a,b\ge1$.

\begin{cor}\label{mult}
Let $\T$ be a non-empty family of expanding similarities acting by left multiplication on a full lattice $L$ in $E$. Assume the power identity above. If some two bases share no power, then $\operatorname{Aut}(\T)=\G_{\T}(L)$. Otherwise the common automatic sets are precisely the automatic sets for any one of the bases, and some are not semilinear.
\end{cor}
\begin{proof}
Equal maps on a full lattice have equal rational extensions to $E$, where we may evaluate them at $1$. Thus by the power identity two maps share a power precisely when the corresponding elements do. If $\alpha,\beta$ share no power, then for every $a,b\ge1$ the difference
\[
     \mathsf{L}_\alpha^a-\mathsf{L}_\beta^b
         =\mathsf{L}_{\alpha^a-\beta^b}
\]
is invertible. It cannot map $W$ into a proper subspace of $W$. Thus the pair forces semilinearity by Theorem~\ref{main}, and Theorem~\ref{geometry} applies to the whole family. If every pair shares powers, Lemma~\ref{trans} identifies all the individual automatic classes. Lemma~\ref{orbitlift} supplies a non-semilinear orbit for one base.
\end{proof}

\subsection{Odd rank}\label{oddrank}
In Section~\ref{arbitrary} we found, for commuting similarities in odd rank, a rational line invariant up to powers. In the same odd rank, the left multiplications of Corollary~\ref{mult} preserve every rational line up to powers, even without commutativity.
\begin{uprop}
In the setting of Corollary~\ref{mult}, suppose that $d=\dim_\Q E$ is odd. Then every base $T=\mathsf L_\gamma$ satisfies
\[
                         T^d=(\det T)I .
\]
Consequently, if $d>1$, no family of such bases forces eventual periodicity.
\end{uprop}
\begin{proof}
Let $T=\mathsf L_\gamma$ be a base. It is a similarity of some factor $t>1$ for some Euclidean norm, so $T=tO$ with $O$ orthogonal for that norm. We first show that $\det O$ is an eigenvalue of $O$. The eigenvalues of $O$ have modulus one. Those that are not real occur in conjugate pairs $\omega,\bar\omega$ of product one, and the real ones are $\pm1$. Hence $\det O=(-1)^k$, where $k$ is the multiplicity of the eigenvalue $-1$. Since $d$ is odd, the number of real eigenvalues, counted with multiplicity, is odd. If $k$ is odd, then $\det O=-1$ is an eigenvalue. If $k$ is even, the eigenvalue $1$ has odd multiplicity, so $\det O=1$ is an eigenvalue.

On a real eigenvector of $O$ for the eigenvalue $\det O$, the map $T^d$ acts by
\[
       (t\det O)^d=t^d\det O=\det T ,
\]
since $(\det O)^d=\det O$ for odd $d$ and $\det T=t^d\det O$. Thus $T^d-(\det T)I$ is singular. Since its matrix is rational, it already has a non-zero kernel over $\Q$. By the power identity $T^d=\mathsf L_{\gamma^d}$, so this map is left multiplication by $\gamma^d-(\det T)1$. Left multiplication by a non-zero element of $E$ is injective. Hence $\gamma^d=(\det T)1$ and $T^d=(\det T)I$.

Now let $d>1$ and let $W$ be any rational line of $E$. Each base has a scalar power, which preserves $W$, so $W$ is invariant up to powers. By the lattice-trace criterion~\eqref{tracecriterion}, $L_W$ is automatic in every base. It is infinite of rank one, so it is not eventually periodic in rank $d>1$.
\end{proof}
In particular each such base $T$ has the same automatic sets as the scalar map $T^{2d}=(\det T)^2 I$, by Lemma~\ref{trans}.

\subsection{Rational powers}
For the applications to quaternion and octonion orders it will be useful to recognise from the trace and norm whether an element has a rational power.
\begin{lem}[Rational powers]\label{ratpow}
Let $\gamma$ be a non-zero element of an imaginary quadratic field, with trace $t$ and norm $\mathrm N$ to $\Q$, or a non-zero rational number, with $t=2\gamma$ and $\mathrm N=\gamma^2$. Some positive power of $\gamma$ is rational if and only if $t^2/\mathrm N\in\{0,1,2,3,4\}$.
\end{lem}
\begin{proof}
For rational $\gamma$ both sides hold, with $t^2/\mathrm N=4$. Otherwise put $z=\gamma\bar\gamma^{-1}$, where the bar is the non-trivial automorphism of the field. Then $\gamma^n\in\Q$ exactly when $z^n=1$, and
\[
 z+z^{-1}=\frac{t^2}{\mathrm N}-2 .
\]
If $z$ is a root of unity the left side is a rational algebraic integer in $[-2,2]$. Conversely the five integer values $-2,-1,0,1,2$ give roots of unity of orders $2,3,4,6,1$, respectively, by the quadratic equation for $z$.
\end{proof}

\section{Isotropic bases and CM fields}\label{cmsec}
\subsection{The field behind a commuting family}\label{fieldbehind}
For a finite family $T_0,\ldots,T_{h-1}$ of commuting expanding similarities satisfying (H), $K=\Q[T_0,\ldots,T_{h-1}]$ acts irreducibly. Every non-zero element has invariant kernel, hence is invertible with inverse in $K$ by Cayley--Hamilton. Thus $K$ is a field. For $0\ne v\in V$ the subspace $Kv$ is rational, non-zero and stable under every $T_i$, so $Kv=V$ by (H), and $k\mapsto kv$ is injective since $K$ is a field. Hence $\dim_K V=1$, and the choice of $v$ identifies $V$ with $K$, as in the two-matrix case of~\cite[Corollary~9.6]{CS}. Each $T_i$ then acts by multiplication by $\gamma_i=T_i(1)$, and $L$ is a full lattice whose multiplier ring is an order. Indeed it contains $\Z[T_0,\ldots,T_{h-1}]$ of full rank and lies in the ring of integers by the characteristic polynomial.

As a vector space over $\Q(\gamma_i)$, the field $K$ is a sum of $[K:\Q(\gamma_i)]$ copies of $\Q(\gamma_i)$. The characteristic polynomial of $T_i$ is therefore the corresponding power of the minimal polynomial of $\gamma_i$, and the eigenvalues of $T_i$ are the conjugates of $\gamma_i$. As $T_i$ is an expanding similarity, these conjugates all have the same modulus greater than one. We call such algebraic integers \emph{isotropic}. For any algebraic $\gamma\ne0$ the \emph{field of powers} $K_\gamma$ is the least $\Q(\gamma^n)$, $n\ge1$. A field of minimum degree lies in all others by taking common multiples, so $K_{\gamma^s}=K_\gamma$ for $s\ge1$.

We now drop (H). Let $K$ be any number field and let $\gamma_0,\ldots,\gamma_{h-1}\in K^\times$ act by scalar multiplication on $K^m$, $m\ge1$. The rational subspaces invariant up to powers are precisely the $F$-linear subspaces for $F=K_{\gamma_0}\cdots K_{\gamma_{h-1}}$. Indeed a rational subspace stable under a tuple of powers is stable under sums and products of these powers. The algebra they generate is a finite-dimensional domain over $\Q$, hence a field, and the subspace is linear over it. Every such field contains $F$, and some tuple generates $F$. Thus on $K$ condition (H) becomes
\[
 \tag{H$_K$} K_{\gamma_0}\cdots K_{\gamma_{h-1}}=K.
\]
When $m=1$ and $F\ne K$, $F$ itself is a proper invariant subspace up to powers. For a full lattice $L$ stable under these multipliers, assumed expanding, $L\cap F$ is automatic in every base by~\eqref{tracecriterion}. For arbitrary $m\ge1$ and expanding multipliers, the periods at infinity of any common automatic set $X$ on a stable full lattice in $K^m$ span an $F$-linear space $W_\infty(\mathbf1_X)$ by Lemma~\ref{pinf}. For two bases on $L=\Ok$ with $m=1$, this is the assertion of~\cite[Proposition~10.2]{CS} applied to the indicator of $X$.

\subsection{Why CM fields occur}
In a CM field $K$ with maximal real subfield $K^+$, every embedding intertwines conjugation with complex conjugation, since the two extensions of each real embedding of $K^+$ are conjugate. Thus $\gamma\bar\gamma$ for isotropic $\gamma$ is an algebraic integer with identical conjugates, hence an integer. The isotropic integers are exactly the Weil bases. Call one \emph{good} if $K_\gamma=K$, and two multiplicatively independent if they share no power.

\begin{prop}\label{minfield}
Let $\gamma$ be an algebraic integer whose conjugates all have the same modulus greater than one. Then $K_\gamma$ is rational or CM. In particular a commuting family of expanding similarities satisfying (H) in rank at least two comes from a CM field.
\end{prop}
\begin{proof}
Let $t$ be the common modulus of the conjugates of $\gamma$ and put $n_0=[\Q(\gamma):\Q]$. The norm of $\gamma$ is the product of its $n_0$ conjugates, so $t^{n_0}=|N_{\Q(\gamma)/\Q}(\gamma)|$ is a positive integer. Choose $x=\gamma^n$ generating $K_\gamma$ with $n$ divisible by $n_0$. This is possible by passing to a multiple of any minimising exponent, since $K_{\gamma^s}=K_\gamma$ for $s\ge1$. All conjugates of $x$ then have modulus $m_\gamma=t^n$, a positive integer.

Let $\sigma$ be an embedding of $K_\gamma=\Q(x)$ in $\mathbb C$. Since $\sigma(x)$ has modulus $m_\gamma$, we have $\sigma(x)\overline{\sigma(x)}=m_\gamma^2$. Since $\sigma$ fixes the rational number $m_\gamma^2$, this gives
\[
 \overline{\sigma(x)}=m_\gamma^2/\sigma(x)=\sigma\big(m_\gamma^2/x\big).
\]
Thus $\sigma(K_\gamma)$ is stable under complex conjugation. The automorphism $c_\sigma$ of $K_\gamma$ defined by $c_\sigma(y)=\sigma^{-1}(\overline{\sigma(y)})$ sends $x$ to $m_\gamma^2/x$. Since $x$ generates $K_\gamma$, all the $c_\sigma$ coincide. Writing $c$ for their common value, we obtain
\[
 \sigma(c(y))=\overline{\sigma(y)}\qquad(y\in K_\gamma)
\]
for every embedding $\sigma$, and $c^2$ is the identity.

If $c$ is trivial, then $x=m_\gamma^2/x$, so $x=\pm m_\gamma$ is rational and $K_\gamma=\Q$. Suppose that $c$ is not trivial. No embedding $\sigma$ is real, since a real embedding would give $\sigma(c(y))=\sigma(y)$ for all $y$. The fixed field $K_\gamma^+$ of $c$ has index two in $K_\gamma$. Every embedding of $K_\gamma^+$ in $\mathbb C$ extends to an embedding $\sigma$ of $K_\gamma$, and for $y$ fixed by $c$ the displayed identity gives $\overline{\sigma(y)}=\sigma(y)$. Thus $K_\gamma^+$ is totally real and $K_\gamma$ is a totally imaginary quadratic extension of it, that is, a CM field.

Now consider a finite commuting family satisfying (H) in rank at least two. By (H$_K$), the field $K$ of Section~\ref{fieldbehind} is the compositum of the $K_{\gamma_i}$. Complex conjugation preserves each of these fields and is compatible with every embedding on each of them, hence also on $K$. At least one factor is CM, since otherwise $K=\Q$ would give rank one. Thus $K$ is CM.

For an infinite commuting family satisfying (H), a finite non-empty subfamily generates the same stabilised algebra, since a basis of words uses only finitely many generators. That subfamily still satisfies (H). Every remaining map commutes with the resulting field $K$, so acts by a scalar on the one-dimensional $K$-space $V$. These scalars too are isotropic algebraic integers and hence Weil bases.
\end{proof}

\subsection{Weil bases in CM fields}\label{fieldclass}
The distinction between $K$ and $K^m$ is central to Theorem~\introref{thmCM}, which we now recall and prove. On $K$ itself condition (H) can hold, whereas for $m>1$ the coordinate subspaces of $K^m$ are invariant under all scalar maps. In this more general setting we describe the entire class of common automatic sets.
\begin{lthm}[Weil bases in CM fields]\label{thmCM}
Let $K$ be a CM field. For a Weil base $\gamma\in K$ let $K_\gamma$, its \emph{field of powers}, be the least of the fields $\Q(\gamma^n)$, $n\ge1$. In each part below, $F$ denotes the compositum of the fields of powers of the bases under consideration, and $\nu(n)$ denotes the number of prime factors of $n$ counted with multiplicity, with $\nu(1)=0$.
\begin{enumerate}
\item Let $L$ be a full lattice in $K$ stable under multiplication by $h\ge2$ Weil bases $\gamma_0,\ldots,\gamma_{h-1}$. These bases force eventual periodicity on $L$ if and only if, for every choice of positive integers $n_0,\ldots,n_{h-1}$,
\[
 \Q(\gamma_0^{n_0},\ldots,\gamma_{h-1}^{n_{h-1}})=K
 \quad\text{and}\quad
 \gamma_0^{n_0},\ldots,\gamma_{h-1}^{n_{h-1}}\ \text{are not all equal}.
\]
\item Let $L$ be a full lattice in $K^m$, $m\ge1$, stable under scalar multiplication by every member of a non-empty, possibly infinite family of Weil bases. If every pair of bases shares a power, their common automatic sets are exactly those automatic in any one of the bases, and some of these sets are not semilinear. Suppose now that some pair of bases shares no power. If $F=\Q$, the common automatic sets of the family are precisely the semilinear sets. If $F\ne\Q$, they are precisely the finite Boolean combinations of cosets $a+\Lambda$, where $a\in L$ and $\Lambda$ is a subgroup of finite index in $L\cap W$ for some $F$-linear subspace $W$ of $K^m$.
\item In the setting of part~(2), some subfamily of at most $\max(2,\nu([F:\Q]))$ bases has exactly the same common automatic sets. If every pair of bases shares a power, one base suffices.
\end{enumerate}
\end{lthm}
\begin{proof}
We treat the three parts in turn.

\emph{Part~(1).} In the Minkowski embedding with one coordinate per conjugate pair, a Weil base $\gamma$ scales lengths by $\sqrt{q_\gamma}$, so the bases are expanding similarities of $L$. By the calculation in Section~\ref{fieldbehind} with $m=1$, the rational subspaces invariant under $\gamma_0^{n_0},\ldots,\gamma_{h-1}^{n_{h-1}}$ are the linear subspaces of $K$ over the field generated by these powers. They reduce to $0$ and $K$ exactly when this field is $K$, since otherwise the field itself is a proper invariant subspace. Thus condition (H) of Theorem~\ref{periodic} is the first displayed condition. Two multiplication maps on $L$ agree exactly when the multipliers agree, as one sees by evaluating them at a non-zero $x\in L$. Thus condition (D) is the second displayed condition. Since $K$ is CM, it has degree at least two, and Theorem~\ref{periodic} gives part~(1).

\emph{Part~(2).} Write $\Gamma$ for the family. If every pair of bases shares a power, Lemma~\ref{trans} shows that all the bases have the same automatic sets, and by Lemma~\ref{orbitlift} the orbit of a non-zero point under one base is automatic for it but not semilinear. Suppose now that $\alpha,\beta\in\Gamma$ share no power. For all $a,b\ge1$ the element $\alpha^a-\beta^b$ of $K$ is non-zero, so multiplication by it is invertible on $K^m$ and cannot map a rational subspace $W$ into a proper subspace of $W$. With the direct sum of the Minkowski norms on $K^m$, the two bases are thus expanding similarities satisfying \sq. By Theorem~\ref{main} every set automatic in both is semilinear, hence so is every common automatic set of $\Gamma$, and by Theorem~\ref{geometry} these sets form $\G_\Gamma(L)$. A rational subspace $W$ is invariant up to powers of a base $\gamma$ if and only if it is stable under multiplication by $K_\gamma$. Indeed, if $\gamma^nW=W$, then $W$ is stable under the field $\Q(\gamma^n)$, which contains $K_\gamma$. Conversely, $K_\gamma=\Q(\gamma^n)$ for some $n$, and then $\gamma^nW\subseteq W$, with equality by injectivity. Stability under every $K_\gamma$ is stability under the ring they generate, which is the field $F$. Hence the subspaces invariant up to powers are exactly the $F$-linear ones, and no common choice of exponents is needed, even for an infinite family. If $F\ne\Q$, rational codimensions between $F$-linear subspaces are divisible by $[F:\Q]\ge2$, which excludes (G2), and (G1) gives the stated cosets. If $F=\Q$, every rational subspace is allowed, so all congruences and rational affine inequalities are available and Presburger elimination (Section~\ref{auto}) gives all semilinear sets.

\emph{Part~(3).} If every pair of bases shares a power, one base suffices by part~(2). Otherwise, by part~(2), a subfamily has the same common automatic sets as $\Gamma$ as soon as it contains a pair sharing no power and the compositum of its fields of powers is $F$. Starting from $\Q$, adjoin one at a time fields of powers of members of $\Gamma$ strictly enlarging the current compositum, until it equals $F$. Each step multiplies the degree by an integer at least two, and these integers multiply to $[F:\Q]$, so there are at most $\nu([F:\Q])$ steps. If there are at least two steps, the first two bases chosen have different fields of powers and therefore share no power, since $K_{\gamma^s}=K_\gamma$ for $s\ge1$. After exactly one step, adjoin a base sharing no power with the first. It exists since sharing a power is transitive (Section~\ref{obstrdef}) and some pair shares no power. With no steps, $F=\Q$ and any pair sharing no power suffices. In each case at most $\max(2,\nu([F:\Q]))$ bases are used.
\end{proof}
The bound in part~(3) also has a logarithmic form. Since every prime factor is at least two, $\nu([F:\Q])\le\lfloor\log_2[F:\Q]\rfloor$.

Parts~(2) and~(3) remain valid for a non-empty family of isotropic algebraic integers acting by scalar multiplication on a stable full lattice in $K^m$ for any number field $K$. Indeed, the compositum $F$ of their fields of powers is already generated by finitely many of them, since $[K:\Q]$ is finite. Thus $F$ is either $\Q$ or CM by the proof of Proposition~\ref{minfield}. Replace each multiplier by a positive power generating its field of powers. This preserves automaticity, the fields of powers and the relation of sharing a power. If $F\ne\Q$, the new multipliers are Weil bases in $F$ and a choice of $F$-basis identifies $K^m$ with $F^{m[K:F]}$, carrying the lattice to a full lattice stable under the new bases. If $F=\Q$, a further squaring gives ordinary integer bases, and the same conclusion follows from the scalar case.

For two Weil bases $\alpha,\beta$, part~(1) also follows from \cite[Corollary~9.5]{CS}. Its condition (H) is the first displayed condition, and its condition (Ind) asks that $\alpha^r\Ok\ne\beta^s\Ok$ for all $r,s\ge1$. By \cite[Lemma~9.3]{CS} this may equivalently be tested on $L$. For Weil bases, (Ind) is equivalent to the second displayed condition. Indeed, if $\alpha^r\Ok=\beta^s\Ok$, then $u=\alpha^r/\beta^s$ is a unit of $\Ok$. Its conjugates all have the same modulus, which is one since its norm is $\pm1$. It is a root of unity since its powers have monic minimal polynomials of bounded degree and bounded integer coefficients. Thus some powers of $\alpha$ and $\beta$ coincide. Conversely, equal powers generate equal principal ideals.

For $K=\Q(i)$ the only proper subfield is $\Q$. Every Gaussian integer of modulus greater than one is a Weil base, and its field of powers is $\Q$ exactly when some positive power lies in $\Q\cap\Z[i]=\Z$, that is, when it is a root of an integer in the sense of \cite{BFY}. Thus part~(1) recovers \cite[Theorem~1]{BFY} for subsets of $\Z[i]$. For a configuration with values in a finite set, the same conclusion follows by applying part~(1) to each level set and intersecting the resulting period lattices. This also explains the sharpness observed in~\cite[Remark~22]{BFY}. If both bases are roots of integers, their fields of powers are $\Q$ and (H) fails.

For two Weil bases satisfying the hypotheses of \cite[Question~10.1]{CS}, we have $L=\Ok^m$ and $F=K$. To recover the form of the cosets in that question, choose $n\ge1$ with $nL_W\subseteq \Lambda$. Then $\Lambda=(\Lambda+nL)\cap W$ since $nL\cap W=nL_W$, and $\Lambda+nL$ has full rank. Conversely every full-rank subgroup restricts to one of finite index in $L_W$.

For Weil bases, part~(1) of Theorem~\ref{thmCM} also answers \cite[Question~10.3]{CS} affirmatively. Under the joint field-generation hypothesis it suffices that some pair share no power, even when no pair satisfies (H). For a function with values in a finite alphabet, apply the result to each level set and intersect the finitely many period lattices.

\paragraph{Two expanding multipliers.}
Let $[K:\Q]>1$ and let $\alpha,\beta$ be expanding multipliers of a full lattice $L$ in $K$. Here the conjugates of a multiplier need not have the same modulus. In this setting it matters whether two powers have the same image on $L$. Indeed, $\alpha^r L=\beta^s L$ means that multiplication by $\alpha^r/\beta^s$ maps $L$ bijectively onto itself, and this ratio need not be a root of unity.

If $F=K_\alpha K_\beta$ is either $\Q$ or $K$, then
\[
             \SL\quad\Longleftrightarrow\quad
             \alpha^r L\ne\beta^s L\quad\text{for all }r,s\ge1 .
\]
Under this condition the common automatic sets are exactly the semilinear sets if $F=\Q$, and exactly the eventually periodic sets if $F=K$.

If $F=K$, only $0$ and $K$ are invariant up to powers. By Theorem~\ref{geometry} a common automatic set is semilinear exactly when it is eventually periodic. This also holds for a single base $\gamma$ with $K_\gamma=K$. For the pair, \textup{(H)} holds and we conclude by \cite[Lemma~9.3 and Corollary~9.5]{CS}.

If $F=\Q$, take powers $a=\alpha^u$ and $b=\beta^v$ in $\Z_{>1}$. This preserves automaticity by Lemma~\ref{trans}. The image condition is precisely multiplicative independence of $a,b$. Indeed, $\alpha^r L=\beta^s L$ gives $a^{rv}L=b^{su}L$ by commutativity, hence $a^{rv}=b^{su}$ by comparing indices. Conversely, equal powers of $a,b$ give equal images. Now apply Theorems~\ref{main} and~\ref{geometry} to the two scalar maps.

These two cases exhaust all possibilities when $K$ has no proper intermediate field over $\Q$, in particular in prime degree. In degree three, $K_\gamma=\Q$ exactly when $\gamma^3\in\Q$. Indeed, a rational power makes all conjugate moduli equal, so multiplication by $\gamma$ is a similarity and Section~\ref{oddrank} applies.

Both cases occur on the same lattice in a cubic field. Let $\theta=\sqrt[3]{2}$ and $L=\Z[\theta]$. The norms of $\theta,3,3+\theta$ are $2,27,29$, so comparison of indices gives the image condition for both $(\theta,3)$ and $(\theta,3+\theta)$. For the first pair $F=\Q$, so the common automatic sets are precisely the semilinear sets. The conjugate moduli of $3+\theta$ are all at least $3-\theta>1$ and are not all equal. Thus $3+\theta$ is expanding but has no rational power. For the second pair $F=\Q(\theta)$, so only the eventually periodic sets remain.

\subsection{Which bases give the rational case?}\label{rootlines}
Let $K$ be a CM field with group of roots of unity $\mu_K$. A Weil base $\gamma$ has $K_\gamma=\Q$ exactly when $\gamma/\bar\gamma$ is a root of unity. Indeed, if $\gamma^n$ is rational, then $(\gamma/\bar\gamma)^n=1$. Conversely, if $(\gamma/\bar\gamma)^n=1$, then $\gamma^n$ is real and $\gamma^{2n}=q_\gamma^n$. Put $w=|\mu_K|$, write $[x]=x\Q^\times$ for $x\in K^\times$ and set
\[
 \begin{aligned}
 \mathcal X_K&=\{[x]:x\in K^\times,\ x^n\in\Q^\times\text{ for some }n\ge1\},\\
 \mathcal Q_K&=\{q\Q^{\times2}:q\in\Q_{>0},\ \sqrt q\in K\},\\
 \mathcal M_K&=\{\zeta\in\mu_K:q\zeta\in K^{\times2}\text{ for some }q\in\Q_{>0}\}.
 \end{aligned}
\]
These are multiplicative groups, the first being the torsion in $K^\times/\Q^\times$.
\begin{prop}[Rational lines]\label{linesprop}
Let $R$ be any order in a CM field $K$. The rational lines containing a Weil base $\gamma\in R$ with $K_\gamma=\Q$ are exactly the lines in $\mathcal X_K$. On each such line $\Q x$, the group $R\cap\Q x$ is infinite cyclic and every element of modulus greater than one is such a base. There is an exact sequence
\[
 1\longrightarrow\mathcal Q_K
 \xrightarrow{\ q\mapsto[\sqrt q]\ }\mathcal X_K
 \xrightarrow{\ [x]\mapsto x/\bar x\ }\mathcal M_K
 \longrightarrow1 .
\]
If $s$ is the number of real quadratic subfields of $K$, the number of lines is $(s+1)w/2$ or $(s+1)w$.
\end{prop}
\begin{proof}
For $[x]\in\mathcal X_K$ all conjugates have equal modulus, so $x\bar x=q\in\Q_{>0}$ and $x^2=q(x/\bar x)$ with $x/\bar x\in\mu_K$. Conversely $x^2=q\zeta$ gives $x^{2w}=q^w$ and $x\bar x=q$ by positivity, proving surjectivity. Each rational line meets the order in rank one, with integral $q$ there. The kernel consists of real classes with rational square, identified with $\mathcal Q_K$ since two square roots span the same line exactly when the radicands differ by a rational square. Its non-trivial elements correspond to the real quadratic subfields. Finally $\mu_K^2\subseteq\mathcal M_K$ has index at most two there and index two in $\mu_K$.
\end{proof}
Both counts occur. For an imaginary quadratic field take $x=1+\zeta$ for $\zeta\ne-1$, and a purely imaginary $x\ne0$ for $-1$, giving $\mathcal M_K=\mu_K$. For $\zeta_8=e^{2\pi i/8}$ and $K=\Q(\zeta_8)$ one has $s=1,w=8$ since $K^+=\Q(\sqrt2)$ and no proper multiple of eight has totient at most four. If $x^2=q\zeta_8$ for $q\in\Q_{>0}$, then $(x+\bar x)^2=q(2+\sqrt2)$ for the standard primitive root. Its norm $2q^2$ from $\Q(\sqrt2)$ cannot be a rational square. Thus $\mathcal M_K=\mu_4$ and there are eight lines.

\section{Arithmetic of Weil bases}\label{arith}
Unless otherwise specified, $K$ is a CM field of degree $2g$ and $R$ is an order in $K$. We construct good bases, then ask how several proper fields of powers can suffice together.

\begin{samepage}\begin{prop}[Existence of good bases]\label{prop:existence}
Let $R$ be an order in a CM field $K$, and put $c_R=[\Ok:R]$. Let $p\nmid c_R$ be any rational prime splitting completely in $K$. For a prime ideal $\mathfrak P$ above $p$, let $k$ be the order of its ideal class. There is a good Weil base $\gamma_0\in\Ok$ with $q_{\gamma_0}=p^{2k}$. A power $\gamma=\gamma_0^m$ belongs to $1+c_R\Ok\subseteq R$ and is good with $q_\gamma=p^{2km}$. One may take $m=1$ if $c_R=1$, and otherwise the multiplicative order of $\gamma_0$ modulo $c_R\Ok$.

The prime $p$ may be chosen outside any prescribed finite set. In particular $R$ contains infinitely many pairwise multiplicatively independent good Weil bases.
\end{prop}\end{samepage}
\begin{proof}
We single out one prime by its valuation, then pass to the order by a congruence. Since $p$ splits completely, $\overline{\mathfrak P}\ne\mathfrak P$. By finiteness of the class group write $\mathfrak P^k=\pi\Ok$. Put
\[
  \gamma_0=p^k\frac{\bar\pi}{\pi},\qquad
  \gamma_0\Ok=(p\Ok)^k\overline{\mathfrak P}^{\,k}\mathfrak P^{-k}.
\]
The exponents above $p$ are $0$ at $\mathfrak P$, $2k$ at $\overline{\mathfrak P}$ and $k$ elsewhere. Hence $\gamma_0$ is integral with $q_{\gamma_0}=p^{2k}$. A change of generator by a unit $u$ contributes the root of unity $\bar u/u$ by the argument following the proof of Theorem~\ref{thmCM}.

The unique zero above $p$ persists under powers. Suppose that $\gamma_0^n$ belonged to a proper subfield $F$ for some $n\ge1$, and put $\mathfrak q=\mathfrak P\cap F$. Since $p$ splits completely in $K$, there are $[K:F]$ primes above $\mathfrak q$, all of ramification index one. An element of $F^\times$ has the same valuation at each of them, whereas $\gamma_0^n$ has valuation zero only at $\mathfrak P$. This proves that $\gamma_0$ is good.

Since $c_R\Ok\subseteq R$ and $p\nmid c_R$, the stated power lies in $1+c_R\Ok$ by reduction in the finite unit group when $c_R>1$.

Let $f$ be the minimal polynomial of an integral primitive element of the Galois closure, and $a\in\Z$ with $f(a)\ne0$. Let $b$ be the product of the primes to avoid and those dividing $c_R\operatorname{disc}(f)$. Following Schur \cite{Schur}, use
\[
             f(a+bf(a)X)/f(a)\in1+bX\Z[X].
\]
Choose an integer argument giving absolute value greater than one. Any prime divisor of the value avoids $b$ and gives a linear factor of $f$ modulo that prime. It divides neither the index nor the field discriminant, so by Dedekind--Kummer it is unramified and has a prime of residue degree one above it. Galois transitivity gives complete splitting, hence also in $K$ \cite[Chapter~I]{Neukirch}. Distinct primes give independent bases by comparing $q_\gamma$.
\end{proof}
For principal $\mathfrak P$ this gives $q_{\gamma_0}=p^2$. Appendix~\ref{jac} gives a direct cyclotomic construction with $q=p^g$ before passage to a suborder.

\begin{cor}[Pairs of the same expansion factor]\label{equal}
Every order $R$ in a CM field contains infinitely many pairs $(\gamma,\bar\gamma)$ of good Weil bases with the Cobham property and the same expansion factor within each pair.
\end{cor}
\begin{proof}
In Proposition~\ref{prop:existence} both $\gamma,\bar\gamma$ lie in $1+c_R\Ok$, even if $\bar R\ne R$. Equal powers would have equal exponents by modulus and lie in $K^+$, contradicting goodness. Theorem~\ref{thmCM}(1) therefore gives the Cobham property for each pair, and varying $p$ gives infinitely many such pairs.
\end{proof}
\begin{cor}[Conjugation]\label{conjcor}
Let $R$ be an order in a CM field $K$ with $\bar R=R$, and let $\beta\in R$ be a Weil base with $K_\beta=K$. If $X\subseteq R$ is $\beta$-automatic and $\bar X=X$, then $X$ is eventually periodic.
\end{cor}
\begin{proof}
Since $\bar X=X$, conjugation makes $X$ automatic in base $\bar\beta$ as well, by Lemma~\ref{trans}. As in the preceding proof, $\beta$ and $\bar\beta$ share no power, so Theorem~\ref{thmCM}(1) gives eventual periodicity. For $\Z[i]$ this recovers~\cite[Corollary~23]{BFY} in contrapositive form.
\end{proof}

\subsection{Joint generation by proper subfields}
For any Galois number field $K$, put $w=|\mu_K|$. For each $\gamma\in K^\times$ we have
\begin{equation}\label{galoistest}
 K_\gamma=\Q(\gamma^w),\qquad
 \operatorname{Gal}(K/K_\gamma)=
 \{\sigma\in\operatorname{Gal}(K/\Q):\sigma(\gamma)/\gamma\in\mu_K\}.
\end{equation}
Indeed, $\sigma$ fixes a positive power of $\gamma$ precisely when $\sigma(\gamma)/\gamma$ is a root of unity in $K$, or equivalently when $\sigma$ fixes $\gamma^w$. The subgroup fixing some positive power of $\gamma$ is therefore the one fixing $K_\gamma$ pointwise.

We now return to Weil bases in a CM field $K$. If $K$ is Galois, condition (H$_K$) asks for trivial intersection of the displayed subgroups. Whether or not $K$ is Galois, if it has no proper CM subfield, Proposition~\ref{minfield} gives $K_\gamma\in\{\Q,K\}$ for every Weil base $\gamma$ in $K$. Thus (H$_K$) holds exactly when at least one base is good. This applies when $K/\Q$ is Galois and its group is a $2$-group with a unique involution. Every non-trivial subgroup then contains conjugation. It also applies when $K$ is a non-Galois quartic CM field. Its only non-trivial proper subfield is $K^+$, since two distinct quadratic subfields would make $K$ biquadratic.

Given finitely many CM subfields $F_1,\ldots,F_h$ with compositum $K$, apply Proposition~\ref{prop:existence} in each order $R\cap F_i$, excluding primes already used. Conjugation restricts to CM conjugation. This realises the prescribed fields of powers by pairwise independent Weil bases. An inclusion-minimal generating family of at least two fields yields an inclusion-minimal family for the Cobham property.

\paragraph{Sharpness as the field varies.}
The bound of Theorem~\ref{thmCM}(3) and its logarithmic form are both attained in degree $2^s$ for every $s\ge2$, since $\nu(2^s)=\log_2(2^s)=s$ and the following construction requires $s$ bases. For distinct odd primes $p_j$ take the compositum of $F_j=\Q(\sqrt{-p_j})$, $1\le j\le s$. The square classes are independent by valuation. Inductively the products of distinct radicals are joint eigenvectors of independent sign changes with distinct characters. A square root of the next radicand in the field would be sent to itself or its negative by every sign change. It would therefore be a rational multiple of one such product, contrary to independence of the square classes. Thus the degree is $2^s$. Conjugation has totally real fixed field of index two, so we may choose one base for each $F_j$ as above. Together the bases force eventual periodicity. Deleting any one of them leaves a proper compositum $F^\prime$. The trace $R\cap F^\prime$ is automatic in every remaining base by~\eqref{tracecriterion} and is not eventually periodic. Thus each deletion strictly enlarges the common automatic class.

\paragraph{A product test.}
For a list of $h\ge1$ Weil bases in $K$, even without the Galois assumption, (H$_K$) holds exactly when some product $\prod_i\gamma_i^{n_i}$, $n_i>0$, is good. Some power of any product lies in the compositum. Conversely, for distinct embeddings $\sigma,\tau$ some $\sigma(\gamma_i)/\tau(\gamma_i)$ has infinite order under (H$_K$), else the embeddings agree on the compositum. Modulo torsion these ratios generate a free abelian group of positive rank. Choose a coordinate in which the images $a_i$ of the ratios are not all zero. If $\prod_i(\sigma(\gamma_i)/\tau(\gamma_i))^{n_i}$ is a root of unity, then $\sum_i a_i n_i=0$. For $(n_1,\ldots,n_h)=(1,m,\ldots,m^{h-1})$ each unordered pair of embeddings thus excludes at most $h-1$ values of $m$, the roots of a non-zero polynomial of degree at most $h-1$. Hence some $1\le m\le 1+(h-1)\binom{[K:\Q]}{2}$ gives a product all of whose positive powers have $[K:\Q]$ distinct images.

\paragraph{Three bases are sometimes necessary.}
Take $\gamma_j=2+\sqrt{-j}$ for $j=1,2,3$ on the order generated by the radicals. The field has degree eight by the independent square classes (sign and valuations at $2,3$). The ratio $\gamma_j/\bar\gamma_j$ has trace $16/(4+j)-2\notin\Z$ in its quadratic field, so each field of powers is the corresponding quadratic field. The values $q_{\gamma_j}=5,6,7$ are pairwise multiplicatively independent. The triple has the Cobham property, but every pair fails (H) on this lattice. On $\Z[i,\sqrt{-2}]$ in $\Q(i,\sqrt2)$ the first two already suffice.

\begin{cor}[Cyclotomic rings]\label{cyclo}
Let $N\ge3$, put $\zeta_N=e^{2\pi i/N}$ and let $\alpha,\beta$ be multiplicatively independent Weil bases in $R=\Z[\zeta_N]$. The pair has the Cobham property if and only if no proper subfield of $K=\Q(\zeta_N)$ contains both a positive power of $\alpha$ and a positive power of $\beta$. Infinitely many pairs satisfying this criterion exist.
\end{cor}
\begin{proof}
The subfield condition is precisely $K_\alpha K_\beta=K$, so the equivalence follows from Theorem~\ref{thmCM}(1). Proposition~\ref{prop:existence} supplies infinitely many such pairs by taking bases associated with distinct primes.
\end{proof}
Appendix~\ref{jac} constructs such pairs using Jacobi sums. For $N=8$ there is also an elementary example.
The bases $\alpha=1+2i$ and $\beta=1+\sqrt{-2}$ have $q_\alpha=5$ and $q_\beta=3$ and generate $\Q(\zeta_8)$ jointly under all powers. Indeed, for $z=\gamma/\bar\gamma$ the number $z+z^{-1}=(\gamma+\bar\gamma)^2/(\gamma\bar\gamma)-2$ equals $-6/5$ and $-2/3$, respectively. It is not an integer, so $z$ is not a root of unity and the fields of powers are $\Q(i)$ and $\Q(\sqrt{-2})$.

\section{Automaticity on a definite quaternion order}\label{quat}
Let $\mathbb D$ be a definite quaternion algebra over $\Q$. Thus $\mathbb D\otimes_\Q\R$ is Hamilton's real quaternion algebra $\mathbb H$. Write
\[
 t(x)=x+\bar x,\qquad \mathrm{N}(x)=x\bar x,\qquad |x|=\sqrt{\mathrm{N}(x)}
\]
for reduced trace, reduced norm and Euclidean length. In particular $\mathbb D$ is a division algebra since $x^{-1}=\bar x/\mathrm{N}(x)$ for $x\ne0$. Let $R$ be any order in $\mathbb D$, not necessarily maximal.

\paragraph{Choice of side.}
For $\gamma\in R$ with $\mathrm{N}(\gamma)>1$ we consider left multiplication $\mathsf{L}_\gamma:x\mapsto\gamma x$. In a $\Z$-basis of $R$ this is an integer matrix of size four. Since $|\gamma x|=|\gamma||x|$, it is a similarity of factor $|\gamma|$, and $[R:\gamma R]=\mathrm{N}(\gamma)^2$. Given a finite digit set containing zero and representing all elements, read
\[
 x=d_0+\gamma d_1+\cdots+\gamma^{n-1}d_{n-1}
 \quad\text{in the order } d_0,d_1,\ldots,d_{n-1}.
\]
Since each power of $\gamma$ multiplies its digit on the left, the expansion makes sense even when the digits do not commute with $\gamma$. By Section~\ref{auto}, $X\subseteq R$ is $\gamma$-automatic if and only if for every $C>0$ the following family is finite.
\[
\big\{\{x\in R:c+\gamma^n x\in X\}: n\ge0,\ c\in R,\ |c|\le C|\gamma|^n\big\}.
\]
The arithmetic criterion below is stated for two left multiplications. Passing to the opposite algebra gives the same criterion for two right multiplications. For a left and a right multiplication, the general criterion of Theorem~\ref{periodic} still applies.

\paragraph{Two quadratic planes.}
Every $x\in \mathbb D$ satisfies $x^2-t(x)x+\mathrm{N}(x)=0$. For $x\notin\Q$ the discriminant is negative, so $\Q[x]$ is imaginary quadratic. Every non-central positive power generates this same field. In $\mathbb H$ two elements commute precisely when their imaginary parts are linearly dependent, since the commutator is twice their cross product. Thus two non-central elements commute exactly when their quadratic fields coincide. Indeed the centraliser of $x$ in $\mathbb D$ contains $\Q[x]$ and has dimension at most two, as the real centraliser is a plane and rational independence in $\mathbb D$ persists after scalar extension.

\subsection{An arithmetic characterisation}
\begin{samepage}\begin{lthm}[Quaternion orders]\label{qthm}
Let $R$ be an order in a definite quaternion algebra $\mathbb D$ over $\Q$. Use left multiplication by $\alpha,\beta\in R$ of reduced norms greater than one. The following are equivalent.
\begin{enumerate}
\item The subsets of $R$ automatic in both bases are precisely the sets differing by finitely many points from a union of cosets of an additive subgroup of rank four.
\item For every $r,s\ge1$, the unital $\Q$-algebra $\Q[\alpha^r,\beta^s]$ generated by $\alpha^r,\beta^s$ is $\mathbb D$.
\item $\alpha\beta\ne\beta\alpha$ and neither base has a positive power in $\Q$.
\item The following finite tests hold:
\[
 \alpha\beta-\beta\alpha\ne0,\qquad
 \frac{t(\gamma)^2}{\mathrm{N}(\gamma)}\notin\{0,1,2,3,4\}
 \quad(\gamma=\alpha,\beta).
\]
\end{enumerate}
\end{lthm}\end{samepage}
\begin{proof}
We pass from invariant spaces to the generated algebra, then to imaginary directions and a trace test. For fixed exponents put $\mathbb D_{r,s}=\Q[\alpha^r,\beta^s]$. If $\mathbb D_{r,s}$ is proper it is a non-zero proper invariant rational subspace for left multiplication by $\alpha^r$ and $\beta^s$. Suppose $\mathbb D_{r,s}=\mathbb D$ and let a common invariant subspace contain $w\ne0$. By associativity $\mathsf L_x\mathsf L_y=\mathsf L_{xy}$, so the subspace is stable under $\mathsf L_z$ for every $z$ in the algebra generated by $\alpha^r$ and $\beta^s$. It therefore contains $\mathbb D w=\mathbb D$, as $w$ is invertible. For octonions the identity $\mathsf L_x\mathsf L_y=\mathsf L_{xy}$ can fail (Section~\ref{oct}). Thus (2) is exactly (H). It also implies (D), since equal powers generate an algebra of dimension at most two. Theorem~\ref{periodic} gives the equivalence with (1).

A central power or a commuting pair violates (2). Conversely under (3) the powers retain their two distinct quadratic fields. For $x=\alpha^r$, $y=\beta^s$, the pure parts $u=x-t(x)/2$ and $v=y-t(y)/2$ are independent over $\R$. The four elements $1,u,v,uv-vu$ belong to $\mathbb D_{r,s}$ and are independent, since the last is a non-zero pure vector perpendicular to both $u$ and $v$. This proves (2).

Finally, by the paragraph on quadratic planes, $\Q[\gamma]$ is $\Q$ or an imaginary quadratic field, and $t(\gamma)$, $\mathrm N(\gamma)$ are the trace and norm of $\gamma$ there, with the convention of Lemma~\ref{ratpow} when $\gamma\in\Q$. Lemma~\ref{ratpow} therefore gives (3)$\Leftrightarrow$(4).
\end{proof}
\paragraph{A witness whenever the criterion fails.}
Choose $r,s$ with $\mathbb D_{r,s}$ proper. Then $\mathbb D_{r,s}$ is $\Q$ or an imaginary quadratic field. The set $R\cap \mathbb D_{r,s}$ has rank one or two and is automatic in both bases by~\eqref{tracecriterion}. It cannot be eventually periodic.

For example, in Hamilton's rational quaternion algebra with $i^2=j^2=-1$ and $ij=k=-ji$, take the Lipschitz order $R=\mathcal H=\Z+\Z i+\Z j+\Z k$. The bases $1+i$ and $2+j$ do not commute, yet $(1+i)^4=-4$. Thus $R\cap\Q(j)$ is automatic in both bases and is not eventually periodic. Here (H) fails, although the independent expansion factors $\sqrt2,\sqrt5$ imply \sq.

\paragraph{The same criterion in rank three.}
On the lattice $R^0=R\cap\ker t$ of pure quaternions put $C_\gamma(x)=\gamma x\bar\gamma$. Since $\gamma$ is integral, $t(\gamma)\in\Z$ and $\bar\gamma\in R$. The map $C_\gamma$ is $\mathrm N(\gamma)$ times conjugation by $\gamma$, so it preserves $R^0$ and is a similarity of factor $\mathrm N(\gamma)$. For $\alpha,\beta$ as in Theorem~\ref{qthm}, the pair $C_\alpha,C_\beta$ forces eventual periodicity on $R^0$ exactly under condition~\textup{(3)} of that theorem.

If $\gamma$ has a rational power, some power of $C_\gamma$ is scalar. Otherwise every positive power of $C_\gamma$ has just one invariant real line, the axis spanned by $\gamma-\bar\gamma$. Indeed, on a line invariant under $C_\gamma^n$, conjugation by $\gamma^n$ acts by a sign. Every vector on the line thus commutes with the non-central element $\gamma^{2n}$ and lies on the axis. By orthogonality the only invariant plane is the perpendicular plane. Under condition~\textup{(3)} the axes are distinct, giving (H) and excluding equal powers. If exactly one map has a scalar power, the axis of the other is a common invariant line up to powers. If both do, any rational line will do. If neither does but \textup{(3)} fails, the axes coincide. The claim follows from Theorem~\ref{periodic}.

In the basis $(i,j,k)$ of the pure Lipschitz quaternions, $C_{2+k}$ and $C_{2+i}$ are precisely the matrices $A,B$ at the end of Section~\ref{alg}.

\subsection{Two examples}

\paragraph{Equal norms.}
Return to the Lipschitz order with ordered basis $(1,i,j,k)$. For $\alpha=2+i$, $\beta=2+j$ the matrices in the indicated basis, acting on columns, are
\[
 \mathsf{L}_\alpha=\begin{pmatrix}2&-1&0&0\\1&2&0&0\\0&0&2&-1\\0&0&1&2\end{pmatrix},
 \qquad
 \mathsf{L}_\beta=\begin{pmatrix}2&0&-1&0\\0&2&0&1\\1&0&2&0\\0&-1&0&2\end{pmatrix}.
\]
Both factors are $\sqrt5$. The commutator of the bases is $2k$ and both trace quotients are $16/5$. Theorem~\ref{qthm} applies equally to the Hurwitz order $R+\Z(1+i+j+k)/2$, with the matrices expressed in a basis of that lattice.

\paragraph{Even the first images can coincide.}
In the same Lipschitz order take $\alpha=2+i+j$ and $\beta=\alpha i=-1+2i-k$. Since $i$ is a unit, $\alpha R=\beta R$, so the image condition in~\cite[Question~10.4]{CS} fails already at $r=s=1$. The two maps nevertheless force eventual periodicity by Theorem~\ref{qthm}, since their imaginary directions are independent and the two trace quotients are $16/6$ and $4/6$.
\section{Automaticity on a positive definite octonion order}\label{oct}
On a quaternion order two bases can force eventual periodicity. On an octonion order a pair can already force semilinearity, but at least three bases are needed to force eventual periodicity. For a triple the question is whether a proper non-zero rational subspace remains invariant after passage to suitable powers. When none of the bases has a rational power and their imaginary parts are independent, the answer depends on a square class over $\Q$.

\subsection{The rational directions that survive passage to powers}
Let $\mathcal O$ be a positive definite octonion algebra over $\Q$. This means an eight-dimensional unital algebra with a positive definite quadratic form $\mathrm{N}$ satisfying $\mathrm{N}(xy)=\mathrm{N}(x)\mathrm{N}(y)$. In particular $\mathrm{N}(1)=1$. Let $R$ be an order in $\mathcal O$. Define
\[
 \langle x,y\rangle=\tfrac12\big(\mathrm{N}(x+y)-\mathrm{N}(x)-\mathrm{N}(y)\big),
 \qquad \bar x=2\langle x,1\rangle 1-x.
\]
Identifying scalars with multiples of $1$, we have $t(x)=x+\bar x=2\langle x,1\rangle$. Write $u(x)=x-t(x)/2\in1^\perp$ for the imaginary part of $x$. These operations extend to the real octonions on passing to $\mathcal O\otimes_\Q\mathbb R$ (see~\cite{Baez} for the real algebra).

Since the octonion product need not be associative, we distinguish multiplication in $\mathcal O$ from composition of the operators $\mathsf L_x$. Polarising $\mathrm{N}(xy)=\mathrm{N}(x)\mathrm{N}(y)$ in $y$ gives $\mathsf{L}_x^*\mathsf{L}_x=\mathrm{N}(x)I$, where the adjoint is taken for $\langle\, ,\,\rangle$. Replacing $x$ by $x+1$ and subtracting the identities for $x$ and $1$ gives $\mathsf{L}_x^*+\mathsf{L}_x=2\langle x,1\rangle I=t(x)I$. Hence $\mathsf{L}_x^2=t(x)\mathsf{L}_x-\mathrm{N}(x)I$. Applying this to $1$ yields the quadratic identity $x^2-t(x)x+\mathrm{N}(x)=0$ and thus $\mathsf{L}_x^2=\mathsf{L}_{x^2}$.
For non-scalar $x$, the multiplication table on the span of $1,x$ identifies it with $\Q[X]/(X^2-t(x)X+\mathrm{N}(x))$. In particular this two-dimensional algebra is associative.

For $\gamma\in R$ with $\mathrm{N}(\gamma)>1$ use the integer similarity $\mathsf{L}_\gamma:x\mapsto\gamma x$. As just shown, $\mathsf{L}_\gamma^2=\mathsf{L}_{\gamma^2}$ and hence $\mathsf{L}_\gamma^n=\mathsf{L}_{\gamma^n}$ by the quadratic recurrence. Thus low-digit expansions have the same meaning as in Section~\ref{quat}. For distinct elements we keep the parentheses: $\mathsf{L}_x\mathsf{L}_y(z)=x(yz)$ need not equal $(xy)z$.

Given $h\ge2$ elements $\gamma_0,\ldots,\gamma_{h-1}\in R$ of norm greater than one, retain the indices
\[
 \mathcal I_*=\{j:t(\gamma_j)^2/\mathrm{N}(\gamma_j)\notin\{0,1,2,3,4\}\},
 \qquad \mathcal U=\spn\{u(\gamma_j):j\in \mathcal I_*\},\qquad r=\dim_\Q \mathcal U.
\]
For non-scalar $\gamma_j$ the quadratic algebra $\spn\{1,\gamma_j\}$ described above is an imaginary quadratic field, since $t(\gamma_j)^2<4\mathrm N(\gamma_j)$ by the Cauchy--Schwarz inequality. Applying Lemma~\ref{ratpow} in this field, and using its scalar case for $\gamma_j\in\Q$, we obtain $j\in\mathcal I_*$ if and only if $\gamma_j^n\notin\Q$ for every $n\ge1$. For $r=3$ we need an invariant that distinguishes rational from real decompositions. Write $\Delta(\mathcal U)$ for the determinant of the Gram matrix of a rational basis of $\mathcal U$, modulo squares in $\Q^\times$. The Gram matrix has entries $\langle u_i,u_j\rangle$ for a basis $(u_i)$ of $\mathcal U$. A basis change with matrix $\Xi$ multiplies the determinant by $(\det \Xi)^2$, so its class in $\Q^\times/(\Q^\times)^2$ is well defined. The factor $1/2$ in the definition of the inner product is essential here, since omitting it would multiply the determinant by $2^3$ and change its square class.

\begin{lthm}[Octonion orders]\label{othm}
Let $R$ be an order in a positive definite rational octonion algebra, and let $\gamma_0,\ldots,\gamma_{h-1}\in R$ have $\mathrm{N}(\gamma_i)>1$, with $h\ge2$. Let $\mathcal U$ be the rational span of the imaginary parts $(\gamma_j-\bar\gamma_j)/2$ of the bases having no positive power in $\Q$, and put $r=\dim_\Q\mathcal U$. For $r=3$ write $\Delta(\mathcal U)$ for the square class of the Gram determinant of a rational basis of $\mathcal U$ for $\langle x,y\rangle=(\mathrm{N}(x+y)-\mathrm{N}(x)-\mathrm{N}(y))/2$. These left multiplications force eventual periodicity on $R$ if and only if
\[
 \boxed{\quad r\ge4\qquad\text{or}\qquad
 r=3\ \text{ and }\ \Delta(\mathcal U)\ne 1\text{ in }\Q^\times/(\Q^\times)^2.\quad}
\]
Whenever the criterion fails, some additive subgroup of $R$ of rank four is automatic in every base and is not eventually periodic.
\end{lthm}
\begin{proof}
We reduce to the surviving imaginary directions. Three directions give the critical case, from which we deduce the others. For $j\in \mathcal I_*$ every positive power of $\mathsf{L}_{\gamma_j}$ is of the form $cI+d\mathsf{L}_{u(\gamma_j)}$ with $c,d\in\Q$ and $d\ne0$. All other bases can simultaneously be raised to scalar powers. Thus for any tuple of powers a common invariant subspace is invariant under every retained direction. Conversely choose scalar powers for the discarded indices. Then every subspace stable under the retained directions is common invariant for this tuple. Hence irreducibility for every tuple of powers is equivalent to irreducibility of the operators $\mathsf{L}_u$, $u\in \mathcal U$, on $\mathcal O$ over $\Q$.

If $r\ge2$, choose two retained bases with independent imaginary parts. All their positive powers have non-zero imaginary parts on the same two independent lines. Hence (D) holds. By Theorem~\ref{periodic} it remains in this case to determine irreducibility. For $r\le1$ we shall exhibit an invariant four-dimensional space directly.

\emph{Three directions.} Choose rational orthogonal non-zero vectors $u_1,u_2,u_3$ spanning $\mathcal U$ when $r=3$. Put $P_i=\mathsf{L}_{u_i}$ and $q_i=\mathrm{N}(u_i)$. For $u,v\in1^\perp$ we have $\mathsf L_u^2=-\mathrm N(u)I$, and expanding $\mathsf L_{u+v}^2=-\mathrm N(u+v)I$ gives
\begin{equation}\label{clifford}
 \mathsf L_u\mathsf L_v+\mathsf L_v\mathsf L_u=-2\langle u,v\rangle I .
\end{equation}
For the orthogonal vectors $u_i$ we obtain the Clifford relations
\[
 P_i^2=-q_i I,\qquad P_iP_j=-P_jP_i\quad(i\ne j).
\]
Moving one $P_i$ across the other two factors changes the sign twice, so $\Pi{}=P_1P_2P_3$ commutes with the three operators. Reordering $\Pi^2$ takes three exchanges, and the sign $(-1)^3$ compensates the three negative squares. Thus $\Pi{}^2=\delta I$ for $\delta=q_1q_2q_3$, a representative of $\Delta(\mathcal U)$. The polynomial $X^2-\delta$ has distinct real roots, so the operator splits over $\R$. The two eigenspaces $\mathcal W_\pm$ for $\pm\sqrt\delta$ have dimension four. Indeed, the vectors of $1^\perp$ perpendicular to $\mathcal U$ form a space of dimension four. Choose $w\ne0$ among them and put $Q=\mathsf L_w$. By~\eqref{clifford}, $Q$ anticommutes with each $P_i$, hence with $\Pi$, and $Q^2=-\mathrm N(w)I$ is invertible. Thus $Q$ maps $\mathcal W_+$ isomorphically onto $\mathcal W_-$, and the two dimensions add up to eight.

Each $\mathcal W_\pm$ is already irreducible under $P_1,P_2$. To see this, note that $P_1$ and $P_2$ are skew-adjoint since $\mathsf L_x^*=t(x)I-\mathsf L_x$ and $t(u_i)=0$. So is $P_1P_2$ by anticommutation. For distinct $A,B\in\{I,P_1,P_2,P_1P_2\}$, the relations make $A^*B$ a scalar multiple of one of these three skew-adjoint operators. Thus $\langle Ax,Bx\rangle=0$ for every $x$. For $0\ne x\in\mathcal W_\pm$ the four vectors $x,P_1x,P_2x,P_1P_2x$ are therefore non-zero and mutually orthogonal, so they span $\mathcal W_\pm$.

Let $S$ be a real subspace invariant under the three operators. The projectors $(I\pm\Pi/\sqrt\delta)/2$ are polynomials in $\Pi$, so they preserve $S$, and $S=(S\cap\mathcal W_+)\oplus(S\cap\mathcal W_-)$. Each intersection is stable under $P_1,P_2$, hence is zero or the whole eigenspace. The only non-zero proper possibilities are therefore $\mathcal W_+$ and $\mathcal W_-$.

If $\delta$ is a square, both eigenspaces are defined over $\Q$. Otherwise neither contains a non-zero rational vector, since $\Pi x=\pm\sqrt\delta\,x$ is impossible for rational $\Pi$ and non-zero rational $x$. A proper non-zero rational invariant space $W$ would have realification $W\otimes_\Q\R=\mathcal W_+$ or $\mathcal W_-$ and would supply such a vector. This proves the criterion for $r=3$.

\emph{Four or more directions.} Choose four mutually orthogonal rational directions in $\mathcal U$ by Gram--Schmidt. The first three give the two real spaces above. The fourth exchanges them, ruling out both as invariant spaces. This proves even real irreducibility.

\emph{At most two directions.} Extend $\mathcal U$ inside $1^\perp$ to a rational plane with orthogonal basis $u,v$. The space
$\spn\{1,u,v,uv\}$ is stable under every $\mathsf{L}_w$ for $w\in \mathcal U$, since $uv=\mathsf{L}_u\mathsf{L}_v(1)$ and $\mathsf{L}_u,\mathsf{L}_v$ anticommute and their squares are scalar. The orthogonality calculation above with $x=1$ shows that these four elements are independent. In all failure cases we have thus exhibited a rational invariant four-space $W$ for suitable powers. By the lattice-trace criterion~\eqref{tracecriterion}, $R\cap W$ is automatic in every base. It has rank four, hence is infinite and cannot differ by finitely many points from a periodic subset of the rank-eight lattice $R$.
\end{proof}

For $r=3$, the square class of $\delta$ also determines the centre of the rational algebra generated by $P_1,P_2,P_3$. The relations reduce every word to a scalar multiple of an ordered product of distinct generators. Conjugation by each $P_i$ acts on each such product by a sign. Every such product of length one or two changes sign under at least one of the three conjugations. These conjugations commute since the signs are central. Averaging over the group they generate therefore leaves only the span of $I$ and $\Pi$, so the centre is $\Q[\Pi]$. Both eigenvalues occur, hence this is $\Q\times\Q$ if $\delta$ is a square and $\Q(\sqrt\delta)$ otherwise.

\subsection{Extracting a witness from the bases}
The criterion can be tested using only rational arithmetic. The trace test first excludes bases with a positive power in $\Q$. Gaussian elimination on the remaining imaginary parts, arranged as columns, then selects the bases corresponding to pivot columns. We can stop as soon as four independent directions have been found. If the rank is three, it remains to test whether the Gram determinant is a rational square. In either case, whenever the criterion holds, the selected bases already suffice. Thus every inclusion-minimal family with the Cobham property has size three or four.

In the negative cases one can output the subgroup itself. For $r\le2$ extend to a plane as in the proof. For $r=3$ orthogonalise over $\Q$ without normalising the vectors $u_1,u_2,u_3$, and put $\delta=\mathrm N(u_1)\mathrm N(u_2)\mathrm N(u_3)$. If $\delta$ is a square, compute
\[
 W=\ker(P_1P_2P_3-\sqrt\delta\,I),\qquad X=R\cap W.
\]
Clearing denominators gives integer equations for $X$ in the chosen lattice basis. The two signs give the lattice traces of the two rational eigenspaces. Normalising the vectors over $\R$ before computing the square class would erase the distinction between the two rank-three cases.

\subsection{Examples with a common expansion factor}
For the following examples we use the order $\mathcal H+\mathcal H\ell$, the integral span of $1,i,j,k,\ell,i\ell,j\ell,k\ell$ in the rational Cayley--Dickson double of Hamilton's quaternions, with $k=ij$ and $\ell^2=-1$. This orthonormal basis has products equal to signed basis vectors. Except for the explicitly indicated variant, all bases in this subsection have $\mathrm{N}(\gamma)=5$, and the trace quotients are $16/5$ or $4/5$, so all their directions are retained.

\paragraph{Three bases suffice, whereas every pair fails.}
Take
\[
 2+i,\qquad 2+j,\qquad 1+i+j+k+\ell.
\]
The Gram matrix of the imaginary parts and its determinant are
\[
 \begin{pmatrix}1&0&1\\0&1&1\\1&1&4\end{pmatrix},
 \qquad 4-1-1=2.
\]
Since $2$ is not a rational square, the triple forces eventual periodicity by Theorem~\ref{othm}. Replacing the third base by $2+k+\ell$ gives the same space $\mathcal U$ with orthogonal basis $i,j,k+\ell$, now with values of $\mathrm{N}$ for the three bases equal to $5,5,6$. The new trace quotient $16/6$ still passes the test.

\paragraph{Generating the octonions does not suffice.}
The triple $2+i,2+j,2+\ell$ generates the entire non-associative algebra over $\Q$, yet its Gram determinant is $1$. A counterexample is the intersection of the order with $\ker(\mathsf{L}_i\mathsf{L}_j\mathsf{L}_\ell-I)$. This illustrates why the criterion concerns compositions of left multiplications.

\paragraph{Four bases can be indispensable.}
For the four bases $2+i,2+j,2+k,2+\ell$, the imaginary parts are independent, whereas each triple has Gram determinant $1$. By Theorem~\ref{othm} the four bases together force eventual periodicity, and no proper subfamily does.

\section{Common automatic sets on quaternion and octonion orders}\label{directionsclass}
The two triples in the introduction lead to a finer question. If the bases force semilinearity but do not force eventual periodicity, which sets are automatic in all of them? For instance, for $2+i,2+j,2+\ell$ exactly two non-zero proper rational subspaces are invariant up to powers. Both have dimension four.

We give a single description for the quaternion and octonion orders. Let $E$ be a definite quaternion algebra or a positive definite octonion algebra over $\Q$, let $R$ be an order in $E$ and let $\Gamma\subseteq R$ be any non-empty family of elements of norm greater than one acting on the left. Write $u(x)=x-t(x)/2$ for the imaginary part, as in Section~\ref{oct}. Let $\mathcal U$ be the rational span of the $u(\gamma)$ for those $\gamma\in\Gamma$ having no positive power in $\Q$, equivalently with $t(\gamma)^2/\mathrm N(\gamma)\notin\{0,1,2,3,4\}$ by Lemma~\ref{ratpow}, and put $r=\dim_\Q\mathcal U$. Even when $\Gamma$ is infinite, the imaginary parts of finitely many bases in $\Gamma$ having no rational positive power span $\mathcal U$. For each $u\in \mathcal U$ let $P_u=\mathsf{L}_u$. All dimensions without a specified field are rational.

\begin{samepage}\begin{cor}[Common automatic sets on the two orders]\label{directionscor}
Suppose some two bases in $\Gamma$ share no power. If $r=0$, the common automatic sets are exactly the semilinear sets. If $r>0$, they are the finite Boolean combinations of the cosets
\[
                  a+\Lambda,\qquad a\in R,\qquad [R\cap W:\Lambda]<\infty,
\]
where $W$ ranges over the rational subspaces of $E$ listed below and $\Lambda$ is a subgroup of $R\cap W$. The spaces $0,E$ are always allowed. The complete list of additional spaces is as follows.
\begin{itemize}
\item For either order and $r=1$, choose $0\ne u\in \mathcal U$. Take all non-zero proper subspaces over $\Q(\sqrt{-\mathrm{N}(u)})$, with $\sqrt{-\mathrm{N}(u)}$ acting by $P_u$.
\item For the octonion order and $r=2$, choose an orthogonal basis $u,v$ of $\mathcal U$. Take all spaces
\[
     \spn\{x,P_ux,P_vx,P_uP_vx\},\qquad 0\ne x\in E .
\]
\item For the octonion order and $r=3$ with square Gram determinant, choose an orthogonal basis $u_1,u_2,u_3$ of $\mathcal U$ and take the two rational eigenspaces of $\Pi=P_{u_1}P_{u_2}P_{u_3}$.
\end{itemize}
In all other cases with $r>0$ there are no additional spaces.
\end{cor}\end{samepage}
\begin{proof}
We use the dimension of the smallest invariant space containing a given vector to list the possible cosets. Corollary~\ref{mult} gives semilinearity. For each retained base $\gamma$, every positive power of $\mathsf L_\gamma$ has the form $cI+dP_{u(\gamma)}$ with $c,d\in\Q$ and $d\ne0$, while each discarded base has a scalar power. These choices are made separately for each base, even when $\Gamma$ is infinite. Thus the spaces invariant up to powers are precisely those stable under every $P_u$ with $u\in\mathcal U$. If $r=0$ every rational space occurs, so all congruences and rational affine inequalities are available and Presburger elimination (Section~\ref{auto}) gives all semilinear sets. Otherwise a single non-zero $u$ gives a quadratic field action on every invariant space. All such spaces have even dimension, so no two can differ by one dimension. This excludes every relative half-space in (G2) and proves the assertion for $r=1$.

For two orthogonal imaginary directions $u,v$, the four vectors $x,P_ux,P_vx,P_uP_vx$ are mutually orthogonal by the calculation in the proof of Theorem~\ref{othm}. It uses only multiplicativity of the norm and the pairwise orthogonality of $1,u,v$, so it applies to both algebras. For $x\ne0$ these vectors span a four-dimensional space invariant under both operators. Any invariant space containing $x$ contains this span. If it contains more, it also contains a non-zero rational vector perpendicular to the span, by rational orthogonal projection. The orthogonal complement is invariant under both skew-adjoint maps, so a second four-dimensional space is obtained there. This exhausts the octonions. In the quaternions the first four vectors already exhaust $E$. The remaining cases follow from the eigenspace argument of Theorem~\ref{othm}.
\end{proof}
\paragraph{Quaternion families.}
In particular, a non-empty family $\Gamma$ on a quaternion order forces eventual periodicity if and only if $r\ge2$. Indeed, for $r\ge2$ two retained bases with independent imaginary parts share no power, since their positive powers have imaginary parts on two independent lines, and there are no additional spaces, so only points and full-rank cosets remain. For $r\le1$, either every pair shares a power and Corollary~\ref{mult} gives a non-semilinear common automatic set, or Corollary~\ref{directionscor} allows a half-space for $r=0$ and a lattice trace of rank two for $r=1$.

\paragraph{Back to the two triples of Section~\ref{arithintro}.}
For $2+i,2+j,2+\ell$ the two rational four-spaces are quite explicit. Write elements as $a+b\ell$ with rational quaternions $a,b$ and use the convention
\[
 (a+b\ell)(c+d\ell)=(ac-\bar d b)+(da+b\bar c)\ell .
\]
Then $\mathsf L_\ell(a,b)=(-\bar b,\bar a)$ and $\mathsf L_i\mathsf L_j(c,d)=(kc,-dk)$, so $\mathsf{L}_i\mathsf{L}_j\mathsf{L}_\ell$ sends $(a,b)$ to $(-k\bar b,-\bar a k)$. Its eigenspaces are the two graphs
\[
               W_\varepsilon=\{a-\varepsilon(\bar a k)\ell:
                      a\in\Q+\Q i+\Q j+\Q k\},\qquad \varepsilon=\pm1.
\]
Their lattice traces have rank four. Every common automatic set is built by Boolean operations from points, full-rank cosets and cosets of finite-index subgroups of these two traces. To see why both directions are needed, suppose that $W_+$ is omitted. Then any proposed expression for its lattice trace uses only finitely many points, translates parallel to $W_-$ and full-rank cosets. Take a non-zero common period of the latter cosets in $R\cap W_-$. Multiply this period by a positive integer so that it belongs to all the finite-index subgroups of $R\cap W_-$ used in the expression. Translation by the resulting vector changes membership at only finitely many points, whereas it moves $R\cap W_+$ completely off itself. The same argument applies with the signs reversed.

On adding $2+k$, the operator $\mathsf{L}_k$ interchanges the graphs, leaving only $0$ and the whole algebra invariant under all four directions. Replacing $2+\ell$ instead by $1+i+j+k+\ell$ gives a different reason for the same conclusion. For this triple take $\Pi'=\mathsf{L}_i\mathsf{L}_j\mathsf{L}_{k+\ell}$. Now $(\Pi')^2=2I$, so neither of its real eigenspaces contains a non-zero rational vector.

\begin{cor}[Keeping all common automatic sets]\label{ordersfinite}
Let $\Gamma$ be a non-empty family of elements of norm greater than one in an order $R$ of a definite quaternion or positive definite octonion algebra over $\Q$, acting by left multiplication. There is a subfamily $\Gamma_0$ with $\operatorname{Aut}(\Gamma_0)=\operatorname{Aut}(\Gamma)$ and at most two members in the quaternion case or four in the octonion case. Both bounds are sharp as the order varies.
\end{cor}
\begin{proof}
If all pairs share powers, any one base suffices by Corollary~\ref{mult}. Henceforth suppose that some pair shares no power. For $r=0$ keep such a pair. For $r=1$ keep a base contributing a direction and a second sharing no power with it. Such a partner exists by transitivity and may contribute the same direction. For $r\ge2$ keep bases having no rational positive power whose imaginary parts are linearly independent, $\min(r,2)$ of them for quaternions and $\min(r,4)$ for octonions. Two independent retained directions already exclude a shared power. If all $r$ directions are kept, the subfamily has the same space $\mathcal U$. Otherwise $r>2$ for quaternions or $r>4$ for octonions, and Corollary~\ref{directionscor} gives no additional spaces, either for $\Gamma$ or for the subfamily. Thus in each of these cases $\Gamma_0$ still contains a pair sharing no power and has the same allowed spaces as $\Gamma$, so Corollary~\ref{directionscor} gives the same common automatic sets. The pair $2+i,2+j$ on the Lipschitz order and the four bases $2+i,2+j,2+k,2+\ell$ on its octonion double force eventual periodicity. Every proper non-empty subfamily loses that property and hence changes the class.
\end{proof}

\appendix
\section{Explicit cyclotomic bases from Jacobi sums}\label{jac}
We compute the valuations of each Jacobi sum, then read the field of powers of a product from the stabiliser of its valuations. A product whose valuation function at the primes above $p$ has a unique zero will give the required good base.
Let $N\ge3$, $2g=\varphi(N)$, $\zeta_N$ a primitive $N$th root of unity, $K=\Q(\zeta_N)$ and $G=(\Z/N\Z)^\times$. For $t\in G$ write $\sigma_t(\zeta_N)=\zeta_N^t$. For $t\in\Z/N\Z$ let
$\langle t\rangle\in\{0,\dots,N-1\}$ be its representative. Let $p\equiv1\pmod N$ be prime, $\varpi\in\F_p^\times$ the class of a primitive root modulo
$p$, and $\chi\colon\F_p^\times\to\mu_N=\langle\zeta_N\rangle$ the character with $\chi(\varpi)=\zeta_N$, extended by $\chi(0)=0$. For $a,b\in\Z/N\Z$
with $a,b,a+b\ne0$ (an \emph{admissible pair}) the Jacobi sum
\[
J(\chi^a,\chi^b)=\sum_{x\in\F_p}\chi^a(x)\,\chi^b(1-x)
\]
lies in $\Z[\zeta_N]$. To see why these sums give Weil bases, we recall the classical formula for their absolute value~\cite[Chapter~8]{IrelandRosen}.
\par\noindent (J1) If $\lambda$, $\mu$ and $\lambda\mu$ are non-trivial characters of $\F_p^\times$, extended by $0$ at $0$, with $J(\lambda,\mu)$ defined by the same formula, then $|J(\lambda,\mu)|=\sqrt p$.
For completeness, we give the short argument. For a non-trivial character $\eta$ put $\tau(\eta)=\sum_x\eta(x)e^{2\pi ix/p}$. In the squared modulus substitute $x=ty$ to get
\[
 |\tau(\eta)|^2=\sum_{t\ne0}\eta(t)\sum_{y\ne0}e^{2\pi i(t-1)y/p}=(p-1)+1=p.
\]
Here $\sum_{t\ne0}\eta(t)=0$, since multiplying the argument by a fixed element on which $\eta$ differs from one leaves the sum unchanged. Grouping the product $\tau(\lambda)\tau(\mu)$ by the sum of the two arguments gives $J(\lambda,\mu)\tau(\lambda\mu)$, since the terms with sum zero cancel. This proves (J1). Since $\sigma_t(J(\chi^a,\chi^b))=J(\chi^{ta},\chi^{tb})$ and $(ta,tb)$ is admissible for
$t\in G$, $J(\chi^a,\chi^b)$ has modulus $\sqrt p$ at every archimedean place; so $J\bar J$, a totally positive element of $K^+$ all of whose
conjugates equal $p$, is $p$: $J$ is a Weil base with $q_J=p$.
Put $e=(p-1)/N$. For $t\in G$ let $\mathfrak p_t$ be the kernel of the ring homomorphism $\Z[\zeta_N]\to\F_p$,
$\zeta_N\mapsto \varpi^{-te}$. Since $\varpi^{-e}$ has order $N$ in $\F_p^\times$, these are $|G|=[K:\Q]$ distinct prime ideals above
$p$; hence $p$ splits completely and they are all the primes above $p$. Writing $\mathfrak p=\mathfrak p_1$, we have
$\mathfrak p_t=\sigma_t^{-1}\mathfrak p$ and $\chi(x)\equiv x^{-e}\pmod{\mathfrak p}$ for $x\in\F_p^\times$.

\begin{lem}[Stickelberger's factorisation for Jacobi sums]\label{lem:stickelberger}
For every admissible pair $(a,b)$,
\[
\big(J(\chi^a,\chi^b)\big)=\prod_{t\in G}\mathfrak p_t^{\,c_{a,b}(t)},\qquad
c_{a,b}(t)=\begin{cases}1&\text{if }\langle ta\rangle+\langle tb\rangle>N,\\0&\text{otherwise.}\end{cases}
\]
\end{lem}

We give a direct proof of this case of Stickelberger's theorem~\cite{Stickelberger} to make the dependence on the choice of prime explicit. Using the conjugate prime for $\chi$ would replace $c_{a,b}$ by $1-c_{a,b}$.

\begin{proof}
We test divisibility by reduction modulo each prime, then use the norm to determine the valuation. Let $J=J(\chi^a,\chi^b)$, fix $t\in G$, and put $\alpha=\langle ta\rangle$ and $\beta=\langle tb\rangle$, so that $1\le \alpha,\beta\le N-1$ and
$\alpha+\beta\ne N$, since $t(a+b)\ne0$. For $x=\varpi^k\in\F_p^\times$, $\chi(x)=\zeta_N^{k}$ has image $\varpi^{-tek}=x^{-te}$ modulo
$\mathfrak p_t$. As $x^{Ne}=1$, this gives $\chi^a(x)\equiv x^{(N-\alpha)e}$ modulo $\mathfrak p_t$, and the congruence also holds
for $x=0$ since $(N-\alpha)e>0$. Hence, identifying $\Z[\zeta_N]/\mathfrak p_t$ with $\F_p$,
\[
J\equiv\sum_{x\in\F_p}x^{(N-\alpha)e}(1-x)^{(N-\beta)e}
=\sum_{k=0}^{(N-\beta)e}(-1)^k\binom{(N-\beta)e}{k}\,\sigma\big((N-\alpha)e+k\big)\pmod{\mathfrak p_t},
\]
where $\sigma(j)=\sum_{x\in\F_p}x^j$. For $j>0$, $\sigma(j)=-1$ if $p-1$ divides $j$ and $\sigma(j)=0$ otherwise. The exponents satisfy
$0<(N-\alpha)e+k\le(2N-\alpha-\beta)e<2(p-1)$, so only $j=p-1=Ne$ can contribute, that is $k=\alpha e$, which lies in the range of summation
if and only if $\alpha+\beta<N$. If $\alpha+\beta>N$, then $J\in\mathfrak p_t$. If $\alpha+\beta<N$, then
$J\equiv-(-1)^{\alpha e}\binom{(N-\beta)e}{\alpha e}$, which is non-zero in $\F_p$ because $(N-\beta)e<p$, so $J\notin\mathfrak p_t$.

By~(J1), $J\bar J=p$, so $(J)$ is supported on the primes above $p$. Complex conjugation maps $\mathfrak p_t$ to
$\mathfrak p_{-t}\ne\mathfrak p_t$, and $v_{\mathfrak p_t}(J)+v_{\mathfrak p_t}(\bar J)=v_{\mathfrak p_t}(p)=1$, so each
$v_{\mathfrak p_t}(J)$ is $0$ or $1$. Hence $v_{\mathfrak p_t}(J)=1$ exactly when $J\in\mathfrak p_t$, that is when $\alpha+\beta>N$,
which is $c_{a,b}(t)=1$.
\end{proof}

Since the primes $\mathfrak p_t=\sigma_t^{-1}\mathfrak p$ are pairwise distinct, an ideal
$\prod_t(\sigma_t^{-1}\mathfrak p)^{\Theta(t)}$ determines the function $\Theta\colon G\to\Z$, and, for $s\in G$, $\sigma_s$ maps it to
$\prod_t(\sigma_{st^{-1}}\mathfrak p)^{\Theta(t)}=\prod_u(\sigma_u^{-1}\mathfrak p)^{\Theta(us)}$.

\begin{prop}[Fields of powers of Jacobi products]\label{jacfield}
Let $\gamma$ be a non-empty product of admissible Jacobi sums for the same $p$ and $\chi$. Let $\Theta$ be the sum of their functions $c_{a,b}$, counted with multiplicity. Then
\[
 K_\gamma=K^{\mathcal H_\Theta},\qquad
 \mathcal H_\Theta=\{s\in G:\Theta(ts)=\Theta(t)\ \text{for all }t\in G\}.
\]
\end{prop}
\begin{proof}
By the preceding ideal calculation, $s\in \mathcal H_\Theta$ exactly when $\sigma_s(\gamma)/\gamma$ is a unit. All its conjugates have modulus one by (J1), so this is equivalent by Kronecker's theorem to the quotient being a root of unity. The assertion now follows from \eqref{galoistest}.
\end{proof}
Thus the exponent pairs modulo $N$ determine $K_\gamma$, even though $\Q(\gamma)$ may be larger. To construct a good base it therefore suffices to choose these pairs so that $\Theta$ has trivial stabiliser.

\begin{prop}[Explicit good bases]\label{prop:jacobi}
For $p\equiv1\pmod N$ prime and $\chi$ as above, put $\mathcal B=G\setminus\{-1\}$ and $\gamma(\mathcal C)=\prod_{a\in \mathcal C}J(\chi,\chi^a)$ for $\varnothing\ne \mathcal C\subseteq\mathcal B$. The full product $\gamma(\mathcal B)$ is a good Weil base of $\Z[\zeta_N]$ with $q=p^{2g-1}$. One can also choose $\mathcal C$ explicitly from $N$ alone, with $|\mathcal C|=g=\varphi(N)/2$, such that $\gamma(\mathcal C)$ is good with $q=p^{|\mathcal C|}$. Bases obtained from distinct primes are multiplicatively independent.
\end{prop}
\begin{proof}
Write $c_a=c_{1,a}$. The pairs $(1,a)$ are admissible, so (J1) gives $q_{\gamma(\mathcal C)}=p^{|\mathcal C|}$. We seek a sum of the $c_a$ with a unique zero at $1$. Its stabiliser is then trivial and Proposition~\ref{jacfield} applies.

Every $c_a$ vanishes at $1$ since $a\ne-1$. For each $s\in G\setminus\{1\}$ we can use $a_s=-s^{-1}\in\mathcal B$ to make $c_{a_s}(s)=1$, since $\langle s\rangle+\langle sa_s\rangle=\langle s\rangle+N-1>N$. This proves the assertion for the full product.

For the shorter product begin with $a=1$. The zero set $\mathcal Z$ of $c_1$ has size $g$, since $c_1(-t)=1-c_1(t)$ and $t\ne-t$ in $G$ for $N\ge3$. Take
\[
                    \mathcal C=\{1\}\cup\{-s^{-1}:s\in \mathcal Z\setminus\{1\}\}.
\]
All terms are non-negative, and every zero other than $1$ has been removed. This uses exactly $g$ factors, since $-1\notin\mathcal Z$. Independence follows by comparing the powers of the underlying primes.
\end{proof}

For $N=8$, in the order $t=1,3,5,7$, the vectors for $a=1,3,5$ are $(0,0,1,1)$, $(0,0,1,1)$ and $(0,1,0,1)$. Their sum is $(0,1,2,3)$. The shorter product uses $1,5$ and gives $(0,1,1,2)$. Two factors are optimal among products of admissible Jacobi sums for this $p$ and $\chi$, as we now show. For either product the congruence argument of Proposition~\ref{prop:existence} gives a good power in any suborder of index prime to $p$.

To see why a single factor cannot suffice, observe that for both $N=8$ and $N=12$ the Galois group is a Klein four-group. For one admissible sum $c_{a,b}(-t)=1-c_{a,b}(t)$, so its support is a two-element coset with stabiliser of order two. Thus its field of powers is quadratic by Proposition~\ref{jacfield}. The sum itself may nevertheless generate $K$. For $N=12$, $p=13$, $\varpi=2$, $z=\zeta_{12}$, direct summation gives $J=J(\chi,\chi^2)=4z-z^3$ and $J^2=7+8z^2$, so $z=J/(4-z^2)\in\Q(J)$. Thus $\Q(J)=K$ although $K_J$ is quadratic.

\section{Algorithms}\label{algos}
Using the notation of Section~\ref{alg}, we derive algorithms from Theorem~\ref{geometry} and Proposition~\ref{ideal}. We then consider how to decide eventual periodicity when the input is an automaton in a single base.

\subsection{Recognising subspaces and an effective geometric description}
Let $\T$ be a finite non-empty family of expanding maps of $L$ of rank $d>0$. By Lemma~\ref{power}, a rational subspace $W$ is invariant up to powers exactly when $T^{M_d}W=W$ for each $T\in\T$. Indeed, if $T^nW=W$, then $W$ is stable under $\Q[T^n]\supseteq\Q[T^{M_d}]$, and $T^{M_d}W=W$ by injectivity.

By Lemma~\ref{tracelem}, a family recognises the lattice trace $L_W$ exactly when $W$ is invariant up to powers. Thus two families on the same lattice recognise the same semilinear sets exactly when their subspaces invariant up to powers coincide, by Theorem~\ref{geometry}. This can happen even when the algebras differ. For instance, on $\Z^2$ multiplication by $1+2i$ and by $1+\sqrt{-2}$ in the bases $(1,i)$ and $(1,\sqrt{-2})$ gives distinct quadratic fields at every power. Indeed the ratios to their conjugates have quadratic field traces $-6/5,-2/3$. Here the trace of $z$ is $z+\bar z$, an integer for a root of unity since it is then a rational algebraic integer. Each of these two maps has only $0,V$ as invariant spaces up to powers.

\begin{cor}[Effective geometric description]\label{effective}
Given a finite non-empty family of expanding $d\times d$ integer matrices and a Presburger formula defining $X\subseteq\Z^d$, one can decide whether $X$ is automatic simultaneously for the whole family. If it is, one can compute a Boolean expression for $X$ in (G1) and (G2).
In particular, this gives a test for automaticity in a single expanding base.
\end{cor}
\begin{proof}
We follow the geometric induction. In positive rank, quantifier elimination gives the arrangements of Section~\ref{full}. We enumerate the chambers by rational inequalities. For each coset $c$ of $mL$ we label each chamber by the truth value of the formula for $c$ with $\ell_i(x)\ge b_i$ replaced by $\ell_i(x)>0$. We retain the hyperplanes supporting a facet shared by two chambers with different labels for that same $c$. These are precisely the walls, as one sees by choosing a point of the facet away from the other hyperplanes. By Lemma~\ref{power} we can test their stability under each algebra $\Q[T^{M_d}]$. If any test fails, Lemma~\ref{walls} rules out simultaneous automaticity.

If the tests succeed, we form $X_0$ and $\mathcal E$. A semilinear decomposition of $\mathcal E$ can be found by enumerating finite unions of linear sets and testing equivalence by elimination. Taking maximal affine spans gives $\mathcal A(\mathcal E)$. We apply the same stability tests to their directions $W$ (Lemma~\ref{directions}) and compute a basis of $L_W$ by integer linear algebra. Substituting $a+w$ in the formula for $\mathcal E$, with $w$ written in this basis, gives the formula for $\mathcal E_a=(\mathcal E-a)\cap L_W$ on which we recurse. The rank decreases to zero. A basis of each original algebra suffices throughout, restricted to the spaces already found. Indeed stability under some power of $T^{M_d}|_W$ implies stability under $T^{M_d}$ by Lemma~\ref{power} on $V$. Lemma~\ref{trans} justifies each restriction and passage to powers. If all the tests succeed, the proof of Theorem~\ref{geometry} assembles the expression.
\end{proof}

\begin{samepage}\subsection{A polynomial-time test for obstructions}
\begin{cor}[Polynomial-time decision]\label{polytime}
For any finite non-empty list of expanding similarities given as explicit integer matrices in binary, whether or not the factors are commensurable, a deterministic algorithm decides in time polynomial in the total input size whether an obstruction exists. If one exists, the algorithm also returns rational bases of $U,W$ and positive exponents in binary for powers preserving $U,W$ and agreeing on $W/U$.
\end{cor}\end{samepage}
\begin{proof}
We first show that the input hypothesis itself can be checked in polynomial time. Put $a=|\det T|$. The matrix $T$ is an expanding similarity if and only if $a>1$, $T$ is diagonalisable over $\mathbb C$ and every eigenvalue has modulus $a^{1/d}$. Indeed, these spectral conditions say that in a suitable real basis $a^{-1/d}T$ is a direct sum of rotations and signs. We test diagonalisability by checking that the minimal polynomial is square-free. The modulus condition holds exactly when all coefficients of
\[
 g_T(x)=\det\big((x+a^2)I_{d^2}-T^d\otimes T^d\big)
\]
are non-negative. The roots of $g_T$ are $\lambda^d\mu^d-a^2$ as $\lambda,\mu$ range independently over the eigenvalues of $T$. If the moduli agree, all these roots have non-positive real parts, so the monic linear factors from real roots and the quadratic factors from conjugate pairs have non-negative coefficients. Otherwise $\prod_\lambda |\lambda|=a$, with multiplicities, gives some $|\lambda|>a^{1/d}$. Taking $\mu=\bar\lambda$ gives a positive root, impossible for a monic polynomial with non-negative coefficients. The minimal polynomial follows from the first dependence among $I,T,\ldots,T^d$, and $g_T$ by interpolation at $0,\ldots,d^2$. The minor bounds below give polynomial bit cost for both computations and for testing square-freeness by the resultant with the derivative.

Fix a reference base $B$ in the input list and use the notation of Section~\ref{test}, in particular $M=M_{2d}$. When all factors are commensurable with $t_B$, Proposition~\ref{ideal} reduces the decision to computing $\mathcal R$ and $\mathcal J$, testing whether $I\in\mathcal J$ and, if not, extracting $U,W$ by the column construction in its proof. We compute the algebra and ideal by intersecting spaces of matrix polynomials, without forming the universal powers.

The determinants allow us to compare the factors without knowing the metrics. Writing $a=|\det T|=t_T^d$ and $b=|\det B|=t_B^d$, we look for coprime $1\le p\le\log_2 b$, $1\le q\le\log_2 a$ with $a^p=b^q$. Indeed at any prime dividing $a$, $p\,v(a)=q\,v(b)$ gives $p\mid v(b)$ and $q\mid v(a)$. Determinants have polynomial bit length, so these trials cost polynomial time without factorisation. If no such pair exists for some $T$, the factors are incommensurable and there is no obstruction. Otherwise we retain the pairs as $(p_T,q_T)$.

The intersection in Lemma~\ref{power} gives bases of the algebras $\Q[T^{M_d}]$, which together generate $\mathcal R$. For $\mathsf X=T^{p_T}$, $\mathsf Y=B^{q_T}$, $\mathsf Z=\mathsf X\oplus \mathsf Y$ we compute a basis $(\Phi_i\oplus \Psi_i)_i$ of $\Q[\mathsf Z^M]=\Q[\mathsf Z^{M_d}]$ by the same intersection on the two blocks together. The equality follows from Lemma~\ref{power} with block bound $d$ and $M_d\mid M$. The differences $\Phi_i-\Psi_i$ generate the required ideal as $T$ varies. Their span contains $\delta_T$ because it is the image of $\mathsf Z^M$ under block subtraction. Conversely each difference equals $h(\mathsf X^M)-h(\mathsf Y^M)$ for a single polynomial $h$, so the identity
\[
 \mathsf H^\ell-\mathsf K^\ell=\sum_{j=0}^{\ell-1}\mathsf H^{\ell-1-j}(\mathsf H-\mathsf K)\mathsf K^j,
\]
applied with $\mathsf H=\mathsf X^M$ and $\mathsf K=\mathsf Y^M$, puts every such difference in $\mathcal R \delta_T\mathcal R$, even without commutation.

For a matrix $\mathsf Z$ of size $k=d$ or $2d$ use the spanning lists $I,\mathsf Z^j,\ldots,\mathsf Z^{(k-1)j}$ for $j\in \mathcal N_d$, found by counting coprime residues. The exponents here are at most $2(k-1)d^4$, still polynomially bounded after multiplying by $p_T$ or $q_T$. Products of $m$ matrices with $b_0$-bit integer entries have $O(m(b_0+\log k))$-bit entries. To find the intersection we express one unknown matrix in each spanning list and project the solution space onto that matrix. Such polynomial-size systems admit polynomial-time rational elimination by the minor bound. After clearing denominators, successive Schur complement entries and basic solutions are ratios of minors, and an $r$-rowed minor of $b$-bit entries has modulus at most $r!\,2^{br}$.

After clearing denominators in each algebra generator, we construct a basis starting with $I$. In order of increasing length, we extend only retained words by right multiplication by each generator, keeping a product if it increases the span. A discarded word is a linear combination of retained words of no greater length, so appending a letter preserves this dependence. Once a whole level adds nothing, the span is stable. Thus length $d^2$ suffices. Only retained words are extended and at most $d^2$ words are retained, so with $s$ generators at most $sd^2$ products are examined in this basis construction. For the resulting basis $(\mathsf B_i)$, the products $\mathsf B_i(\Phi_\ell-\Psi_\ell)\mathsf B_j$ span $\mathcal J$. Membership and the column construction use only further rank and kernel computations. For $q_*=\operatorname{lcm}_T q_T$ we return $p_T M(q_*/q_T)$ for each $T$, giving agreement with $B^{Mq_*}$, the power returned for $B$ itself. Both least common multiples have polynomial bit length by the product bound.
\end{proof}
The polynomial bound in Corollary~\ref{polytime} concerns only the matrix test. Constructing the orbit automaton of Lemma~\ref{orbitlift} or applying Corollary~\ref{effective} may take longer.

If the expansion factors are not all commensurable, there is no non-zero subspace of agreement. Otherwise the largest such subspace, possibly zero, is the common kernel of a basis of $\mathcal J$ (Section~\ref{alg}). Thus, for a list of at least two bases, Corollary~\ref{polytime} also gives a polynomial-time test for the case $U=0$ of \sq.

\subsection{Simultaneous powers and sublists}\label{sublists}
When all expansion factors are commensurable, a single choice of powers works for every sublist, even if the reference base is omitted. Each sublist still requires its own algebra and ideal. Let $d$ be the lattice rank and $M=M_{2d}$. Suppose $t_T^{e_T}$ is constant on a finite list, for positive integers $e_T$. Put $Y_T=T^{e_TM}$. Let ${\mathcal S}$ be a non-empty sublist and $A\in {\mathcal S}$. For any rational flag $U\subsetneq W$, some positive powers of the members of ${\mathcal S}$ preserve both spaces and agree on $W/U$ if and only if the $Y_T$, $T\in{\mathcal S}$, do so. Only the forward implication needs proof. For $T,A$ the agreeing exponents and $(e_T,e_A)$ are $n(u,v)$ and $\ell(u,v)$ for the same coprime pair. Lemma~\ref{power} on $T^u\oplus A^v$ takes $n$ to $M$, then we raise to $\ell$. The algebra and ideal for the sublist are therefore
\[
  \mathcal R_{\mathcal S}=\Q\langle Y_T:T\in {\mathcal S}\rangle,\qquad
  \mathcal J_{\mathcal S}=\sum_{T\in {\mathcal S}}\mathcal R_{\mathcal S}(Y_T-Y_A)\mathcal R_{\mathcal S} .
\]
The first is the stabilised algebra of ${\mathcal S}$ by Lemma~\ref{power}. For each $T$, put $H=T^{uM}$ and $K=A^{vM}$. The differences $H-K$ and $Y_T-Y_A=H^\ell-K^\ell$ generate the same two-sided ideal. Indeed, Lemma~\ref{power} applied to $T^u\oplus A^v$ gives a single polynomial $f\in\Q[X]$ with $H=f(H^\ell)$ and $K=f(K^\ell)$. The two inclusions now follow from the telescoping identity above. The column argument gives the test $I\notin\mathcal J_{\mathcal S}$ for an obstruction.

The example of singular differences in Section~\ref{alg} also explains why we need the algebra $\mathcal R_{\mathcal S}$ of the sublist. If we adjoin $A^{\mathsf t}$ to that example, the pair $A,A^{\mathsf t}$ agrees on the third axis, although its non-zero difference of powers generates the unit ideal in the full algebra.

\subsection{Deciding eventual periodicity in a single base}\label{single}
For ordinary base-$k$ automata on $\mathbb N$, Honkala~\cite{Hon} gave a decision procedure for ultimate periodicity. For sets of integer vectors, Leroux~\cite{Ler} showed how to decide Presburger definability from a number decision diagram reading the least significant digits first. We consider eventual periodicity on $\Z^d$ for a single expanding matrix, completing the argument outlined in~\cite[Section~10.5]{CS}.

\noindent For $X\subseteq L=\Z^d$, $d\ge1$, a \emph{periodic completion} is a periodic set $Y$ with $X\mathbin{\triangle}Y$ finite. It is unique if it exists. Indeed, the symmetric difference of two completions is periodic under the intersection of their period groups and finite, hence empty. The points of $X\mathbin{\triangle}Y$ are the \emph{exceptions}. Even in rank one a single periodic set must work on both tails. For instance, $\mathbb N\subseteq\Z$ has no periodic completion although $(\mathbb N+1)\mathbin{\triangle}\mathbb N=\{0\}$.
\begin{samepage}\begin{prop}[Deciding eventual periodicity]\label{decide}
Let $T$ be an expanding integer matrix of size $d\ge1$ and $\mathcal D$ a digit set as in Section~\ref{auto}. Given $T$, $\mathcal D$ and a complete deterministic $s$-state automaton recognising $X\subseteq\Z^d$ on all expansions in a specified reading order, one can decide whether $X$ is eventually periodic. In the affirmative case one can compute an automaton for the periodic completion $Y$, a basis of the full period group of $Y$ and the finite set $X\mathbin{\triangle}Y$. In this case every exception has an expansion of length less than $m_0$, where $m_0=s$ for low-digit-first reading and $m_0=2^s$ for high-digit-first reading.
\end{prop}\end{samepage}
\begin{proof}
We compute the group $P_X$ of periods at infinity and then use repeated sections to bound the exceptions. We read the least significant digits first, reversing the language if necessary. Synchronous automata read tracks in parallel, padding at the high end by a separate marker valued zero. Addition uses carries $c\mapsto T^{-1}(c+d_1+d_2-d_3)$, rejecting non-integral results and starting and ending at zero. By the contraction norm of Lemma~\ref{digits}, enumerating reachable carries stops after finitely many steps. Equality follows by setting a summand to zero.

Fix a total order on $\mathcal D$ and order words by length, then lexicographically. Both comparisons are synchronous regular. Boolean operations and projection preserve regularity by the usual automaton constructions, guessing the omitted track and erasing any extra padded tail. Thus words with no smaller equivalent word form a regular language. With variables restricted to these canonical words, $\exists^\infty x$ means arbitrarily long witnesses, expressible by length comparison even with parameters. On the canonical language it reads $\forall z\,\exists x\,(|x|>|z|\wedge A(x,v))$ for a regular predicate $A$, since there are finitely many words of bounded length and one word per point, and $L$ is infinite. For the general decidability result with this quantifier, see \cite[Corollary~5.4]{BlumensathGraedel}. In particular
\[
v\in P_X\quad\Longleftrightarrow\quad
 \neg\exists^\infty x\,\big(x\in X\mathbin{\triangle}(X-v)\big)
\]
defines the subgroup $P_X=P_\infty(\mathbf1_X)$ of periods at infinity. Among the canonical words we retain a word representing $x$ if no smaller canonical word represents a $y$ with $x-y\in P_X$. This regular language has one word per coset. Thus the index is infinite exactly when its automaton has a reachable cycle from which an accepting state can be reached. If a completion $Y$ exists, $P_X$ is its period group. Indeed each period lies in $P_X$, and for $v\in P_X$ the periodic sets $Y,Y+v$ differ by finitely many points, hence coincide. Thus, if $P_X$ has infinite index, no periodic completion exists.

Suppose $P_X$ has finite index. A periodic completion exists if and only if, for every $x\in L$, at least one of $(x+P_X)\cap X$ and $(x+P_X)\setminus X$ is finite. Necessity follows because membership in a completion is constant on each coset. We test this condition using the regular predicates
\[
  \mathcal I_X(x)\quad\Longleftrightarrow\quad
       \exists^\infty y\, (y-x\in P_X\ \land\ y\in X)
\]
and $\mathcal I_{L\setminus X}(x)$. If both hold for some $x$, then $x+P_X$ violates the coset condition and no completion exists. Otherwise $Y=\{x:\mathcal I_X(x)\}$ is a completion since there are only finitely many cosets. For $d\ge2$ Lemma~\ref{pinffinite} shows that the condition follows from finite index. In rank one it must be checked separately.

Pulling the canonical language of $Y$ back along equality, reversing if needed and determinising gives an automaton for all expansions. Enumerating the finite canonical language of $X\mathbin{\triangle}Y$ gives the exceptions. For a basis of $P_X$, we enumerate its members until $d$ independent vectors span a full-rank subgroup $\Lambda_0$. We choose one representative per class in $L/\Lambda_0$, adjoin those in $P_X$ to the generators of $\Lambda_0$ and use Hermite normal form.

For the length bound we count sections of $X$ arising from low-digit prefixes $w$. With low digits read first, a section is determined by the state reached after $w$. With high digits read first, it is determined by the set of states from which the reversal of $w$ leads to acceptance. Thus at most $m_0$ sections occur. Each determines the corresponding section of $Y$ by uniqueness, since the latter is periodic under $(T^n)^{-1}P_X\cap L$ for $n=|w|$ and differs at finitely many points. Fix an exception and a shortest low-first word representing it. If its length were at least $m_0$, it would split as $uvw$, $v$ non-empty, with identical sections after $u,uv$. Pumping preserves both sections, so all $uv^jw$ represent exceptions. Writing $[w]$ for the value of a low-first word, their values are
\[
 [u]+T^{|u|}\psi^j([w]),\qquad \psi(y)=[v]+T^{|v|}y.
\]
The finite set of exceptions forces two iterates of $[w]$ under $\psi$ to coincide. Since $\psi$ is injective, $[w]$ is periodic. By expansivity $I-T^{j|v|}$ is invertible for every $j\ge1$, so $\psi$ and all its positive iterates have the same unique fixed point $(I-T^{|v|})^{-1}[v]$ in $V_\R$. Thus $[w]$ is fixed, and deleting $v$ leaves the represented point unchanged, contradicting minimality. Since $|\mathcal D|\ge2$ (zero alone cannot represent $L$), there are fewer than $|\mathcal D|^{m_0}$ exceptional points.
\end{proof}
\begin{samepage}For a deterministic automaton with finitely many outputs, consistent on all expansions of each point, we apply the proposition to each level set with the same $s$ states. If all the completions exist, they partition $L$ since they do so outside a finite set and share a full-rank period lattice. Their product automaton computes the completed configuration, whose period group is the intersection of theirs. Each exception belongs to the symmetric difference for some level set, so the same length bound applies.\par\end{samepage}
\section*{Statement on the use of artificial intelligence}
AI tools assisted with the development of arguments, manuscript drafting and revision, and the preparation of computational checks.

\pagebreak[0]
\begin{samepage}\end{samepage}

\bigskip\noindent\begin{minipage}[t]{.48\textwidth}\small Francesco L. Chiera\\ Sceaux, France\\ \texttt{fchiera@ac-versailles.fr}\end{minipage}\hfill
\begin{minipage}[t]{.48\textwidth}\small Taoufik Safer\\ Paris, France\\ \texttt{Taoufik.Safer@ac-versailles.fr}\end{minipage}

\small
\begin{thebibliography}{99}
\setlength{\itemsep}{2pt}
\bibitem{Baez} J. C. Baez, \emph{The octonions}, Bull. Amer. Math. Soc. \textbf{39} (2002), 145--205.
\bibitem{BlumensathGraedel} A.~Blumensath, E.~Gr\"adel, \emph{Finite presentations of infinite structures: automata and interpretations}, Theory Comput.\ Syst.\ \textbf{37} (2004), 641--674.
\bibitem{Bur} L.~Burnett, \emph{Generalizing Cobham's theorem to $F$-automata}, arXiv:2611.36743v1, 2026.
\bibitem{BFY} Á. Bustos-Gajardo, R. Fokkink and R. Yassawi, \emph{Cobham's theorem for the Gaussian integers}, Adv. Math. \textbf{503} (2026), 111219.
\bibitem{CS} F. L. Chiera and T. Safer, \emph{A Cobham theorem for expansive bases in orders of number fields}, arXiv:2611.27882v2, 2026.

\bibitem{Cobham} A.~Cobham, \emph{On the base-dependence of sets of numbers recognizable by finite automata}, Math.\ Systems Theory \textbf{3} (1969), 186--192.
\bibitem{GS} S.~Ginsburg and E.~H.~Spanier, \emph{Semigroups, Presburger formulas, and languages}, Pacific J. Math. \textbf{16} (1966), 285--296.
\bibitem{HS} G.~Hansel, T.~Safer, \emph{Vers un th\'eor\`eme de Cobham pour les entiers de Gauss}, Bull.\ Belg.\ Math.\ Soc.\ Simon Stevin \textbf{10} (2003), 723--735.
\bibitem{Hon} J.~Honkala, \emph{A decision method for the recognizability of sets defined by number systems}, RAIRO Inform. Th\'eor. Appl. \textbf{20} (1986), 395--403.
\bibitem{IrelandRosen} K.~Ireland, M.~Rosen, \emph{A Classical Introduction to Modern Number Theory}, 2nd ed.,
Graduate Texts in Mathematics \textbf{84}, Springer, New York, 1990.
\bibitem{Krebs} T.~J.~P.~Krebs, \emph{A more reasonable proof of Cobham's theorem}, Internat. J. Found. Comput. Sci. \textbf{32} (2021), 203--207.
\bibitem{Ler} J.~Leroux, \emph{A polynomial time Presburger criterion and synthesis for number decision diagrams}, Proc. 20th IEEE Symp. Logic in Computer Science (2005), 147--156.
\bibitem{Muc} An.~A.~Muchnik, \emph{The definable criterion for definability in Presburger arithmetic and its applications}, Theoret. Comput. Sci. \textbf{290} (2003), 1433--1444.
\bibitem{Neukirch} J.~Neukirch, \emph{Algebraic Number Theory}, Grundlehren Math.\ Wiss.~322, Springer, 1999.
\bibitem{Schur} I.~Schur, \emph{Über die Existenz unendlich vieler Primzahlen in einigen speziellen arithmetischen Progressionen}, S.-B. Berlin. Math. Ges. \textbf{11} (1912), 40--50.
\bibitem{Semenov} A.~L.~Semenov, \emph{The Presburger nature of predicates that are regular in two number systems}, Sibirsk.\ Mat.\ Zh.\ \textbf{18} (1977), no.~2, 403--418; English transl.\ Siberian Math.\ J.\ \textbf{18} (1977), 289--300.
\bibitem{Stickelberger} L.~Stickelberger, \emph{Über eine Verallgemeinerung der Kreistheilung}, Math. Ann.
\textbf{37} (1890), 321--367.
\end{thebibliography}
\end{document}